\documentclass[11pt,reqno]{amsart}
\usepackage[margin=1in]{geometry}
\usepackage{amssymb}

\usepackage[hidelinks]{hyperref}

\hypersetup{pdftitle={Fefferman-Stein distribution inequalities on products of spaces of homogeneous type},
 pdfauthor={Ji Li, Chong-Wei Liang, Brett D. Wick, and Liangchuan Wu}}
\newtheorem{theorem}{Theorem}[section]
\newtheorem{lemma}[theorem]{Lemma}
\newtheorem{proposition}[theorem]{Proposition}
\newtheorem{corollary}[theorem]{Corollary}
\theoremstyle{definition}
\newtheorem*{hardydefinition}{Definition}
\theoremstyle{remark}
\newtheorem{remark}[theorem]{Remark}
\numberwithin{equation}{section}
\allowdisplaybreaks[2]
\title[Fefferman--Stein inequalities on product spaces]{Fefferman--Stein distribution inequalities
on products of spaces of homogeneous type}
\author{Ji Li}
\address{School of Mathematical and Physical Sciences, Macquarie University, NSW 2109, Australia}
\email{ji.li@mq.edu.au}
\author{Chong-Wei Liang}
\address{School of Mathematical and Physical Sciences, Macquarie University,
NSW 2109, Australia}
\email{chongweiliang1228@gmail.com}
\author{Brett D. Wick}
\address{Department of Mathematics, Washington University in St. Louis, St. Louis, MO 63130-4899, USA}
\email{wick@math.wustl.edu}
\author{Liangchuan Wu}
\address{School of Mathematical Sciences, Anhui University, Hefei 230601, P. R. China}
\email{wuliangchuan@ahu.edu.cn}
\date{}
\subjclass[2020]{Primary 42B25, Secondary 42B20, 42B30}
\keywords{Spaces of homogeneous type, product Hardy space, area integral, non-tangential maximal function, decreasing rearrangement}
\begin{document}
\begin{abstract}
Let $X=X_1\times\cdots\times X_n$ be a product of spaces of homogeneous type in the sense of Coifman and Weiss.
We prove the
Fefferman--Stein distribution inequality for the area integral $S$ and  the non-tangential
maximal function $N$ on $X$:
$$
 \int_X\min\{(Sf)^2,\lambda^2\}\,d\mu
 \le C\int_X\min\{(Nf)^2,\lambda^2\}\,d\mu
$$
for $f\in L^1(X)\cup L^2(X)$, $\lambda>0$ and any pair of positive apertures.
Its reverse holds when $\mu_i(X_i)=\infty$, in which case both the radial and
the non-tangential maximal functions characterize the product wavelet Hardy space $H^1$ (even in the
presence of atoms). We also prove the corresponding dyadic inequalities.

As applications we obtain sharp bounds for the decreasing rearrangements of $Nf$ and $Sf$. In particular,
$\|S\|_{L^p\to L^p}\le C[(p')^n+p^{n/2}]$ for $1<p<\infty$ (where $p'=p/(p-1)$), with both exponents sharp
over our class of spaces and systems. For $n=2$ we also obtain an $L\log L$ distribution bound and a sharp
rearrangement inequality for Journ\'e-type product Calder\'on--Zygmund operators $T$
(hence $\|T\|_{L^p\to L^p}\le C_T\max\{p,p'\}^2$).
\end{abstract}
\maketitle

\section{Introduction and main results}

Coifman and Weiss \cite[p.~642]{CW77} asked what geometric conditions on a space of homogeneous type
$(X,d,\mu)$ ensure a radial maximal function characterization of the Hardy space $H^1(X)$. For
nonatomic spaces of infinite measure, both the radial and non-tangential maximal characterizations were
proved by He, Han, Li, Liu, Yang and Yuan \cite{H}. In several parameters, decomposing level sets of
the grand maximal function already encounters a well-known geometric obstruction. In one variable, a
Whitney covering by balls has bounded overlap and admits a partition of unity. On a product space
$X_1\times X_2$, even the maximal dyadic rectangles contained in an open set may have unbounded overlap.
On $X_1\times X_2$, Han, Li and Ward \cite{HLW} defined the product Hardy space using the orthonormal
wavelets of Auscher and Hyt\"onen \cite{AH}. An atomic decomposition was subsequently obtained by Han,
Li, Pereyra and Ward \cite{HLPW}, and He, Yang and Zheng \cite[proof of Proposition~3.11]{HYZ} proved
that finite sums of product wavelets are dense. It is therefore natural to ask:

\medskip
\noindent\textbf{\itshape Can one characterize the wavelet Hardy space $H^1$ on $X_1\times X_2$
by a radial or a non-tangential maximal function?}
\par\medskip

In this article, we prove that both characterizations hold on any finite product $X=\prod_{i=1}^n X_i$ with
$\mu_i(X_i)=\infty$ for all $1\le i\le n$. We do not assume that the measures $\mu_i$ are nonatomic.
Here the radial and non-tangential maximal functions $\mathcal R$ and $N_b^{\mathrm{cont}}$ are built
directly from the splines underlying the Auscher--Hyt\"onen wavelets. The proof goes through the area
integral $S_a^{\mathrm{cont}}$ (with one height derivative in each coordinate). In the Euclidean product
setting, such comparisons between area integrals and non-tangential maximal functions can be traced back
to Gundy and Stein \cite{GS}, Chang and Fefferman \cite{CF} and Merryfield \cite{Merry}. Much later,
Cowling, Fan, Li and Yan \cite[Proposition~5.2]{CFLY} obtained on a product of two stratified Lie groups
an $L^1$ comparison between the Poisson area integral and the non-tangential maximal function, for
sufficiently large maximal aperture; they also asked \cite[Section~6]{CFLY} how much of this comparison
extends to spaces of homogeneous type. We show that the Fefferman--Stein distribution inequalities for our spline
averages hold in both directions for every pair of apertures $a,b>0$ when every factor has infinite
measure (the forward bound of $S_a^{\mathrm{cont}}f$ by $N_b^{\mathrm{cont}}f$ holds even if some
factors have finite measure).

Recall that Fefferman and Stein \cite{FS} used Green's formula and the identity
$\Delta|u|^2=2|\nabla u|^2$ for harmonic functions $u$ (see also Li \cite{Shilov} on Shilov
boundaries). In the Bessel setting, Duong, Li, Wick and Yang \cite[Lemma~4.1]{Bessel} used an auxiliary
kernel solving a generalized Cauchy--Riemann equation. Neither tool is available on a general space
of homogeneous type. We use instead the refinement identity of the splines (the average at each knot
is a convex combination of averages at the next finer scale), which allows us to sum by parts in each
variable separately.

We also consider dyadic averages. Suppose that in one parameter every dyadic child has measure at least
$\tau$ times that of its parent. As $\tau\to0^+$, the best constant in the forward distribution
estimate for the Haar square function $S^d_{\mathrm{H}}$ is of order $\tau^{-1}$; when $\mu(X)=\infty$,
the reverse inequality holds with an absolute constant. In the spline case, each conditional average on
the space of labels is the value of the original spline average at a nearby knot. Without this localization
the forward inequality can fail (see the convolution operators in Section~\ref{sec:kernel-limit}).
Finally, the distribution bounds yield sharp decreasing rearrangement inequalities for the maximal and
area operators in $n$ parameters. As for product Calder\'on--Zygmund operators ($n=2$), we obtain an
$L\log L$ distribution estimate and a sharp rearrangement bound as well.

\subsection{Distribution inequalities}

\subsubsection{One parameter}

Let $(X,d,\mu)$ be a space of homogeneous type in the sense of Coifman and Weiss \cite{CW}, with Borel
regular measure $\mu$ and with $d$ the regularized quasi-metric of Subsection~\ref{pre:systems}. Let
$s_\alpha^k$ be the splines at scale $r_k=\delta^k$, $\delta\in(0,1)$ (see Subsection~\ref{pre:splines}),
and let
$$
 m_\alpha^k=\int_Xs_\alpha^k\,d\mu,\quad
 u_\alpha^k=\frac{1}{m_\alpha^k}\int_Xs_\alpha^k f\,d\mu,\quad
 P_k f(x)=\sum_\alpha s_\alpha^k(x)u_\alpha^k .
$$
In what follows, $P_t^{\mathrm{cont}}$ interpolates smoothly between $P_k$ and $P_{k-1}$ on each
interval $r_k\le t\le r_{k-1}$, with $P_{r_k}^{\mathrm{cont}}=P_k$ (see Subsection~\ref{pre:heights}).
With $Q_t=t\partial_tP_t^{\mathrm{cont}}$ and $a,b>0$ we define
$$
 S_a^{\mathrm{cont}}f(x)=\left(\int_0^\infty\frac{1}{\mu(B(x,at))}
 \int_{B(x,at)}|Q_tf(y)|^2\,d\mu(y)\,\frac{dt}{t}\right)^{1/2}
$$
and
$$
 N_b^{\mathrm{cont}}f(x)=\sup_{t>0}\,\sup_{y\in B(x,bt)}|P_t^{\mathrm{cont}}f(y)|,\quad
 \mathcal Rf(x)=\sup_{t>0}|P_t^{\mathrm{cont}}f(x)|.
$$
For dyadic averages $\mathbb E_k$ and $d_k=\mathbb E_k-\mathbb E_{k-1}$, let
$$
 N^df=\sup_k|\mathbb E_k f|,\quad
 S^df=\left(\sum_k|d_k f|^2\right)^{1/2}\quad\text{and}\quad
 S^d_{\mathrm{H}}f=\left(\sum_k\mathbb E_{k-1}|d_k f|^2\right)^{1/2}.
$$
The subscript $\mathrm{H}$ refers to the Haar expansion in \eqref{eq:shared-haar-square}.
For $F\ge0$ and $\lambda>0$, write
$$
 J_\lambda(F)=\int_X\min\{F^2,\lambda^2\}\,d\mu
 =\int_{\{F\le\lambda\}}F^2\,d\mu+\lambda^2\mu\{F>\lambda\}
 =2\int_0^\lambda v\,\mu\{F>v\}\,dv.
$$
Note that $J_\lambda(Sf)\le C J_\lambda(Nf)$ immediately implies the distribution bound
\begin{equation}\label{eq:fs-level-form}
 \mu\{Sf>\lambda\}\le C\mu\{Nf>\lambda\}
 +\frac{C}{\lambda^2}\int_{\{Nf\le\lambda\}}(Nf)^2\,d\mu .
\end{equation}
For arbitrary $F,G\ge0$ the converse is false. On $(0,1)$ take $F(x)=x^{-1/2}$ and $G(x)=1$. Then
$$
 \lambda^2|\{F>\lambda\}|=\min\{\lambda^2,1\}=J_\lambda(G)\quad(\lambda>0),
$$
whereas for $R>1$,
$$
 J_R(F)=R^2\int_0^{R^{-2}}dx+\int_{R^{-2}}^1\frac{dx}{x}=1+2\log R,\quad J_R(G)=1 .
$$

\begin{theorem}\label{thm:intro}
Let $a,b>0$ and let $(S,N)$ be one of the pairs
$$
 (S_a^{\mathrm{cont}},N_b^{\mathrm{cont}}),\quad (S_a^{\mathrm{cont}},\mathcal R),\quad
 (S^d,N^d),\quad (S^d_{\mathrm{H}},N^d).
$$
For $f\in L^1(X)\cup L^2(X)$ and $\lambda>0$,
$$
 J_\lambda(Sf)\le C J_\lambda(Nf).
$$
If $\mu(X)=\infty$, then
$$
 J_\lambda(Nf)\le C J_\lambda(Sf).
$$
For the spline averages $C$ depends only on the space, the splines, the apertures and the interpolation function.
For the dyadic averages let $\tau$ be the infimum of the ratios of the measures of children to those of
their parents, as in \eqref{pre:child}. With absolute implied constants we have
$$
 J_\lambda(S^df)\lesssim\tau^{-1/2}J_\lambda(N^df),\quad
 J_\lambda(S^d_{\mathrm{H}}f)\lesssim\tau^{-1}J_\lambda(N^df)
$$
and, if $\mu(X)=\infty$,
$$
 J_\lambda(N^df)\lesssim\tau^{-1/2}J_\lambda(S^df),\quad
 J_\lambda(N^df)\le5J_\lambda(S^d_{\mathrm{H}}f).
$$
Here all four powers of $\tau^{-1}$ are sharp on the class of dyadic grids (see
Subsection~\ref{sec:child-dependence}).
\end{theorem}

The main algebraic identity in our proof comes from the refinement formula of \cite{AH},
$$
 s_\alpha^k=\sum_\gamma p_{\alpha\gamma}^k s_\gamma^{k+1},\quad
 p_{\alpha\gamma}^k=s_\alpha^k(z_\gamma^{k+1}),\quad
 q_{\alpha\gamma}^k=\frac{p_{\alpha\gamma}^k m_\gamma^{k+1}}{m_\alpha^k},
$$
where $z_\gamma^{k+1}$ is the knot of $s_\gamma^{k+1}$. Multiplying this identity by
$1$ and by $f$, integrating over $X$ and dividing by $m_\alpha^k$, we find
$$
 \sum_\gamma q_{\alpha\gamma}^k=1,\quad
 \sum_\gamma q_{\alpha\gamma}^k u_\gamma^{k+1}=u_\alpha^k .
$$
Consequently,
\begin{equation}\label{keyestimate}
 \sum_\gamma q_{\alpha\gamma}^k|u_\gamma^{k+1}-u_\alpha^k|^2
 =\sum_\gamma q_{\alpha\gamma}^k|u_\gamma^{k+1}|^2-|u_\alpha^k|^2.
\end{equation}
Multiplying by $m_\alpha^k$ and summing in $\alpha$, we have for $f\in L^2(X)$
\begin{equation}\label{eq:spline-positive}
 \langle(P_{k+1}-P_k)f,f\rangle
 =\sum_{\alpha,\gamma}m_\alpha^k q_{\alpha\gamma}^k|u_\gamma^{k+1}-u_\alpha^k|^2\ge0,
\end{equation}
where $\sum_\alpha m_\alpha^k q_{\alpha\gamma}^k=m_\gamma^{k+1}$ and
$\langle P_k f,f\rangle=\sum_\alpha m_\alpha^k|u_\alpha^k|^2$.

In fact, we use \eqref{keyestimate} before summing over $\alpha$. Fix $K<L$ and let $\mathbb E_y$ be
the average over knot sequences $z_K,\ldots,z_L$ above $y$ from Subsection~\ref{pre:spline-labels}.
Under the joint measure $\pi_y(\omega)\,d\mu(y)$, the conditional expectation $E_k f$ with respect to
the labels up to level $k$ coincides with $u_\alpha^k=P_kf(z_\alpha^k)$ on $\{z_k=z_\alpha^k\}$.
Thus $P_kf(y)=\mathbb E_y(E_k f)$ and, whenever $K<k\le L$,
$$
 (P_k-P_{k-1})f(y)
 =\mathbb E_y\big[(E_k-E_{k-1})f\big]
 =\mathbb E_y\big[P_kf(z_k)-P_{k-1}f(z_{k-1})\big].
$$
Note that $z_k$ and $z_{k-1}$ need not be the same point. Estimating this difference by differences
at a common point is the main step in the reverse inequality.

\subsubsection{Several parameters}
Let $2\le n<\infty$ and let $(X_i,d_i,\mu_i)$, $1\le i\le n$, be spaces of homogeneous type.
On $X=\prod_{i=1}^n X_i$ with $\mu=\bigotimes_i\mu_i$, write
$$
 R_a(x;\boldsymbol t)=\prod_i B_i(x_i,at_i),\quad
 P_{\boldsymbol t}^{\mathrm{cont}}=\prod_i P^{i,\mathrm{cont}}_{t_i},\quad
 Q_{\boldsymbol t}=\prod_i Q^i_{t_i},
$$
where $\boldsymbol t=(t_1,\ldots,t_n)\in(0,\infty)^n$ and $P^{i,\mathrm{cont}}_{t_i},Q^i_{t_i}$ act in $X_i$.
The product area integral and the non-tangential maximal function are
\begin{equation}\label{eq:intro-S}
 (S_a^{\mathrm{cont}}f(x))^2
 =\int_{(0,\infty)^n}\frac{1}{\mu(R_a(x;\boldsymbol t))}
   \int_{R_a(x;\boldsymbol t)} |Q_{\boldsymbol t}f(y)|^2\,d\mu(y)
         \prod_{i=1}^n\frac{dt_i}{t_i}
\end{equation}
and
\begin{equation}\label{eq:intro-N}
 N_b^{\mathrm{cont}}f(x)
 =\sup_{\boldsymbol t\in(0,\infty)^n}\ \sup_{y\in R_b(x;\boldsymbol t)}
          |P_{\boldsymbol t}^{\mathrm{cont}}f(y)|.
\end{equation}
We also denote $\mathcal R f(x)=\sup_{\boldsymbol t\in(0,\infty)^n}|P_{\boldsymbol t}^{\mathrm{cont}}f(x)|$,
and let $A_i$ be the quasi-triangle constant of $X_i$.

Fix a dyadic system on each factor $X_i$. For $\boldsymbol k=(k_1,\ldots,k_n)\in\mathbb Z^n$ and
$\boldsymbol1=(1,\ldots,1)$, let $\mathbb E_{\boldsymbol k}=\prod_i\mathbb E^i_{k_i}$ and
$d_{\boldsymbol k}=\prod_i d^i_{k_i}$. Let
$N^df=\sup_{\boldsymbol k}|\mathbb E_{\boldsymbol k}f|$; the two dyadic square functions are
$$
 S^df=\left(\sum_{\boldsymbol k}|d_{\boldsymbol k}f|^2\right)^{1/2},\quad
 S^d_{\mathrm{H}}f=\left(\sum_{\boldsymbol k}
        \mathbb E_{\boldsymbol k-\boldsymbol1}|d_{\boldsymbol k}f|^2\right)^{1/2}.
$$
For the standard dyadic intervals in $\mathbb R$ and their products, $S^df=S^d_{\mathrm{H}}f$.
This is not true in general. Let a parent have two children of relative measures $1/3$ and $2/3$;
on them, a martingale difference takes the values $2$ and $-1$. Its square takes the values $4$ and $1$,
whereas its conditional second moment on the parent is $2$. On a dyadic rectangle $R$ the conditional second moment
is $\mu(R)^{-1}\sum_{\boldsymbol u}|\langle f,h_R^{\boldsymbol u}\rangle|^2$, the sum running over the
cancellative product Haar functions $h_R^{\boldsymbol u}$ on $R$ (see \eqref{eq:shared-haar-square}).

Let $\tau_i$ be the constant in \eqref{pre:child} for the dyadic grid on $X_i$. We write
$\tau=\prod_{i=1}^n\tau_i$.

\begin{theorem}\label{thm:shared-dyadic-fs}
Let $2\le n<\infty$, $a,b>0$ and $\lambda>0$. For $f\in L^1(X)\cup L^2(X)$,
\begin{equation}\label{eq:intro-FS}
 J_\lambda(S_a^{\mathrm{cont}}f)\le C_{n,a,b}J_\lambda(N_b^{\mathrm{cont}}f)
\end{equation}
and
\begin{equation}\label{eq:shared-dyadic-fs}
 J_\lambda(S^df)+J_\lambda(S^d_{\mathrm{H}}f)\le C_n\tau^{-1}J_\lambda(N^df).
\end{equation}
If $\mu_i(X_i)=\infty$ for every $i$, then
\begin{equation}\label{eq:reverse-continuous}
 J_\lambda(N_b^{\mathrm{cont}}f)\le C_{n,a,b}J_\lambda(S_a^{\mathrm{cont}}f)
\end{equation}
and
\begin{equation}\label{eq:reverse-dyadic-intro}
 J_\lambda(N^df)\le\min\{C_n\tau^{-1/2}J_\lambda(S^df),4^{n+1}J_\lambda(S^d_{\mathrm{H}}f)\},
\end{equation}
where $C_n$ in the dyadic estimates depends only on $n$.
Moreover, \eqref{eq:intro-FS} and \eqref{eq:reverse-continuous}
hold with $\mathcal R$ in place of $N_b^{\mathrm{cont}}$.
For the spline averages the dependence in each factor is as in Theorem~\ref{thm:intro}.
\end{theorem}

We remark that the power $\tau^{-1}$ in the joint estimate \eqref{eq:shared-dyadic-fs} is sharp (it is
needed already for the term $J_\lambda(S^d_{\mathrm{H}}f)$ alone). For $S^d$ the examples in
Subsection~\ref{sec:child-dependence} show that at least $\tau^{-1/2}$ is necessary; for $n\ge2$, however,
the optimal power in this forward estimate is still unknown to us. Both exponents $\tau^{-1/2}$ and $\tau^0$
in \eqref{eq:reverse-dyadic-intro} are sharp.

The reverse inequalities need $\mu_i(X_i)=\infty$ for every $i$ (for $n=1$ and $\mu(X)<\infty$ they fail
for $f\equiv1$). If $n\ge2$ and $\mu_1(X_1)<\infty$, let
$f=\mathbf1_{X_1}\otimes\bigotimes_{i=2}^n\mathbf1_{B_i}$ with balls $B_i\subseteq X_i$.
By $Q_t^1\mathbf1_{X_1}=d_k^1\mathbf1_{X_1}=0$ we have
$$
 S_a^{\mathrm{cont}}f=S^df=S^d_{\mathrm{H}}f=0 .
$$
On the other hand, from $P_t^{1,\mathrm{cont}}\mathbf1_{X_1}=\mathbb E_k^1\mathbf1_{X_1}=1$ and
differentiation in $X_2,\ldots,X_n$ we get
$$
 \min\{\mathcal R f,N_b^{\mathrm{cont}}f,N^df\}\ge |f|\quad\text{a.e.}
$$

Does a representation $P_k=\iota^*E_k\iota$ already force the forward distribution inequality? Here
$E_k$ are conditional expectations for one filtration and $\iota$ is the isometric embedding into the
larger space, so that $P_{k+1}\ge P_k$ as in \eqref{eq:spline-positive}. The answer is no:
Theorem~\ref{thm:kernel-failure} provides a fixed family of
commuting positive convolution operators of this form for which even \eqref{eq:fs-level-form} fails in
one parameter, and with ball averages in the second variable the same estimate fails for the operators
defined as in \eqref{eq:intro-S} and \eqref{eq:intro-N}. The kernels are symmetric, nonnegative, exponentially
decaying and H\"older regular, with integral $1$, and the sum over $k\in\mathbb Z$ of their $L^1$ distances from the
ball-average kernels can be made arbitrarily small. Nevertheless, there are compactly supported functions
$f_n$ with $n$ consecutive differences of modulus $1$ on most of the unit ball, whose maximal function
is at most $1$ off a set of measure tending to $0$. The conditional averages not controlled by
$N_{P,\beta}f_n$ are identified in Remark~\ref{rem:kernel-localization}.

\subsection{Maximal function characterizations of the product Hardy space}

For $F\ge0$ and $0<p<2$, by Tonelli's theorem,
\begin{align}\label{eq:layer-p}
 \int_0^\infty J_\lambda(F)\lambda^{p-3}\,d\lambda
 =& \int_X\bigg(\int_0^{F(x)}\lambda^{p-1}\,d\lambda
       +\int_{F(x)}^\infty F(x)^2\lambda^{p-3}\,d\lambda\bigg)d\mu(x)\notag\\
 =& \bigg(\frac1p+\frac1{2-p}\bigg)\int_X F^p\,d\mu
 =\frac{2}{p(2-p)}\int_X F^p\,d\mu .
\end{align}
In particular, if $\mu_i(X_i)=\infty$ for every $i$, taking $p=1$ in \eqref{eq:layer-p}
and applying Theorems~\ref{thm:intro} and~\ref{thm:shared-dyadic-fs}, we have
$$
 \|\mathcal R f\|_1\simeq\|N_b^{\mathrm{cont}}f\|_1\simeq\|S_a^{\mathrm{cont}}f\|_1,
 \quad f\in L^1(X)\cup L^2(X).
$$
In Section~\ref{sec:hardy} we compare $S_a^{\mathrm{cont}}f$ with the wavelet square function.
In one parameter $P_j-P_{j-1}$ vanishes on all wavelets of level $k\ge j$. Conversely, a wavelet
coefficient of level $k$ is expressed through the values of $P_{k+1}f$ at the knots of generation $k+1$
(atoms in the measure cause no difficulty in either step).

\begin{hardydefinition}
Let $X=\prod_{i=1}^n X_i$ ($1\le n<\infty$) be a product of spaces of homogeneous type with
$\mu_i(X_i)=\infty$ for each $i$. For $a>0$, let $H^1_{\mathrm{prod}}(X)$ be the completion of
$$
 \{f\in L^2(X): S_a^{\mathrm{cont}}f\in L^1(X)\}
 \quad\text{in the norm}\quad
 \|f\|_{H^1_{\mathrm{prod}}}=\|S_a^{\mathrm{cont}}f\|_1 .
$$
It is a norm by \eqref{eq:hardy-embedding}.
\end{hardydefinition}

In each $X_i$ we let $\psi_{Q_i}$ be the $L^2$-normalized Auscher--Hyt\"onen wavelets, built from the
same splines as $P_k^i$. A wavelet of level $k$ is indexed by the cube of generation $k+1$
centered at its new knot (as in Subsection~\ref{sec:area-hardy-spline}). For $R=\prod_i Q_i$ let
$\psi_R=\bigotimes_i\psi_{Q_i}$; the product wavelet square function is
\begin{equation}\label{eq:intro-wavesquare}
 Wf(x)=\left(\sum_R |\langle f,\psi_R\rangle|^2
                        \frac{\mathbf1_R(x)}{\mu(R)}\right)^{1/2}.
\end{equation}

\begin{theorem}\label{thm:hardy}
Let $1\le n<\infty$ and let $X=\prod_{i=1}^n X_i$ be a product of spaces of homogeneous type
with $\mu_i(X_i)=\infty$ for every $i$. With $W$ as in \eqref{eq:intro-wavesquare}, for every $a,b>0$,
\begin{align*}
 H^1_{\mathrm{prod}}(X)
 =& \left\{f\in L^1(X): \, \mathcal R f\in L^1(X)\right\}\\
 =& \left\{f\in L^1(X): \, N_b^{\mathrm{cont}}f\in L^1(X)\right\}\\
 =& \left\{f\in L^1(X): \, S_a^{\mathrm{cont}}f\in L^1(X)\right\}\\
 =& \left\{f\in L^1(X): \, Wf\in L^1(X)\right\}.
\end{align*}
Moreover, for $f\in H^1_{\mathrm{prod}}(X)$,
\begin{equation}\label{eq:intro-H}
 \|f\|_{H^1_{\mathrm{prod}}}\simeq \left\|\mathcal Rf \right\|_1\simeq \left \|N^{\mathrm{cont}}_b f\right \|_1
             \simeq \left \|S^{\mathrm{cont}}_a f \right \|_1\simeq \|Wf\|_1 .
\end{equation}
Up to equivalence of norms, this space is independent of $a$, of $\theta$ in
Subsection~\ref{pre:heights} and of the choice of the Auscher--Hyt\"onen splines and wavelets.
When $n=1$, it is the Coifman--Weiss atomic Hardy space.
It coincides, for every $n$, with the completion of finite sums of product wavelets
in the norm $\|Wf\|_1$. For $n=2$, the norm of Han, Li and Ward \cite[Definitions~4.7(a) and~5.1]{HLW}
(built on the same wavelet system) leads to the same completion.
\end{theorem}

We also show in Section~\ref{sec:hardy} that if $(\sum_R|c_R|^2\mathbf1_R/\mu(R))^{1/2}\in L^1(X)$,
then there is a unique $f\in L^1(X)$ with $\langle f,\psi_R\rangle=c_R$ for all $R$; the wavelet
series $\sum_R c_R\psi_R$ converges to $f$ in $H^1_{\mathrm{prod}}(X)$ and in $L^1(X)$.

\subsection{Endpoint and rearrangement estimates}

\subsubsection{The endpoint estimate}

Let $X=X_1\times X_2$ be a product of two spaces of homogeneous type, where atoms and finite measure are
permitted in each factor (and likewise in the rearrangement estimates below). We define
$\Phi(v)=v(1+\log^+v)$ for $v>0$ with $\Phi(0)=0$, and
$$
 L\log^+ L(X)=\Big\{f\ \text{measurable}:\, \int_X\Phi(|f|)\,d\mu<\infty\Big\}.
$$

\begin{theorem}\label{thm:intro-T}
Let $T$ be an $L^2$-bounded product Calder\'on--Zygmund operator on $X_1\times X_2$
in the sense of Subsection~\ref{pre:product-kernels}. Then for every $f\in L\log^+ L(X)$ and $\lambda>0$,
$$
 \mu\{|Tf|>\lambda\}\lesssim_T\int_X\Phi(|f|/\lambda)\,d\mu .
$$
\end{theorem}

The conclusion cannot in general be replaced by boundedness from $L\log^+ L(X)$ to $L^{1,\infty}(X)$.
For $T=H\otimes H$, the double Hilbert transform on $\mathbb R^2$, and $f=\mathbf1_{[0,1)^2}$,
the decreasing rearrangement of $|Tf|$ is bounded below by $c(\log t)/t$ for large $t$.
See Subsection~\ref{sec:sharp-powers}.

For endpoint estimates on product Hardy spaces and BMO see Han, Li and Lin \cite{HLL}.
Cowling, Lee, Li and Pipher \cite[Sections~4 and~5.3]{CLLP} proved the distribution estimate for
double Riesz transforms on products of stratified Lie groups; they noted that the same argument covers
Journ\'e-type product Calder\'on--Zygmund operators. We use \eqref{eq:shared-dyadic-fs} and
\eqref{eq:modular-trunc} in place of their good-$\lambda$ inequality \cite[(1.8)]{CLLP}. The product
Haar identity \eqref{eq:shared-haar-square} lets us group the Haar coefficients by the level sets of
$S^d_{\mathrm{H}}f$ (the version of Journ\'e's covering lemma \cite[Lemma~5.1]{HLPW} that we need is
proved in Section~\ref{czo:sec}). For a piece supported on $I\times J$ we integrate over the whole strip
$(I^*)^c\times X_2$ (with $I^*$ an enlargement of $I$), using the operator-valued kernel estimate and
the cancellation on $J$.

For the maximal and area functions the corresponding estimate holds in $n$ parameters, with
$\Phi(v)$ replaced by $v(1+\log^+v)^{n-1}$ (see Corollary~\ref{cor:modular-n}).

\subsubsection{Rearrangements and $L^p$ estimates}
With $u=f^*$ the decreasing rearrangement of $|f|$ with respect to $\mu$, we write for $t>0$
$$
 \mathcal Cu(t)=\frac1t\int_0^t u(s)\,ds\quad\text{and}\quad
 \mathcal C^*u(t)=\int_t^\infty u(s)\,\frac{ds}{s}.
$$
For $\alpha>0$ we use
$$
 (\mathcal C^*)^\alpha u(t)=\frac1{\Gamma(\alpha)}
 \int_t^\infty\big(\log(s/t)\big)^{\alpha-1}u(s)\,\frac{ds}{s}.
$$

\begin{theorem}\label{thm:spline-calderon}
On $X=\prod_{i=1}^nX_i$, $1\le n<\infty$, take $a,b>0$ and
$$
 N\in\left\{\mathcal R,N_b,N_b^{\mathrm{cont}},N^d\right\},\quad
 S\in\left\{S_a,S_a^{\mathrm{cont}},S^d,S^d_{\mathrm{H}}\right\},
$$
where $N_b$ and $S_a$ are defined at geometric heights in Subsection~\ref{pre:splines}.
For bounded measurable $f$ vanishing off a set of finite measure and $t>0$,
\begin{subequations}\label{eq:intro-rearr}
\begin{equation}\label{eq:calderon-spline-max}
 (Nf)^*(t)\le C_n\,\mathcal C^nu(t)
\end{equation}
and
\begin{equation}\label{eq:calderon-spline-area}
 (Sf)^*(t)\le C_n\,[\mathcal C^n+(\mathcal C^*)^{n/2}]u(t).
\end{equation}
For $n=2$ and $T$ as in Theorem~\ref{thm:intro-T},
\begin{equation}\label{eq:calderon-product-czo}
 (Tf)^*(t)\le C_T\,[\mathcal C^2+(\mathcal C^*)^2]u(t).
\end{equation}
\end{subequations}
Each estimate extends to all functions whose right-hand side is finite for every $t>0$
(for \eqref{eq:calderon-product-czo} we use the extension of $T$ by convergence in measure
in Section~\ref{sec:product-rearrangement}).
The constants may depend on the spaces, the systems and the apertures, and $C_T$ also on $T$.
In uniform estimates of the form \eqref{eq:intro-rearr} with $\mathcal C^\alpha$
and $(\mathcal C^*)^\beta$, one must have $\alpha\ge n$ in all three estimates,
$\beta\ge n/2$ for $S$ and $\beta\ge2$ for $T$, where $n=2$ for $T$.
\end{theorem}

In two parameters the estimate for the area integral involves only one application
of $\mathcal C^*$, whereas for $T$ we need two in general.
For $H\otimes H$ the upper bound in \eqref{eq:calderon-product-czo} is equivalent to that of
Sukochev, Tulenov and Zanin \cite[Theorem~1]{STZ}, since for decreasing $u\ge0$,
$$
 (\mathcal C+\mathcal C^*)^2u\simeq[\mathcal C^2+(\mathcal C^*)^2]u .
$$
Here the bound holds for all the operators in Theorem~\ref{thm:intro-T}.

\begin{corollary}\label{cor:intro-lp}
Let $1<p<\infty$ and $p'=p/(p-1)$. For $f\in L^p(X)$ and $N,S$ as in Theorem~\ref{thm:spline-calderon},
\begin{equation}\label{eq:intro-lp-area-max}
 \|Nf\|_p\le C_n(p')^n\|f\|_p\quad\text{and}\quad
 \|Sf\|_p\le C_n\big[(p')^n+p^{n/2}\big]\|f\|_p .
\end{equation}
For $n=2$ and $T$ as in Theorem~\ref{thm:intro-T},
\begin{equation}\label{eq:intro-lp-czo}
 \|Tf\|_p\le C_T\max\{p,p'\}^{2}\|f\|_p .
\end{equation}
The constants here do not depend on $p$. As $p\to1^+$ and as $p\to\infty$, the growth rates in
\eqref{eq:intro-lp-area-max} are optimal over the class of spaces and systems considered, while the
double Hilbert transform on $\mathbb R^2$ realizes both rates in \eqref{eq:intro-lp-czo}.
\end{corollary}

To see how the two summands in \eqref{eq:calderon-spline-area} arise, take $f$ bounded and supported
on a set of finite measure. With $c=f^*(t)$ and $h=\operatorname{sgn}(f)(|f|-c)_+$, we combine the distribution inequality
with \eqref{eq:calderon-spline-max} to get $(Sh)^*(t/2)\lesssim_n\mathcal C^nu(t)$, while on the
bounded part $f-h$ we apply the large-$p$ estimate layer by layer. On the layer
$\{|f|>s\}$ of measure $m_s$, $0<s<c$, we take
$$
 p=\max\{2,\log(2m_s/t)\},\quad (2m_s/t)^{1/p}\le e .
$$
The factors $p^{n/2}$ for $S$ and $p^2$ for $T$ lead, after integration in $s$, to
$(\mathcal C^*)^{n/2}u(t)$ and $(\mathcal C^*)^2u(t)$, respectively, up to a multiple of $u(t)$ (see
Section~\ref{sec:product-rearrangement} and \cite{Flag,Twisted}).

\subsection{Main steps in the distribution estimates}

For regular two-parameter martingales, local comparisons between square and maximal functions date back
to Brossard \cite{Brossard} (see Weisz \cite{Weisz} for Hardy space norm equivalences on regular
stochastic bases). Our main tool is Rey's summation by parts \cite[Theorems~A and~B]{Rey}, in the form
\eqref{restm:n-finite} where both adjacent averages are kept in each variable, together with the local
$L^2$ estimate in \cite[proof of Theorem~C]{Rey} for \eqref{eq:shared-dyadic-fs}.

\subsubsection{A common point for the spline averages}

To explain the idea, we first consider $n=2$, geometric heights and large $b$, with $E=\{N_b f\le\lambda\}$ and
$g=\mathbf1_E$. With $F_{k,l}=E_k^1E_l^2 f$ and $G_{k,l}=E_k^1E_l^2g$ on the label space, the mixed
term in \eqref{restm:bi-finite} contains the four averages $F_{k-i,l-j}$, $i,j\in\{0,1\}$.
If
$$
 G_{k,l}-G_{k-1,l}-G_{k,l-1}+G_{k-1,l-1}\ne0,
$$
then one of the four averages of $g$ is positive, hence the corresponding pair of splines is positive
at a point $w=(w_1,w_2)\in E$ and, by refinement, so are the two parent splines at $w_1$ and $w_2$.
It follows that all
four pairs of knots lie in the cone at $w$ (at their own scales), because every child knot lies in the
support of its parent spline. Consequently,
$$
 \max_{i,j\in\{0,1\}}|F_{k-i,l-j}|\le N_b f(w)\le\lambda .
$$
The same argument works for $n\ge2$: whenever the mixed difference of $g$ in the variables of a nonempty
$I\subseteq\{1,\ldots,n\}$ is nonzero, one point $w\in E$ controls all $2^{|I|}$ averages of $f$
in that term of \eqref{restm:n-finite}. Combining orthogonality with $g=1-\mathbf1_{E^c}$, one can bound the corresponding sum by
$2^{|I|}\lambda^2\mu(E^c)$ (before the factor $10^n$), and the term with $I=\varnothing$ by
$\int_E(N_b f)^2\,d\mu$ (see Subsection~\ref{sec:n-spline-forward}). The restriction on $b$ is removed
by \eqref{eq:radial-distribution}. Indeed, if $N_b^{\mathrm{cont}}f(x)>v$, then by convexity some nearby
tuple of knots carries a spline average of modulus larger than $v$; since this average is constant on a
product of inner balls around those knots, doubling yields $M_s\mathbf1_{\{\mathcal Rf>v\}}(x)\ge c_b>0$.

\subsubsection{The reverse estimate for splines}

Chen \cite[Theorem~1.1]{ChenReverse} proved the reverse distribution inequality on
$\mathbb R^{d_1}\times\mathbb R^{d_2}$ for $f\in L^2$ with the full mixed gradient of the product
Poisson integral (for splines, differences in the heights suffice). Recall that $D_j=P_j-P_{j-1}$.
If $\mu(X)=\infty$ in one factor and $z_-,z_+$ are consecutive knots on a string, then
$$
 P_kf(z_+)-P_{k-1}f(z_-)
 =D_kf(z_+)+\sum_{j<k}\big[D_jf(z_+)-D_jf(z_-)\big].
$$
Note that each knot value of $D_jf$ is bounded by a local $L^2$ average of $D_jf$ (see
\eqref{eq:spline-inner-values}) and that, for $j<k$, the H\"older continuity of the splines contributes
the summable factor $\delta^{(k-j)\eta}$. Iterating the one-variable estimate \eqref{eq:single-edge} in
all $n$ variables, we obtain \eqref{eq:n-spline-edge}, from which the local $L^2$ estimate
\eqref{eq:n-spline-reverse-local} follows (see Subsection~\ref{sec:n-spline-reverse}).

\subsubsection{The dependence on \texorpdfstring{$\tau$}{tau}}

In one parameter, we prove the $\tau^{-1/2}$ forward bound for $S^d$ by truncating $N^df$ at height
$r\lambda$ with $0<r\le1$. The level set $\{N^df>r\lambda\}$ contributes $r^{-2}J_\lambda(N^df)$, and
the parents having a child on which the average has modulus greater than $\lambda$ contribute
$(r^2/\tau)J_\lambda(N^df)$.
Choosing $r=\tau^{1/4}$ balances these two terms and leaves the factor $\tau^{-1/2}$.

For the reverse inequality with $S^d_{\mathrm{H}}$ let $E=\{S^d_{\mathrm{H}}f\le\lambda\}$. We keep
$d_{\boldsymbol k}f$ on each parent rectangle that meets $E$ in at least half its measure. Since the
conditional second moment is constant on each parent, the squared $L^2$ norms of the kept differences add
up to at most $2\int_E(S^d_{\mathrm{H}}f)^2\,d\mu$. For $S^d$ the same argument would need
$\{S^df\le\lambda\}$ to cover half of every child (dropping all other parents costs $\tau^{-1}$ in
measure). In Proposition~\ref{prop:reverse-square} this factor is reduced to $\tau^{-1/2}$: we count the
generations of those parents in a minimal set of variables and use induction in the others.

\subsection{Organization and notation}

This article is organized as follows. In Section~\ref{sec:preliminaries}, we recall some preliminaries
and construct the conditional expectations for the splines. Then we prove the dyadic and spline estimates
in Sections~\ref{sec:shared-dyadic} and~\ref{sec:spline-distribution}, respectively. Section~\ref{sec:kernel-limit} is
devoted to the convolution example and Section~\ref{sec:hardy} to the
Hardy space. The endpoint and rearrangement estimates are proved in Sections~\ref{czo:sec}
and~\ref{sec:product-rearrangement}. Finally, the Merryfield inequalities with sums over all dyadic levels
are proved in Appendix~\ref{app:merry}.

Functions may be complex valued, $\mathbb N_0=\{0,1,\ldots\}$, and multi-indices are compared
coordinatewise. An empty product of operators is the identity.
We use $\mathbb E_k,d_k$ for dyadic averages and differences, $E_k,\mathfrak d_k$
for their counterparts on the space of spline labels and $D_k=P_k-P_{k-1}$ for the spline differences.
The dyadic maximal operator $M^d$ is taken over cubes in one parameter and over rectangles
in several parameters. The operator $M_i^d$ acts only in $X_i$.
We write $A\lesssim B$ if $A\le CB$ for a constant $C$, and $A\simeq B$ if $A\lesssim B\lesssim A$.
Unless otherwise indicated, the constants may depend on the number of factors, the
structural constants of the spaces, the chosen systems and the apertures.

\section{Preliminaries}\label{sec:preliminaries}

\subsection{Systems of dyadic cubes}\label{pre:systems}

Let $(X,d_0,\mu_X)$ be a space of homogeneous type in the sense of Coifman and Weiss \cite{CW}, with
Borel regular measure $\mu_X$ (see \cite{AHAdd}). By Mac\'ias and Segovia \cite[proof of Theorem~2]{MS}
there are constants $L\ge1$, $0<\beta\le1$ and a quasi-metric $d$ on $X$ such that
$L^{-1}d_0\le d\le Ld_0$ and $d^\beta$ is a metric. We have
$$
 B_d(x,r/L)\subseteq B_{d_0}(x,r)\subseteq B_d(x,Lr).
$$
By doubling, these balls have comparable measures. For fixed underlying averages it follows that
$$
 S_{a/L,d}f\lesssim S_{a,d_0}f\lesssim S_{La,d}f
$$
and
$$
 N_{b/L,d}f\le N_{b,d_0}f\le N_{Lb,d}f
$$
provided the $d_0$-operators are measurable. The same comparisons hold at geometric and continuous
heights (also in each coordinate on product spaces). Therefore, from now on we may work with $d$ and write $B(x,r)=B_d(x,r)$.

Let $A_0\ge1$ and $C_\mu\ge1$ be the quasi-triangle and doubling constants, that is,
$$
 d(x,y)\le A_0[d(x,z)+d(z,y)],\quad
 0<\mu_X(B(x,2r))\le C_\mu\mu_X(B(x,r))<\infty.
$$
If $x_1,\ldots,x_m\in B(x,r)$ are $r/2$-separated, then the balls $B_j=B(x_j,r/(4A_0))$ are disjoint,
and by doubling
$$
 m\mu_X(B(x,r))\lesssim\sum_{j=1}^m\mu_X(B_j)
 =\mu_X\bigg(\bigcup_{j=1}^m B_j\bigg)\le\mu_X(B(x,2A_0r))\lesssim\mu_X(B(x,r)).
$$
A maximal such family therefore covers $B(x,r)$ by at most $N_0=N_0(A_0,C_\mu)$ balls of radius $r/2$.
Iterating on $B(o,m)$, $m=1,2,\ldots$, for a fixed point $o\in X$, we obtain a countable dense subset
of $X$. Hence $X$ is second countable (recall that $d^\beta$ is a metric) and $\mu_X$ is $\sigma$-finite.
On finite products the Borel $\sigma$-algebra coincides with the product Borel $\sigma$-algebra; we use
the completed product measure, so that every measurable set agrees with a Borel set off a Borel null set.

Observe that the strict upper level sets of $N_b$ and $N_b^{\mathrm{cont}}$ are unions of open balls or
of products of open balls, and that the cone indicators are jointly Borel in the centers, integration
variables and heights. Therefore, by Tonelli's theorem, the ball volumes and area integrals are measurable.
We write $\langle f,g\rangle=\int f\overline g\,d\mu$.

If $R=d(o,x)>0$, then by doubling
$$
 \mu_X(B(o,R))\lesssim\mu_X(B(x,R/(2A_0)))
 \le\mu_X(X\setminus B(o,R/(2A_0))).
$$
When $\mu_X(X)<\infty$, the right-hand side tends to $0$ as $R\to\infty$, which is impossible for
unbounded $X$. Therefore, $\mu_X(X)<\infty$ if and only if $X$ is bounded.

For sufficiently small $\delta\in(0,1)$, let $\mathcal D=\bigcup_{k\in\mathbb Z}\mathcal D_k$, with
$\mathcal D_k=\{Q^k_\alpha\}_\alpha$, be a system of half-open dyadic cubes as in Hyt\"onen and
Kairema \cite[Theorem~2.2]{HK}. Here each $\mathcal D_k$ is a countable Borel partition of $X$
refined by $\mathcal D_{k+1}$. We include the generation in the index of a cube: a child may equal its
parent as a subset, every generation is counted when forming ancestors, and whenever we select a maximal
cube as a subset we pick its coarsest admissible generation if one exists. Every $Q\in\mathcal D_k$
with center $c_Q$ and side length $\ell(Q)=\delta^k$ obeys
\begin{equation}\label{pre:cube-balls}
 B(c_Q,c_1\delta^k)\subseteq Q\subseteq B(c_Q,C_1\delta^k)=:B(Q),
 \quad 0<c_1\le C_1<\infty .
\end{equation}
Denote by $Q^k(x)$ the cube in $\mathcal D_k$ containing $x$ (which equals $X$ for all sufficiently
negative $k$ when $X$ is bounded). For any child $P\in\operatorname{ch}(Q)=\{P\in\mathcal D_{k+1}:P\subseteq Q\}$,
$$
 B(c_P,c_1\delta^{k+1})\subseteq P\subseteq Q\subseteq B(c_P,2A_0C_1\delta^k).
$$
Choosing $j\ge0$ with $2^jc_1\delta\ge2A_0C_1$ and applying doubling, we find
\begin{equation}\label{pre:child}
 \tau:=\inf_{Q\in\mathcal D}\ \inf_{P\in\operatorname{ch}(Q)}
 \frac{\mu_X(P)}{\mu_X(Q)}\ge C_\mu^{-j}>0 .
\end{equation}
In particular, $\#\operatorname{ch}(Q)\le\tau^{-1}$ (with these parameters chosen independently in
each factor). Note that our proofs of the dyadic estimates in Theorems~\ref{thm:intro}
and~\ref{thm:shared-dyadic-fs} rely solely on the nested partitions, \eqref{pre:child} and (for the
reverse direction) the divergence of ancestor measures; in particular, they cover the classical $m$-adic
grids on $\mathbb R$.

Furthermore, by \cite[Theorem~4.1]{HK} and \cite[Theorem~2.7]{KLPW}, for $0<\delta<(96A_0^6)^{-1}$ one
can find finitely many adjacent dyadic systems $\mathcal D^1,\ldots,\mathcal D^T$ such that every ball
$B(x,r)$ admits a cube $Q$ in one of them with
\begin{equation}\label{pre:adjacent}
 B(x,r)\subseteq Q\subseteq B(x,Cr).
\end{equation}
We write $M$ for the uncentered maximal operator over balls and $M^{\mathcal D^t}$ for the maximal
operator over $\mathcal D^t$, both acting on $|f|$. By \eqref{pre:cube-balls} and \eqref{pre:adjacent},
$$
 M^{\mathcal D^t}f\lesssim Mf\lesssim\max_{1\le s\le T}M^{\mathcal D^s}f .
$$
Restrict the dyadic maximal operator on one grid to generations $|k|\le K_0$ and denote it by $M_{K_0}$.
The maximal cubes on which the average of $|f|$ exceeds $v$ are disjoint and cover $\{M_{K_0}f>v\}$,
counting repeated cubes only at the coarsest generation. Hence
$$
 v\mu_X\{M_{K_0}f>v\}\le\int_{\{M_{K_0}f>v\}}|f|\,d\mu_X .
$$
Since $M_{K_0}f$ is a finite maximum of $L^p$ functions whenever $f\in L^p(X)$ ($1<p<\infty$), we have
\begin{align*}
 \|M_{K_0}f\|_p^p
 =& p\int_0^\infty v^{p-1}\mu_X\{M_{K_0}f>v\}\,dv\\
 \le& p\int_X |f(x)|\int_0^{M_{K_0}f(x)}v^{p-2}\,dv\,d\mu_X(x)\\
 =& p'\int_X |f|(M_{K_0}f)^{p-1}\,d\mu_X
 \le p'\|f\|_p\|M_{K_0}f\|_p^{p-1}.
\end{align*}
Letting $K_0\to\infty$, we get $\|M^{\mathcal D^t}f\|_p\le p'\|f\|_p$ on each grid. Hence $M$ is of
weak type $(1,1)$ and $\|Mf\|_p\lesssim p'\|f\|_p$. Continuous functions with bounded support are dense
in $L^1(X)$ \cite[Proposition~4.5]{AH}, \cite{AHAdd}; approximating on bounded sets, we also have the
differentiation theorem for $L^1_{\mathrm{loc}}(X)$.

On a product space, let $M_i$ act in $X_i$ and let $M_s$ be the uncentered strong maximal operator
over products of balls. Note that, for $M_i$, it suffices to take $d_i^{\beta_i}$-balls with rational
radii centered in a fixed countable dense set, since every ball is an increasing union of such balls.
Then by iteration we have
$$
 \|M_s f\|_p\le\|M_1\cdots M_n|f|\|_p\lesssim (p')^n\|f\|_p,\quad 1<p<\infty .
$$

\subsection{Haar functions and conditional expectations}\label{pre:haar}

Let $Q\in\mathcal D_k$ and $m=\#\operatorname{ch}(Q)$. We use the real Haar system
$h_Q^0=\mu_X(Q)^{-1/2}\mathbf1_Q,h_Q^1,\ldots,h_Q^{m-1}$ of \cite[Section~4]{KLPW}, which is an
orthonormal basis of the functions supported in $Q$ and constant on each child (in particular,
$h_Q^u$ has integral zero for $1\le u<m$).

For $0<\mu_X(A)<\infty$, write $\langle f\rangle_A=\mu_X(A)^{-1}\int_A f\,d\mu_X$
and $\mathbb E_Af=\langle f\rangle_A\mathbf1_A$.
The conditional expectation with respect to the $\sigma$-algebra generated by $\mathcal D_k$ is
$$
 \mathbb E_k f=\sum_{Q\in\mathcal D_k}\mathbb E_Q f .
$$
For $Q\in\mathcal D_k$, let $\Delta_Q f=\mathbf1_Q(\mathbb E_{k+1}-\mathbb E_k)f$.
Since $\mathbb E_Q f=\langle f,h_Q^0\rangle h_Q^0$, we have
\begin{equation}\label{pre:haar-proj}
 \Delta_Q f=\sum_{P\in\operatorname{ch}(Q)}
        (\langle f\rangle_P-\langle f\rangle_Q)\mathbf1_P
      =\sum_{u=1}^{m-1}\langle f,h_Q^u\rangle h_Q^u .
\end{equation}
In particular, $\Delta_Q f=0$ when $m=1$, and $d_k f=\sum_{Q\in\mathcal D_{k-1}}\Delta_Q f$.

By \eqref{pre:haar-proj}, for $K<L$,
$$
 \sum_{k=K}^{L-1}\sum_{Q\in\mathcal D_k}\Delta_Q f
 =\sum_{k=K}^{L-1}d_{k+1}f=\mathbb E_Lf-\mathbb E_Kf .
$$
At Lebesgue points of $f\in L^p(X)$, $1<p<\infty$, we have $\mathbb E_Lf\to f$ as $L\to\infty$
by \eqref{pre:cube-balls}. As $K\to-\infty$, either $Q^K(x)=X$ eventually or $\mu_X(X)=\infty$ and
$$
 |\mathbb E_K f(x)|\le\|f\|_p\mu_X(Q^K(x))^{-1/p}
 \lesssim\|f\|_p\mu_X(B(x,\delta^K))^{-1/p}\to0 .
$$
Since $M^{\mathcal D}f\in L^p$, both limits hold in $L^p$ by dominated convergence. Hence
\begin{equation}\label{pre:expansion}
 f=m_X(f)+\sum_{Q\in\mathcal D}\sum_{u=1}^{\#\operatorname{ch}(Q)-1}
                \langle f,h_Q^u\rangle h_Q^u,\quad
 m_X(f)=
 \begin{cases}
  \mu_X(X)^{-1}\int_X f\,d\mu_X,&\mu_X(X)<\infty,\\[3pt]
  0,&\mu_X(X)=\infty .
 \end{cases}
\end{equation}
Recall that the convergence is unconditional in $L^p$ (see \cite[Theorem~4.1]{KLPW}). For $p=2$ we
have by orthogonality
$$
 \sum_Q\|\Delta_Q f\|_2^2
 =\sum_Q\sum_{u=1}^{\#\operatorname{ch}(Q)-1}|\langle f,h_Q^u\rangle|^2
 =\|f-m_X(f)\|_2^2.
$$
If both factors have infinite measure, then by \eqref{pre:expansion} in each variable,
$f=\sum_{I,J}\Delta_I^1\Delta_J^2f$ in $L^2(X_1\times X_2)$ and
$$
 \sum_{I,J}\|\Delta_I^1\Delta_J^2f\|_2^2=\sum_J\|\Delta_J^2f\|_2^2=\|f\|_2^2 .
$$
In a factor with $\mu_i(X_i)<\infty$, the function $\mu_i(X_i)^{-1/2}\mathbf1_{X_i}$ is added to the
basis.

In $n$ parameters a child of $R=\prod_i Q_i$ is a product of one child of each $Q_i$. Thus a
rectangle of generation $\boldsymbol k$ has a unique parent, of generation $\boldsymbol k-\boldsymbol1$.
Let $h_R^{\boldsymbol u}=\bigotimes_i h_{Q_i}^{u_i}$ for $Q_i\in\mathcal D^i_{k_i-1}$ and
$1\le u_i<\#\operatorname{ch}(Q_i)$. By \eqref{pre:haar-proj} we have
$$
 \mathbf1_R d_{\boldsymbol k} f
 =\sum_{\boldsymbol u}\langle f,h_R^{\boldsymbol u}\rangle h_R^{\boldsymbol u}.
$$
Hence, by orthogonality, even when the children have unequal measures,
\begin{equation}\label{eq:shared-haar-square}
 (S^d_{\mathrm{H}}f)^2
 =\sum_{\boldsymbol k}\sum_{R}
       \frac{\mathbf1_R}{\mu(R)}\int_R|d_{\boldsymbol k}f|^2\,d\mu
 =\sum_R\sum_{\boldsymbol u}
       |\langle f,h_R^{\boldsymbol u}\rangle|^2\frac{\mathbf1_R}{\mu(R)},
\end{equation}
where in the middle sum $Q_i\in\mathcal D^i_{k_i-1}$ for each $i$.

\subsection{Conditional expectations and summation by parts}\label{pre:finite}

Let $\mathcal F_j$ be the $\sigma$-algebra generated by $\mathcal D_j$.
For $f$ locally integrable, write $f_j=\mathbb E_j f$. For any sequence $u=(u_j)_{j\in\mathbb Z}$,
write $d_j u=u_j-u_{j-1}$. In particular $d_j f=f_j-f_{j-1}$.

For $k\ge j$ we have $\mathbb E_j f_k=f_j$, and $\mathbb E_j(hf)=h\mathbb E_j f$ for $\mathcal F_j$-measurable
$h$ whenever $hf$ is locally integrable. In particular,
\begin{equation}\label{restm:variance}
 \mathbb E_{j-1}|d_j f|^2
 =\mathbb E_{j-1}|f_j|^2-|f_{j-1}|^2
 =\mathbb E_{j-1}(|f_j|^2-|f_{j-1}|^2).
\end{equation}
For $Q'\in\operatorname{ch}(Q)$ and $f\ge0$, by \eqref{pre:child},
\begin{equation}\label{restm:child}
 \langle f\rangle_{Q'}\le\frac{\mu_X(Q)}{\mu_X(Q')}\langle f\rangle_Q
 \le\tau^{-1}\langle f\rangle_Q .
\end{equation}

We include the calculation for the following version of Rey's martingale inequality
\cite[Theorem~A]{Rey}. We shall apply it to the dyadic averages and to the conditional expectations
associated with the splines in Subsection~\ref{pre:spline-labels}.

\begin{lemma}\label{restm:one-lemma}
Let $(f_j)_{j=a}^b$ and $(g_j)_{j=a}^b$ be martingales with respect to
the same filtration, with $f_j\in L^2$ and $g_j$ bounded. Then
\begin{equation}\label{restm:one-finite}
 \mathbb E_a \bigg(\sum_{a<j\le b} \left|d_j f\right|^2 \left|g_{j-1}\right|^2\bigg)
 \le 10\,\mathbb E_a \bigg(
 \left|f_b g_b\right|^2+
 \sum_{a<j\le b} \left(|f_j|^2+|f_{j-1}|^2\right) \left|d_jg \right|^2\bigg).
\end{equation}
On a dyadic grid the estimate also holds for $f_j=\mathbb E_j f$ and $g_j=\mathbb E_j g$
with $f,g\in L^2$.
\end{lemma}
\begin{proof}
Summing $d_j(uv)=(d_j u)v_{j-1}+u_jd_jv$ over $a<j\le b$, we obtain
\begin{equation}\label{restm:sumbyparts}
 \sum_{a<j\le b}(d_j u)v_{j-1}
 =u_bv_b-u_av_a-\sum_{a<j\le b}u_jd_jv .
\end{equation}
Let $u_j=|f_j|^2$ and $v_j=|g_j|^2$. Using $|d_j u|\le u_j+u_{j-1}$ and
$|d_j u|\le (|f_j|+|f_{j-1}|)|d_j f|$, we have
\begin{align*}
 |d_j u\,d_jv|
 =& |d_j u|\left||d_jg|^2+2\operatorname{Re}(\overline{g_{j-1}}d_jg)\right|\\
 \le& (u_j+u_{j-1})|d_jg|^2+2(|f_j|+|f_{j-1}|)|d_jf|\,|g_{j-1}|\,|d_jg|\\
 \le& \frac12|d_jf|^2v_{j-1}+5(u_j+u_{j-1})|d_jg|^2 .
\end{align*}
It follows from \eqref{restm:variance} and \eqref{restm:sumbyparts} that
\begin{align*}
 I:=& \mathbb E_a\sum_{a<j\le b}|d_j f|^2v_{j-1}
 =\mathbb E_a\sum_{a<j\le b}v_{j-1}\mathbb E_{j-1}(d_j u)\\
 =& \mathbb E_a\sum_{a<j\le b}v_{j-1}d_j u
 =\mathbb E_a\bigg(u_bv_b-u_av_a-\sum_{a<j\le b}u_jd_jv\bigg)\\
 =& \mathbb E_a\bigg(u_bv_b-u_av_a-\sum_{a<j\le b}u_{j-1}|d_jg|^2
                  -\sum_{a<j\le b}d_j u\,d_jv\bigg)\\
 \le& \mathbb E_a(u_bv_b)+\mathbb E_a\sum_{a<j\le b}|d_j u\,d_jv|\\
 \le& \mathbb E_a|f_bg_b|^2+\frac12 I
   +5\,\mathbb E_a\sum_{a<j\le b}(|f_j|^2+|f_{j-1}|^2)|d_jg|^2,
\end{align*}
where in the last equality we used $\mathbb E_{j-1}d_jv=\mathbb E_{j-1}|d_jg|^2$.
Subtracting $I/2$ proves \eqref{restm:one-finite}.

For dyadic averages of $f,g\in L^2$, we apply the above calculation on each
$Q\in\mathcal D_a$, since $Q$ has only finitely many descendants down to generation $b$.
\end{proof}

\subsection{Spline averages}\label{pre:splines}

Let $Z^k=\{z_\alpha^k\}_\alpha$ be the nested knot sets constructed by Auscher and Hyt\"onen
\cite[Sections~2 and~3]{AH} at scales $r_k=\delta^k$ (for $\delta$ sufficiently small), which also serve
as the centers of the reference cubes for the wavelets in Section~\ref{sec:hardy}. Because
$d(z_\alpha^k,z_\beta^k)\ge r_k$ whenever $\alpha\ne\beta$, the balls $B(z_\alpha^k,Cr_k)$ enjoy
bounded overlap for every fixed $C>0$. Moreover, \cite[Theorem~3.1]{AH} guarantees that
$\sum_\alpha s_\alpha^k=1$, $s_\alpha^k(z_\beta^k)=\mathbf1_{\{\alpha=\beta\}}$, and for suitable
constants $0<c<C_s$ and $0<\eta<1$,
$$
 \mathbf1_{B(z_\alpha^k,cr_k)}\le s_\alpha^k\le\mathbf1_{B(z_\alpha^k,C_s r_k)},\quad
 |s_\alpha^k(x)-s_\alpha^k(y)|\le C[d(x,y)/r_k]^\eta .
$$
By refinement and evaluation at $z_\beta^{k+1}$,
$$
 s_\alpha^k=\sum_\beta p_{\alpha\beta}^k s_\beta^{k+1},\quad
 p_{\alpha\beta}^k=s_\alpha^k(z_\beta^{k+1})\ge0,\quad
 \sum_\alpha p_{\alpha\beta}^k=\sum_\alpha s_\alpha^k(z_\beta^{k+1})=1 .
$$
If $p_{\alpha\beta}^k>0$, then $d(z_\alpha^k,z_\beta^{k+1})\le C_s r_k$ and
$s_\alpha^k\ge p_{\alpha\beta}^k s_\beta^{k+1}$. In particular,
$\{s_\beta^{k+1}>0\}\subseteq\{s_\alpha^k>0\}$.

With $m_\alpha^k=\int_X s_\alpha^k\,d\mu_X$, write
$$
 P_k f(x)=\sum_\alpha s_\alpha^k(x)\frac{1}{m_\alpha^k}
                 \int_Xs_\alpha^k(y)f(y)\,d\mu_X(y),\quad
 D_k=P_k-P_{k-1}.
$$
By refinement, $D_k f$ is a locally finite sum of splines at level $k$.
Since $s_\alpha^k=1$ and $s_\beta^k=0$ for $\beta\ne\alpha$ on $B(z_\alpha^k,cr_k)$,
\begin{equation}\label{eq:spline-inner-values}
 D_kf=\sum_\alpha D_kf(z_\alpha^k)s_\alpha^k,\quad
 D_kf(y)=D_kf(z_\alpha^k)\quad\text{for }y\in B(z_\alpha^k,cr_k).
\end{equation}

On $X=\prod_{i=1}^n X_i$ let $r_k^i=\delta_i^k$ and $R_{a,\boldsymbol k}(x)=\prod_i B_i(x_i,ar^i_{k_i})$.
At geometric heights the area integral and the non-tangential maximal function are
$$
 (S_a f(x))^2
 =\sum_{\boldsymbol k\in\mathbb Z^n}
   \frac{1}{\mu(R_{a,\boldsymbol k}(x))}
       \int_{R_{a,\boldsymbol k}(x)}
             |D_{k_1}^1\cdots D_{k_n}^n f(y)|^2\,d\mu(y)
$$
and
$$
 N_b f(x)=\sup_{\boldsymbol k\in\mathbb Z^n}
       \sup_{y\in R_{b,\boldsymbol k}(x)}
             |P_{k_1}^1\cdots P_{k_n}^n f(y)|.
$$

\begin{lemma}\label{lem:spline-ati}
In one variable, let $V_k(x)=\mu_X(B(x,r_k))$. Then the kernel $P_k(x,y)$ is symmetric and nonnegative
with $\int_X P_k(x,y)\,d\mu_X(y)=1$, and
$$
 P_k(x,y)\lesssim V_k(x)^{-1}\mathbf1_{\{d(x,y)\le Cr_k\}}.
$$
If $d(x,x')\le r_k$, then $|P_k(x,y)-P_k(x',y)|$ satisfies the same bound with an additional factor
$(d(x,x')/r_k)^\eta$. The same holds in $y$ (for $d(x,x'),d(y,y')\le r_k$ the mixed difference has
both factors). Moreover, the kernel $D_{k+1}(x,y)$ satisfies the same size and regularity estimates, has
integral $0$ in each variable and vanishes unless $d(x,Y^k)+d(y,Y^k)\le C'r_k$,
where $Y^k=\{z_\beta^{k+1}\}_\beta\setminus\{z_\alpha^k\}_\alpha$.

For $f\in L^2(X)$ we have $P_kf\to f$ in $L^2(X)$ as $k\to\infty$, and the limit in $L^2(X)$ as
$k\to-\infty$ is $0$ if $\mu_X(X)=\infty$ and $m_X(f)$ if $\mu_X(X)<\infty$.
\end{lemma}
\begin{proof}
Since $\sum_\alpha s_\alpha^k=1$ and $m_\alpha^k\simeq V_k(z_\alpha^k)$, we have $\int_X P_k(x,y)\,d\mu_X(y)=1$ and
$$
 P_k(x,y)=P_k(y,x)=\sum_\alpha\frac{s_\alpha^k(x)s_\alpha^k(y)}{m_\alpha^k}
 \le\frac{C}{V_k(x)}\mathbf1_{\{d(x,y)\le Cr_k\}} .
$$
Using the bounded overlap of $B(z_\alpha^k,Cr_k)$, we have for $d(x,x'),d(y,y')\le r_k$
\begin{align*}
 |P_k(x,y)-P_k(x',y)-P_k(x,y')+P_k(x',y')|
 \le& \sum_\alpha\frac{|s_\alpha^k(x)-s_\alpha^k(x')|\,|s_\alpha^k(y)-s_\alpha^k(y')|}{m_\alpha^k}\\
 \lesssim& \frac{1}{V_k(x)} \,\bigg(\frac{d(x,x')}{r_k}\bigg)^\eta
                    \bigg(\frac{d(y,y')}{r_k}\bigg)^\eta
                    \mathbf1_{\{d(x,y)\le C r_k\}} .
\end{align*}
The bound for $|P_k(x,y)-P_k(x',y)|$ is the same without the factor $(d(y,y')/r_k)^\eta$, and the
same estimates hold for $P_{k+1}$ at radius $r_k$ (with constants depending on $\delta$).

Keeping the same index for each old knot, we have by refinement
\begin{align*}
 s_\alpha^k
 =& \sum_{z_\beta^{k+1}\in Z^k}s_\alpha^k(z_\beta^{k+1})s_\beta^{k+1}
   +\sum_{z_\beta^{k+1}\in Y^k}s_\alpha^k(z_\beta^{k+1})s_\beta^{k+1}\\
 =& s_\alpha^{k+1}+\sum_{z_\beta^{k+1}\in Y^k}s_\alpha^k(z_\beta^{k+1})s_\beta^{k+1}.
\end{align*}
Now let $s_\alpha^k(x)+s_\alpha^{k+1}(x)>0$ and $s_\alpha^k(z_\beta^{k+1})>0$ for some $z_\beta^{k+1}\in Y^k$.
Then
$$
 d(x,Y^k)\le d(x,z_\beta^{k+1})
 \le A_0 \left[d(x,z_\alpha^k)+d(z_\alpha^k,z_\beta^{k+1}) \right] \le 2A_0C_s r_k .
$$
It follows that, if $d(x,Y^k)>2A_0C_s r_k$, then all the new splines vanish at $x$ and every old
knot contributing at $x$ satisfies $s_\alpha^k=s_\alpha^{k+1}$ on $X$ and $m_\alpha^k=m_\alpha^{k+1}$.
By symmetry,
$$
 D_{k+1}(x,y)\ne0\ \Longrightarrow\
 d(x,y)+d(x,Y^k)+d(y,Y^k)\le C'r_k .
$$
The same support condition holds for differences in either or both variables of step at most $r_k$,
with a larger $C'$. Consequently, the size and regularity estimates for $D_{k+1}$ at scale $r_k$ include the factor
$$
 \exp\left(- \left[d(x,y)+\max\left\{d(x,Y^k),d(y,Y^k)\right\} \right]/r_k \right)
$$
of \cite[Definition~2.4]{H}. If $Y^k$ is empty then $D_{k+1}=0$.
By symmetry and normalization the integral of $D_{k+1}$ in either variable is zero.

For $f\in L^q(X)$, $q=1,2$, we have $\sup_k|P_kf|\lesssim Mf$ and $P_kf(x)\to f(x)$ at every
Lebesgue point as $k\to\infty$. If $\mu_X(X)=\infty$, then
$$
 |P_k f(x)|\lesssim\frac{1}{V_k(x)}\int_{B(x,Cr_k)}|f|\,d\mu_X
 \lesssim\|f\|_q V_k(x)^{-1/q}\to0\quad(k\to-\infty).
$$
If $\mu_X(X)<\infty$, there is only one knot for $r_k>\operatorname{diam}X$, so $P_kf=m_X(f)$.
For $q=2$, by dominated convergence in $L^2(X)$,
$$
 \sum_{k=K}^{L-1}D_{k+1}f=P_Lf-P_Kf\to f-m_X(f)\quad(K\to-\infty,\ L\to\infty).
$$
Thus for $\mu_X(X)=\infty$, $\widehat P_k=P_{k+1}$ defines a $1$-exp-ATI (see \cite[Definition~2.8]{H}).
\end{proof}

\begin{lemma}\label{lem:local-aperture}
Let $n\ge1$ and $a,A>0$. There exists $\varepsilon=\varepsilon(a,A)>0$ such that
for every measurable $E$ with $\mu(E^c)<\infty$ and $f\in L^1(X)\cup L^2(X)$,
the set $E_1=\{M_s\mathbf1_{E^c}\le\varepsilon\}$ satisfies
$$
 \mu(E_1^c)\lesssim_{a,A}\mu(E^c),\quad
 \int_{E_1}(S_Af)^2\,d\mu\lesssim_{a,A}\int_E(S_af)^2\,d\mu .
$$
\end{lemma}
\begin{proof}
In view of the $L^2$ bound for $M_s$, we have
$$
 \mu(E_1^c)\le\varepsilon^{-2}\|M_s\mathbf1_{E^c}\|_2^2\lesssim\varepsilon^{-2}\mu(E^c).
$$
If $R_{A,\boldsymbol j}(y)$ meets $E_1$, then
$$
 \frac{\mu(E^c\cap R_{a,\boldsymbol j}(y))}{\mu(R_{a,\boldsymbol j}(y))}
 \le\varepsilon\frac{\mu(R_{\max(a,A),\boldsymbol j}(y))}{\mu(R_{a,\boldsymbol j}(y))}
 \le C_{a,A}\varepsilon\le\frac12
$$
for $\varepsilon$ sufficiently small. Thus for all $\boldsymbol j,y$,
$$
 \frac{\mu(E_1\cap R_{A,\boldsymbol j}(y))}{\mu(R_{A,\boldsymbol j}(y))}
 \le 2\frac{\mu(E\cap R_{a,\boldsymbol j}(y))}{\mu(R_{a,\boldsymbol j}(y))}.
$$
Writing $U_{\boldsymbol j}=D^1_{j_1}\cdots D^n_{j_n}f$, by Tonelli's theorem we have
\begin{align*}
 \int_{E_1}(S_Af)^2\,d\mu
 =& \sum_{\boldsymbol j}\int_X |U_{\boldsymbol j}(y)|^2
   \int_{E_1\cap R_{A,\boldsymbol j}(y)}\frac{d\mu(x)}{\mu(R_{A,\boldsymbol j}(x))}\,d\mu(y)\\
 \simeq& \sum_{\boldsymbol j}\int_X |U_{\boldsymbol j}(y)|^2
 \frac{\mu(E_1\cap R_{A,\boldsymbol j}(y))}{\mu(R_{A,\boldsymbol j}(y))}\,d\mu(y)\\
 \lesssim& \sum_{\boldsymbol j}\int_X |U_{\boldsymbol j}(y)|^2
 \frac{\mu(E\cap R_{a,\boldsymbol j}(y))}{\mu(R_{a,\boldsymbol j}(y))}\,d\mu(y)\\
 \simeq& \int_E(S_af)^2\,d\mu ,
\end{align*}
where we used $\mu(R_{b,\boldsymbol j}(x))\simeq\mu(R_{b,\boldsymbol j}(y))$
for $x\in R_{b,\boldsymbol j}(y)$, first with $b=A$ and then with $b=a$.
\end{proof}

\subsection{Continuous heights}\label{pre:heights}

In one variable choose $\theta\in C^\infty([0,1])$ nondecreasing, equal to zero near $0$ and one near $1$.
For $r_k\le t\le r_{k-1}$ let
$$
 v=\frac{\log(t/r_k)}{\log(1/\delta)},\quad
 P_t^{\mathrm{cont}}=(1-\theta(v))P_k+\theta(v)P_{k-1}.
$$
Then $P_{r_k}^{\mathrm{cont}}=P_k$ and
$$
 Q_t=t\partial_tP_t^{\mathrm{cont}}=-\frac{\theta'(v)}{\log(1/\delta)}D_k .
$$

With $Q_t^i=t\partial_tP^{i,\mathrm{cont}}_t$ and $c_0=\max_i\delta_i^{-1}$, for every finite $n$ we have
\begin{equation}\label{eq:spline-continuous-height}
 S_a f\lesssim S^{\mathrm{cont}}_a f\lesssim S_{c_0a}f,\quad
 N_b f\le N^{\mathrm{cont}}_b f\le N_{c_0b}f .
\end{equation}
Note that the balls $B(x,ar_k)\subseteq B(x,at)\subseteq B(x,c_0ar_k)$ have comparable measures
for $r_k\le t\le r_{k-1}$, which implies
\begin{align*}
 &\frac{1}{\mu_X(B(x,ar_k))}\int_{B(x,ar_k)}|D_k f(y)|^2\,d\mu_X(y)\\
 \lesssim& \int_{r_k}^{r_{k-1}}\frac{|\theta'(v)|^2}{\log^2(1/\delta)}
   \frac1{\mu_X(B(x,at))}\int_{B(x,at)}|D_k f(y)|^2\,d\mu_X(y)\,\frac{dt}t\\
 =& \int_{r_k}^{r_{k-1}}\frac1{\mu_X(B(x,at))}
   \int_{B(x,at)}|Q_t f(y)|^2\,d\mu_X(y)\,\frac{dt}{t}\\
 \lesssim& \frac1{\mu_X(B(x,c_0ar_k))}\int_{B(x,c_0ar_k)}|D_k f(y)|^2\,d\mu_X(y),
\end{align*}
where in both inequalities we used
$$
 \int_{r_k}^{r_{k-1}}\frac{|\theta'(v)|^2}{\log^2(1/\delta)}\,\frac{dt}t
 =\frac1{\log(1/\delta)}\int_0^1|\theta'(v)|^2\,dv>0 .
$$
Applying these estimates in each variable and summing over $\boldsymbol k$ proves the
comparison of the area integrals in \eqref{eq:spline-continuous-height}.
Write $P_{\boldsymbol k}=\prod_iP^i_{k_i}$. If $r_{k_i}^i\le t_i\le r_{k_i-1}^i$ and
$d_i(x_i,y_i)<bt_i\le c_0br_{k_i}^i$ for all $i$, then by convexity
$$
\left|P_{\boldsymbol t}^{\mathrm{cont}}f(y) \right|
 \le\max_{\boldsymbol e\in\{0,1\}^n}
\left|P_{\boldsymbol k-\boldsymbol e}f(y) \right|
 \le N_{c_0b} f(x).
$$
Note that the average is $P_{\boldsymbol k}f$ at $t_i=r_{k_i}^i$, whence $N_b f\le N_b^{\mathrm{cont}}f$
and $\mathcal R f(x)=\sup_{\boldsymbol k}|P_{\boldsymbol k}f(x)|$.

Our next claim is that, for $n\ge1$, $b>0$ and $v>0$,
\begin{equation}\label{eq:radial-distribution}
 \mu\left\{\mathcal Rf>v\right\}\le\mu \left \{N_b^{\mathrm{cont}}f>v\right\}
       \lesssim_b\mu \left \{\mathcal Rf>v\right\}.
\end{equation}
Let $E_v=\{\mathcal Rf>v\}$ and fix $x$ with $N_b^{\mathrm{cont}}f(x)>v$. In view of
\eqref{eq:spline-continuous-height}, one may pick $\boldsymbol k$ and
$y\in R_{c_0b,\boldsymbol k}(x)$ such that $|P_{\boldsymbol k}f(y)|>v$. Writing
$z_{\boldsymbol\alpha}=(z_{\alpha_1}^{1,k_1},\ldots,z_{\alpha_n}^{n,k_n})$ and using
$\sum_{\alpha_i}s_{\alpha_i}^{i,k_i}(y_i)=1$, we see that
$$
 v<|P_{\boldsymbol k}f(y)|
 \le\sum_{\boldsymbol\alpha}
   \bigg(\prod_i s_{\alpha_i}^{i,k_i}(y_i)\bigg)|P_{\boldsymbol k}f(z_{\boldsymbol\alpha})|
 \le \max_{\boldsymbol\alpha:\,\prod_i s_{\alpha_i}^{i,k_i}(y_i)>0}
       |P_{\boldsymbol k}f(z_{\boldsymbol\alpha})|.
$$
Let $\boldsymbol\alpha$ be a tuple at which this maximum is attained and $z_i=z_{\alpha_i}^{i,k_i}$.
Since $s_{\alpha_i}^{i,k_i}=1$ on $B_i(z_i,c_i r_{k_i}^i)$, the product
$\prod_i B_i(z_i,c_i r_{k_i}^i)$ is contained in $E_v$.
Moreover $d_i(x_i,z_i)\le A_i[d_i(x_i,y_i)+d_i(y_i,z_i)]<C_b r_{k_i}^i$. By doubling,
$$
 M_s\mathbf1_{E_v}(x)
 \ge\prod_i\frac{\mu_i(B_i(z_i,c_i r_{k_i}^i))}{\mu_i(B_i(z_i,C_b r_{k_i}^i))}
 \ge c_b>0 .
$$
We may assume that $\mu(E_v)<\infty$. By the $L^2$ boundedness of $M_s$,
$$
 \mu(E_v)\le\mu\{N_b^{\mathrm{cont}}f>v\}
 \le\mu\{M_s\mathbf1_{E_v}\ge c_b\}
 \le c_b^{-2}\|M_s\mathbf1_{E_v}\|_2^2\lesssim_b\mu(E_v).
$$
Multiplying by $2v$ and integrating over $0<v<\lambda$, we obtain
\begin{align*}
 J_\lambda(\mathcal R f)\le& J_\lambda(N_b f)\le J_\lambda(N_b^{\mathrm{cont}}f)\\
 =& 2\int_0^\lambda v\mu\{N_b^{\mathrm{cont}}f>v\}\,dv
 \lesssim_b 2\int_0^\lambda v\mu(E_v)\,dv=J_\lambda(\mathcal R f).
\end{align*}

\subsection{Conditional expectations for the spline averages}\label{pre:spline-labels}

Fix integers $K<L$. For each $y\in X$, we draw a label $a_L$ at level $L$ with probability $s^L_{a_L}(y)$
and then proceed upward to level $K$ by selecting a parent $a_j$ of $a_{j+1}$ with probability
$p^j_{a_j a_{j+1}}$ ($j=L-1,\ldots,K$). Because $\sum_{a_j}p^j_{a_j a_{j+1}}=1$, each string
$\omega=(a_K,\ldots,a_L)$ receives probability
$$
 \pi_y(\omega)=s^L_{a_L}(y)\prod_{j=K}^{L-1}p^j_{a_j a_{j+1}} .
$$
For a string $\omega=(a_K,\ldots,a_L)$, we write $z_j=z_{a_j}^j$, $\sigma_j=s_{a_j}^j$ and
$m_j=m^j_{a_j}$. On the space of pairs $(y,\omega)$, define the measure $\nu_X$ by
$$
 d\nu_X(y,\omega)=\pi_y(\omega)\,d\mu_X(y).
$$
Let $\mathbb E_y F=\sum_\omega\pi_y(\omega)F(y,\omega)$; then
$\int F\,d\nu_X=\int_X\mathbb E_y F\,d\mu_X$ for $F\in L^1(\nu_X)$. In particular, if $u=u(y)$ does
not depend on $\omega$, then $\int|u|^q\,d\nu_X=\int_X|u|^q\,d\mu_X$ for $1\le q<\infty$.

We denote by $E_j$ the conditional expectation with respect to $\sigma(a_K,\ldots,a_j)$ under $\nu_X$,
which fixes the prefix $\gamma=(a_K,\ldots,a_j)$ and integrates over $y$ and over the labels
$a_{j+1},\ldots,a_L$. Let $C_\gamma$ be the cylinder of strings with prefix $\gamma$. By the refinement identity one can check
that, with $p_\gamma=\prod_{m=K}^{j-1}p^m_{a_m a_{m+1}}$,
$$
 \mathbb E_y\mathbf1_{C_\gamma}=\sum_{\omega\in C_\gamma}\pi_y(\omega)=p_\gamma s^j_{a_j}(y),
 \quad \nu_X(C_\gamma)=p_\gamma m^j_{a_j}.
$$
If we sum over the prefixes ending at $a$, then
$$
 \sum_{\omega:\,a_j=a}\pi_y(\omega)
 =s_a^j(y)\sum_{\gamma:\,a_j=a}p_\gamma=s_a^j(y).
$$
Besides, when $j<L$ and $p_\gamma>0$, the forward transition probability under $\nu_X$ is
$$
 \frac{\nu_X(C_\gamma\cap\{a_{j+1}=b\})}{\nu_X(C_\gamma)}
 =\frac{p_\gamma p^j_{a_j b}m_b^{j+1}}{p_\gamma m^j_{a_j}}
 =q^j_{a_j b}.
$$
On each $C_\gamma$ of positive measure,
$$
 E_j u=\frac{\int_{C_\gamma}u\,d\nu_X}{\nu_X(C_\gamma)}
 =\frac{p_\gamma}{p_\gamma m^j_{a_j}}\int_X s^j_{a_j}(w)u(w)\,d\mu_X(w)
 =P_j u(z^j_{a_j}).
$$
In particular,
$$
 \mathbb E_y(E_j u)
 =\sum_a\bigg(\sum_{\omega:\,a_j=a}\pi_y(\omega)\bigg)P_j u(z^j_a)
 =\sum_a s_a^j(y)P_j u(z^j_a)=P_j u(y).
$$
If $F=F(y,\omega)$ also depends on $\omega$ (as in the reverse estimate), then, canceling $p_\gamma$ and summing over
the prefixes with final label $a_j=a$, we obtain
\begin{align}\label{eq:spline-prefix-average}
 \mathbb E_y(E_j F)
 =& \sum_{\gamma:\,p_\gamma>0}\frac{\mathbb E_y\mathbf1_{C_\gamma}}{\nu_X(C_\gamma)}
              \int_{C_\gamma}F\,d\nu_X
 =\sum_{\gamma:\,p_\gamma>0}\frac{p_\gamma s^j_{a_j}(y)}{p_\gamma m^j_{a_j}}
              \int_{C_\gamma}F\,d\nu_X\notag\\
 =& \sum_a\frac{s_a^j(y)}{m_a^j}\int_{\{a_j=a\}}F\,d\nu_X ,
\end{align}
valid for $L^1$, $L^2$ and bounded $F$, because $\nu_X(C_\gamma)<\infty$ and each $\pi_y$ has
finite support.

On the product $X=\prod_{i=1}^nX_i$ we take $\nu=\bigotimes_i\nu_{X_i}$; then $\mathbb E_y$ averages over
the $n$-tuples of strings above $y$ (we denote by $z_j^i,\sigma_j^i,m_j^i$ the knot, the spline and its
integral in the $i$th variable). In two variables, for example, with $g=\mathbf1_E$ and $K\le k,l\le L$
we have
$$
 F_{k,l}=E^1_kE^2_l f=P^1_kP^2_l f(z^1_k,z^2_l)
$$
and
$$
 G_{k,l}=E^1_kE^2_l g=\frac{1}{m^1_km^2_l}\int_E\sigma_k^1(w_1)\sigma_l^2(w_2)\,d\mu(w).
$$
By the one-variable formula, applied in each variable in turn, for $K\le k_i\le L$ we have
$$
 \mathbb E_y(E^1_{k_1}\cdots E^n_{k_n}f)=(P^1_{k_1}\cdots P^n_{k_n}f)(y).
$$
Writing $\mathfrak d_j^i=E_j^i-E_{j-1}^i$, we have by Jensen's inequality for $K<k_i\le L$,
\begin{equation}\label{eq:spline-jensen}
\left|(D^1_{k_1}\cdots D^n_{k_n}f)(y) \right|^2
 =\left|\mathbb E_y(\mathfrak d^1_{k_1}\cdots \mathfrak d^n_{k_n}f) \right|^2
 \le\mathbb E_y \left|\mathfrak d^1_{k_1}\cdots \mathfrak d^n_{k_n}f \right|^2 .
\end{equation}

\section{Dyadic distribution inequalities}\label{sec:shared-dyadic}

We prove the dyadic estimates in Theorems~\ref{thm:intro} and~\ref{thm:shared-dyadic-fs}.
We first prove the finite sum inequality used here and in Section~\ref{sec:spline-distribution}.
The corresponding inequalities over all dyadic levels are proved in Appendix~\ref{app:merry}.

\subsection{Summation by parts over a finite rectangle}\label{sec:finite-sums}

Let $J=\{1,\ldots,n\}$. In this subsection $\mathbb E^i_j$ denotes either a dyadic average or the
conditional expectation $E^i_j$ of Subsection~\ref{pre:spline-labels}, and
$d^i_j=\mathbb E^i_j-\mathbb E^i_{j-1}$. We use $\mu$ for the corresponding product measure.
For $\boldsymbol k\in\mathbb Z^n$ write
$\mathbb E_{\boldsymbol k}=\prod_{i\in J}\mathbb E^i_{k_i}$ and
$f_{\boldsymbol k}=\mathbb E_{\boldsymbol k}f$. For $\boldsymbol a<\boldsymbol b$ and $I\subseteq J$, let
$$
 \square_I(\boldsymbol a,\boldsymbol b)
 =\{\boldsymbol k\in\mathbb Z^n:
      a_i<k_i\le b_i\ (i\in I),\ k_i=b_i\ (i\notin I)\}.
$$
Thus $\square_\varnothing=\{\boldsymbol b\}$. Let
$$
 d_Ig_{\boldsymbol k}
 =\bigg(\prod_{i\in I}d^i_{k_i}\bigg)\,
  \bigg(\prod_{i\notin I}\mathbb E^i_{k_i}\bigg)g,\quad
 d_\varnothing g_{\boldsymbol k}=g_{\boldsymbol k}.
$$
We extend every $\boldsymbol e\in\{0,1\}^{I}$ by $0$ outside $I$.

As in \cite[Theorem~B]{Rey}, we iterate \eqref{restm:one-finite} from \cite[Theorem~A]{Rey} one variable
at a time. For $i\notin I$, both $f$ and $g$ stay averaged at level $b_i$. For $i\in I$, the difference
of $g$ at level $k_i$ is paired with the two averages of $f$ at levels $k_i$ and $k_i-1$, which in
Subsection~\ref{sec:n-spline-forward} allows one point of $\{N_bf\le\lambda\}$ to control all
$2^{|I|}$ averages of $f$ whenever $d_Ig_{\boldsymbol k}\ne0$.
\begin{lemma}\label{restm:n-lemma}
Whenever $f\in L^2$ and $g\in L^\infty$, we have
\begin{equation}\label{restm:n-finite}
 \int\sum_{\boldsymbol k\in\square_J(\boldsymbol a,\boldsymbol b)}
 |d_J f_{\boldsymbol k}|^2|g_{\boldsymbol k-\boldsymbol1}|^2\,d\mu
 \le 10^n\sum_{I\subseteq J}\int
 \sum_{\boldsymbol k\in\square_I(\boldsymbol a,\boldsymbol b)}
 \bigg(\sum_{\boldsymbol e\in\{0,1\}^{I}}|f_{\boldsymbol k-\boldsymbol e}|^2\bigg)
                   \left|d_I g_{\boldsymbol k} \right|^2\,d\mu .
\end{equation}
On dyadic grids, the same bound remains valid for $f,g\in L^2$.
\end{lemma}
\begin{proof}
The case $n=1$ follows immediately by integrating \eqref{restm:one-finite}. Assuming $n\ge2$, we write
$J'=\{1,\ldots,n-1\}$, $\boldsymbol a=(\boldsymbol a',a_n)$, $\boldsymbol b=(\boldsymbol b',b_n)$,
$\boldsymbol k=(\boldsymbol k',r)$, $b=b_n$ and $\square'_I=\square_I(\boldsymbol a',\boldsymbol b')$
for $I\subseteq J'$. For each fixed $\boldsymbol k'$, we apply \eqref{restm:one-finite} in $x_n$ to
$(d_{J'}f_{(\boldsymbol k',r)})_{r=a_n}^b$ and $(g_{(\boldsymbol k'-\boldsymbol1,r)})_{r=a_n}^b$.
Integrating and using induction in the remaining variables, we obtain
\begin{align*}
 &\int\sum_{\boldsymbol k\in\square_J(\boldsymbol a,\boldsymbol b)}
  |d_J f_{\boldsymbol k}|^2 |g_{\boldsymbol k-\boldsymbol1}|^2\,d\mu\\
 \le& 10\int\sum_{\boldsymbol k'\in\square'_{J'}}
     |d_{J'}f_{(\boldsymbol k',b)}|^2|g_{(\boldsymbol k'-\boldsymbol1,b)}|^2\,d\mu\\
 &\quad+10\sum_{a_n<r\le b}\sum_{e=0}^1
  \int\sum_{\boldsymbol k'\in\square'_{J'}}|d_{J'} f_{(\boldsymbol k',r-e)}|^2
             |d_{\{n\}} g_{(\boldsymbol k'-\boldsymbol1,r)}|^2\,d\mu\\
 \le& 10^n\sum_{I\subseteq J'}\int\sum_{\boldsymbol k'\in\square'_I}
 \sum_{\boldsymbol e'\in\{0,1\}^I}
 |f_{(\boldsymbol k'-\boldsymbol e',b)}|^2 |d_I g_{(\boldsymbol k',b)}|^2\,d\mu\\
 &\quad+10^n\sum_{I\subseteq J'}\sum_{a_n<r\le b}\sum_{e=0}^1
 \int\sum_{\boldsymbol k'\in\square'_I}\sum_{\boldsymbol e'\in\{0,1\}^I}
 |f_{(\boldsymbol k'-\boldsymbol e',r-e)}|^2 |d_{I\cup\{n\}}g_{(\boldsymbol k',r)}|^2\,d\mu\\
 =& 10^n\sum_{I\subseteq J}\int
    \sum_{\boldsymbol k\in\square_I(\boldsymbol a,\boldsymbol b)}
    \bigg(\sum_{\boldsymbol e\in\{0,1\}^{I}}|f_{\boldsymbol k-\boldsymbol e}|^2\bigg)
    |d_Ig_{\boldsymbol k}|^2\,d\mu ,
\end{align*}
where in the second inequality we applied the induction hypothesis to
$(\mathbb E^n_b f,\mathbb E^n_b g)$ and $(\mathbb E^n_{r-e}f,d^n_rg)$, respectively.
In the last equality the terms with $n\in I$ come from the second sum with $\boldsymbol e=(\boldsymbol e',e)$.

For the spline filtrations of Subsection~\ref{pre:spline-labels}, \eqref{restm:one-finite} applies
and the expectations commute by Fubini's theorem. For dyadic averages of $f,g\in L^2$ we may replace
$g$ by $g_{\boldsymbol b}$ on each rectangle of generation $\boldsymbol a$, since
$g_{\boldsymbol b}$ takes only finitely many values there and
$\mathbb E_{\boldsymbol k}g_{\boldsymbol b}=g_{\boldsymbol k}$ for $\boldsymbol k\le\boldsymbol b$.
\end{proof}

When $n=2$, writing $f_{kl}=\mathbb E_k^1\mathbb E_l^2 f$, $g_{kl}=\mathbb E_k^1\mathbb E_l^2 g$, and
letting $\Delta_1,\Delta_2$ be the backward differences in $k,l$ over $a<k\le b$ and $c<l\le d$,
inequality \eqref{restm:n-finite} takes the form
\begin{align}\label{restm:bi-finite}
 &\int\sum_{k,l}|\Delta_1\Delta_2 f_{kl}|^2|g_{k-1,l-1}|^2\,d\mu\notag\\
 \le& 100\int\bigg\{|f_{bd}g_{bd}|^2+
   \sum_k (|f_{kd}|^2+|f_{k-1,d}|^2)|\Delta_1g_{kd}|^2\notag\\
 &\quad+
   \sum_l (|f_{bl}|^2+|f_{b,l-1}|^2)|\Delta_2g_{bl}|^2
   +\sum_{k,l}\sum_{i,j=0}^1|f_{k-i,l-j}|^2
                           |\Delta_1\Delta_2 g_{kl}|^2\bigg\}\,d\mu .
\end{align}

\subsection{The one-parameter estimates}

For the ordinary square function the argument in several parameters would cost $\tau^{-1}$
in the forward estimate, but in one parameter a second level $r$ brings the factor down to $\tau^{-1/2}$.
Fix a dyadic grid and let $f\in L^1(X)\cup L^2(X)$.
By homogeneity we may take $\lambda=1$. Fix $K<L$ and write
$$
 N_j=\max_{K\le i\le j}|f_i|,\quad
 S_j^2=\sum_{K<i\le j}|d_if|^2,\quad
 V_j=\sum_{K<i\le j}\mathbb E_{i-1}|d_if|^2 .
$$
Since $J_1$ is additive over disjoint sets, we may restrict $J_1$ to one cube $Q\in\mathcal D_K$ and
sum over all $Q\in\mathcal D_K$ at the end. On a fixed cube $Q\in\mathcal D_K$, all averages $f_j$
($K\le j\le L$) are bounded even for $f\in L^1(X)$. All sums in $j$ below are taken over $K<j\le L$.

\subsubsection{The forward inequalities}

Let $0<r\le1$ and write $B_j=\{N_{j-1}\le r,\ |f_j|\le1\}$. Denote by $C_j$ the union of all parents
in $\{N_{j-1}\le r\}$ that have a child on which $|f_j|>1$. The sets $\{N_{j-1}\le r,\ |f_j|>1\}$
are pairwise disjoint, so by \eqref{pre:child},
$$
 \sum_j\mu(C_j)\le\tau^{-1}\sum_j\mu\left \{N_{j-1}\le r,\ |f_j|>1\right \}
 \le\tau^{-1}\mu\{N_L>1\}.
$$
If $x\in B_j$, then $|f_i(x)|\le r$ for $K\le i<j$. Hence the indices with $x\in B_j$
form an initial segment, possibly empty. On each parent outside $C_j$, either
$N_{j-1}>r$ or $|f_j|\le1$ on every child. Hence
\begin{align*}
 Y:=& \sum_j\int_{B_j}|d_jf|^2\,d\mu
 =\int\sum_j\mathbf1_{B_j}(|f_j|^2-|f_{j-1}|^2)\,d\mu
 -2\operatorname{Re}\sum_j\int_{B_j}\overline{f_{j-1}}\,d_jf\,d\mu\\
 \le& \int\min\{N_L^2,1\}\,d\mu+2r\sum_j\int_{B_j\cap C_j}|d_jf|\,d\mu
 \le J_1(N_L)+2r\Big(\sum_j\mu(C_j)\Big)^{1/2}Y^{1/2}\\
 \le& J_1(N_L)+2r\tau^{-1/2}J_1(N_L)^{1/2}Y^{1/2}
 \le \frac12Y+(1+2r^2/\tau)J_1(N_L),
\end{align*}
where in the first inequality we telescoped up to the last index in the initial segment
and used cancellation on the parents outside $C_j$. As $\{N_L\le r\}\subseteq B_j$ for every $j$, we have
\begin{align*}
 J_1(S_L)
 \le& \mu\{N_L>r\}+\int_{\{N_L\le r\}}\sum_j|d_jf|^2\,d\mu\\
 \le& r^{-2}J_1(N_L)+Y
 \le(r^{-2}+2+4r^2/\tau)J_1(N_L)\lesssim\tau^{-1/2}J_1(N_L),
\end{align*}
where in the last step we took $r=\tau^{1/4}$ so that $r^{-2}=r^2/\tau=\tau^{-1/2}$.

Turning to $V_L$, we choose $r=1$ and note that every $B_j\setminus C_j$ is a union of parents
containing $\{N_L\le1\}\setminus\bigcup_i C_i$, so
\begin{align*}
 J_1(\sqrt{V_L})
 \le& \mu\{N_L>1\}+\sum_j\mu(C_j)+\sum_j\int_{B_j\setminus C_j}\mathbb E_{j-1}|d_jf|^2\,d\mu\\
 \le& (1+\tau^{-1})\mu\{N_L>1\}+\sum_j\int_{B_j\setminus C_j}|d_jf|^2\,d\mu\\
 \le& (1+\tau^{-1})J_1(N_L)+Y\lesssim\tau^{-1}J_1(N_L).
\end{align*}

\subsubsection{The reverse inequalities}

Denote $N_L^0=\max_{K<m\le L}|f_m-f_K|$. To estimate $N_L^0$ by $S_L$, we introduce
$$
 b_j=\mathbf1_{\{S_j\le1\}}d_jf,\quad a_j=\mathbb E_{j-1}b_j .
$$
Since $S_j$ is increasing in $j$ and $S_K=0$,
$$
 \sum_j|b_j|^2=\sum_j\mathbf1_{\{S_j\le1\}}(S_j^2-S_{j-1}^2)
 =\max_{\substack{K\le m\le L\\ S_m\le1}}S_m^2\le\min\{S_L^2,1\}.
$$
By cancellation, $a_j$ vanishes off the union $C'_j$
of parents on which $S_{j-1}\le1$ and at least one child satisfies $S_j>1$. As above,
$$
 \sum_j\mu(C'_j)\le\tau^{-1}\sum_j\mu\{S_{j-1}\le1<S_j\}=\tau^{-1}\mu\{S_L>1\}.
$$
Then the Cauchy--Schwarz inequality yields
\begin{align*}
 \sum_j\|a_j\|_1
 =& \sum_j\int_{C'_j}|\mathbb E_{j-1}b_j|\,d\mu
 \le \Big(\sum_j\mu(C'_j)\Big)^{1/2}\Big(\sum_j\|b_j\|_2^2\Big)^{1/2}\\
 \le& \tau^{-1/2}\mu\{S_L>1\}^{1/2}J_1(S_L)^{1/2}
 \le\tau^{-1/2}J_1(S_L).
\end{align*}
On $\{S_L\le1\}$ we have $d_jf=(b_j-a_j)+a_j$ for all $j$, and hence
\begin{align*}
 J_1(N_L^0)
 \le& \mu\{S_L>1\}
 +2\int\max_{K<m\le L}\bigg|\sum_{K<j\le m}(b_j-a_j)\bigg|^2d\mu
 +2\int\min\Big\{\Big(\sum_j|a_j|\Big)^2,1\Big\}\,d\mu\\
 \le& \mu\{S_L>1\}+8\Big\|\sum_j(b_j-a_j)\Big\|_2^2+2\sum_j\|a_j\|_1\\
 =& \mu\{S_L>1\}+8\sum_j\|b_j-a_j\|_2^2+2\sum_j\|a_j\|_1\\
 =& \mu\{S_L>1\}+8\sum_j\big(\|b_j\|_2^2-\|a_j\|_2^2\big)+2\sum_j\|a_j\|_1\\
 \le& (9+2\tau^{-1/2})J_1(S_L),
\end{align*}
where we used Doob's inequality for the partial sums of $b_j-a_j$ together with
$\min\{v^2,1\}\le v$ ($v\ge0$).

As for $V_L$, the indicator $w_j=\mathbf1_{\{V_j\le1\}}$ is already $\mathcal F_{j-1}$-measurable
(constant on each parent), so Doob's inequality can be applied directly:
\begin{align*}
 J_1(N_L^0)
 \le& \mu\{V_L>1\}+\int\max_{K<m\le L}\bigg|\sum_{K<j\le m}w_jd_jf\bigg|^2d\mu\\
 \le& \mu\{V_L>1\}+4\,\Big\|\sum_jw_jd_jf\Big\|_2^2\\
 =& \mu\{V_L>1\}+4\,\int\sum_j w_j\mathbb E_{j-1}|d_jf|^2\,d\mu\\
 =& \mu\{V_L>1\}+4\, \int\sum_j\mathbf1_{\{V_j\le1\}}(V_j-V_{j-1})\,d\mu\\
 \le& \mu\{V_L>1\}+4\,\int\min\{V_L,1\}\,d\mu\le5J_1(\sqrt{V_L}).
\end{align*}

Summing over the cubes in $\mathcal D_K$, taking $K=-L$ and letting $L\to\infty$, we obtain the forward
estimates by monotone convergence. If $\mu(X)=\infty$, then by \eqref{pre:cube-balls}
$$
 |N_L^0(x)-N_L(x)|\le|f_{-L}(x)|\le\|f\|_q\,\mu(Q^{-L}(x))^{-1/q}\to0,
 \quad f\in L^q(X),\quad q=1,2 .
$$
Hence $N_L^0\to N^df$ and the reverse estimates follow from Fatou's lemma (see
Subsection~\ref{sec:child-dependence} for their sharpness).

\subsection{The forward estimate in several parameters}

\begin{proof}[Proof of \eqref{eq:shared-dyadic-fs}]
Let $f\in L^1(X)\cup L^2(X)$ and $\lambda>0$, where we may assume that
$J_\lambda(N^df)<\infty$. Let
$$
 E_\lambda=\{N^df>\lambda\},\quad
 M^d v=\sup_{\boldsymbol k}\mathbb E_{\boldsymbol k}|v|.
$$
Starting from $U_0=E_\lambda$, we build $U_1,\ldots,U_n$ by applying the dyadic maximal operator
$M_i^d$ in $X_i$, one coordinate at a time:
$$
 U_i=\{M_i^d\mathbf1_{U_{i-1}}>\tau_i/2\},\quad i=1,\ldots,n .
$$
Let $R\subseteq E_\lambda$ be a dyadic rectangle and replace some of its sides by their parents.
At step $i$ the average of $\mathbf1_{U_{i-1}}$ is $1$ on an unchanged side and at least $\tau_i$ on a
parent side, so the enlarged rectangle lies in $U_n$. In particular $E_\lambda\subseteq U_n$, because
$E_\lambda$ is a union of dyadic rectangles. We define
$$
 E_\lambda^\dagger=U_n,\quad E_\lambda^{\ddagger}=\{M^d\mathbf1_{E_\lambda^\dagger}>1/2\},
 \quad \mathcal G=(E_\lambda^{\ddagger})^c .
$$
By the weak type $(1,1)$ bound in one variable and $\|M^d\|_{2\to2}\le2^n$,
\begin{equation}\label{restf:enlargements}
 \mu(E_\lambda^\dagger)\le\prod_{i=1}^n\frac2{\tau_i}\,\mu(E_\lambda)
 =2^n\tau^{-1}\mu(E_\lambda),\quad
 \mu(E_\lambda^{\ddagger})\le4^{n+1}\mu(E_\lambda^\dagger).
\end{equation}
We write $h=\mathbf1_{E_\lambda^\dagger}$ and $g=1-h$. On $\mathcal G$ we have
$g_{\boldsymbol k-\boldsymbol1}=1-h_{\boldsymbol k-\boldsymbol1}\ge1/2$, so
$$
 \mathbf1_{\mathcal G}+\mathbb E_{\boldsymbol k-\boldsymbol1}\mathbf1_{\mathcal G}
 \le4g_{\boldsymbol k-\boldsymbol1}^2
 +4\mathbb E_{\boldsymbol k-\boldsymbol1}g_{\boldsymbol k-\boldsymbol1}^2
 =8g_{\boldsymbol k-\boldsymbol1}^2.
$$

As in \cite[proof of Theorem~C]{Rey}, we first sum
$|d_{\boldsymbol k}f|^2g_{\boldsymbol k-\boldsymbol1}^2$ over finitely many scales. Fix $K<L$ and let
$\boldsymbol K=(K,\ldots,K)$, $\boldsymbol L=(L,\ldots,L)$. Then Lemma~\ref{restm:n-lemma} applies to
$f_{\boldsymbol L}$ and $g$ on each rectangle $R$ of generation $\boldsymbol K$ with the measure
$\mu|_R/\mu(R)$ (note that $f_{\boldsymbol L}$ takes only finitely many values on $R$, even for
$f\in L^1$), after which we multiply by $\mu(R)$ and sum over $R$. For $I=\varnothing$, since
$g^2=g\le\mathbf1_{E_\lambda^c}$,
$$
 \int |f_{\boldsymbol L}|^2g_{\boldsymbol L}^2\,d\mu
 \le \int |f_{\boldsymbol L}|^2\mathbb E_{\boldsymbol L}(g^2)\,d\mu
 =\int |f_{\boldsymbol L}|^2g\,d\mu
 \le\int_{E_\lambda^c}(N^df)^2\,d\mu .
$$

Now let $I\ne\varnothing$ and $\boldsymbol k\in\square_I(\boldsymbol K,\boldsymbol L)$.
For $x\in X$, let $R$ be the rectangle of generation $\boldsymbol k$ containing $x$; we obtain $P$
from $R$ by replacing its sides in $I$ by their parents.
If $|f_{\boldsymbol k-\boldsymbol e}(x)|>\lambda$ for some $\boldsymbol e\in\{0,1\}^I$,
then $R\subseteq E_\lambda$ and hence $P\subseteq E_\lambda^\dagger$.
Thus $g=0$ on $P$ and $d_Ig_{\boldsymbol k}(x)=0$.
Using $d_Ig_{\boldsymbol k}=-d_Ih_{\boldsymbol k}$ and orthogonality, we have
\begin{align*}
 \sum_{\boldsymbol k\in\square_I(\boldsymbol K,\boldsymbol L)}
  \int\bigg(\sum_{\boldsymbol e\in\{0,1\}^I}|f_{\boldsymbol k-\boldsymbol e}|^2\bigg)
  |d_Ig_{\boldsymbol k}|^2\,d\mu
 \le& 2^{|I|}\lambda^2
 \sum_{\boldsymbol k\in\square_I(\boldsymbol K,\boldsymbol L)}
       \|d_Ih_{\boldsymbol k}\|_2^2\\
 =& 2^{|I|}\lambda^2
 \bigg \|\prod_{i\in I} \left(\mathbb E_L^i-\mathbb E_K^i \right)
        \prod_{i\notin I}\mathbb E_L^i h\bigg\|_2^2
 \le 2^{|I|}\lambda^2\mu(E_\lambda^\dagger).
\end{align*}
Summing over $I$ in \eqref{restm:n-finite} and letting $K\to-\infty$ and $L\to\infty$, we have
\begin{align*}
 J_\lambda(S^df)+J_\lambda(S^d_{\mathrm{H}}f)
 &\le\int_{\mathcal G}\left[(S^df)^2+(S^d_{\mathrm{H}}f)^2\right]\,d\mu+2\lambda^2\mu(\mathcal G^c)\\
 &=\sum_{\boldsymbol k}\int|d_{\boldsymbol k}f|^2
    \big(\mathbf1_{\mathcal G}+\mathbb E_{\boldsymbol k-\boldsymbol1}\mathbf1_{\mathcal G}\big)\,d\mu
    +2\lambda^2\mu(\mathcal G^c)\\
 &\le8\sum_{\boldsymbol k}\int |d_{\boldsymbol k}f|^2g_{\boldsymbol k-\boldsymbol1}^2\,d\mu
       +2\lambda^2\mu(\mathcal G^c)\\
 &\le8\cdot10^n\bigg[\int_{E_\lambda^c}(N^df)^2\,d\mu+
    \lambda^2\mu(E_\lambda^\dagger)\sum_{\varnothing\ne I\subseteq J}2^{|I|}\bigg]
    +2\lambda^2\mu(\mathcal G^c)\\
 &\lesssim_n\int_{E_\lambda^c}(N^df)^2\,d\mu+\tau^{-1}\lambda^2\mu(E_\lambda)
 \le\tau^{-1}J_\lambda(N^df),
\end{align*}
where we used $\sum_{\varnothing\ne I\subseteq J}2^{|I|}=3^n-1$ and \eqref{restf:enlargements}.
\end{proof}

\subsection{The reverse estimates in several parameters}\label{sec:dyadic-reverse}

For the reverse estimates we need the following finite-sum bound for Hilbert space valued differences.
Its Hilbert space valued form allows us to keep part of the indices in $\ell^2$ and to argue by
induction on $n$.

\begin{proposition}\label{prop:reverse-square}
Let $n\ge1$, $K<L$, and let $\mathcal H$ be a Hilbert space. For each $\boldsymbol k\in\mathbb Z^n$
with $K<k_i\le L$ let $v_{\boldsymbol k}:X\to\mathcal H$ be constant on the dyadic rectangles of
generation $\boldsymbol k$, with $\mathbb E^i_{k_i-1}v_{\boldsymbol k}=0$ for $1\le i\le n$ (each
conditional expectation is a finite sum over the children of a parent). Let
$$
 V=\bigg(\sum_{\boldsymbol k}\|v_{\boldsymbol k}\|_{\mathcal H}^2\bigg)^{1/2},\quad
 V_{\mathrm{H}}=\bigg(\sum_{\boldsymbol k}\mathbb E_{\boldsymbol k-\boldsymbol1}
                 \|v_{\boldsymbol k}\|_{\mathcal H}^2\bigg)^{1/2},
 \quad
 F=\max_{K<m_i\le L}\bigg \|\sum_{K<k_i\le m_i}v_{\boldsymbol k}\bigg \|_{\mathcal H}.
$$
Then for every $\lambda>0$,
$$
 J_\lambda(F)\le4^{n+1}J_\lambda(V_{\mathrm{H}}),\quad
 J_\lambda(F)\le C_n\tau^{-1/2}J_\lambda(V).
$$
\end{proposition}
\begin{proof}
For simplicity we write $\|\cdot\|$ for $\|\cdot\|_{\mathcal H}$. Observe that if $w_{\boldsymbol k}$
is the indicator of a union
of parents, then $w_{\boldsymbol k}v_{\boldsymbol k}$ still has mean zero in each variable on its
parent, and hence
$$
 \mathbb E_{\boldsymbol m}(w_{\boldsymbol k}v_{\boldsymbol k})
 =\mathbf1_{\{k_i\le m_i\ \forall i\}}w_{\boldsymbol k}v_{\boldsymbol k}.
$$
Denote by $F_w$ the maximal function of the partial sums of $w_{\boldsymbol k}v_{\boldsymbol k}$. If the
right-hand side below is finite, then by Doob's inequality in each coordinate and orthogonality
\begin{align}\label{eq:dyadic-reverse-local}
 \int F_w^2\,d\mu
 =& \int\max_{K<m_i\le L}\bigg\|\mathbb E_{\boldsymbol m} \,
       \bigg(\sum_{\boldsymbol k}w_{\boldsymbol k}v_{\boldsymbol k}\bigg)\, \bigg\|^2d\mu\notag\\
 \le& 4^n\int \bigg \|\sum_{\boldsymbol k}w_{\boldsymbol k}v_{\boldsymbol k}\bigg\|^2d\mu
 =4^n\sum_{\boldsymbol k}\int w_{\boldsymbol k}\|v_{\boldsymbol k}\|^2\,d\mu .
\end{align}

Let $E=\{V_{\mathrm{H}}\le\lambda\}$. We take $w_{\boldsymbol k}=1$ on the parents $P$ with
$\mu(P\cap E)\ge\mu(P)/2$ and $w_{\boldsymbol k}=0$ elsewhere. If $M^d\mathbf1_{E^c}(x)\le1/2$, then
every parent containing $x$ meets $E$ in at least half its measure; thus $F(x)=F_w(x)$. By
\eqref{eq:dyadic-reverse-local} and the constancy of the conditional second moment on each parent,
\begin{align*}
 J_\lambda(F)
 \le& \lambda^2\mu\left\{M^d\mathbf1_{E^c}>1/2\right\}+\int F_w^2\,d\mu\\
 \le& 4^{n+1}\lambda^2\mu(E^c)
 +4^n\sum_{\boldsymbol k}\int w_{\boldsymbol k}\mathbb E_{\boldsymbol k-\boldsymbol1}
          \|v_{\boldsymbol k}\|^2\,d\mu\\
 \le& 4^{n+1}\lambda^2\mu(E^c)
 +2\cdot4^n\int_E\sum_{\boldsymbol k}\mathbb E_{\boldsymbol k-\boldsymbol1}\|v_{\boldsymbol k}\|^2\,d\mu\\
 =& 4^{n+1}\lambda^2\mu(E^c)+2\cdot4^n\int_E V_{\mathrm H}^2\,d\mu
 \le4^{n+1}J_\lambda(V_{\mathrm{H}}).
\end{align*}

The estimate for $V$ is proved by induction on $n$. For $n=0$ there is a single vector $v$
with $F=V=\|v\|$. Let $B=\{V>\lambda\}$ and assume that $J_\lambda(V)<\infty$. We call a parent $P$
good if $\mu(R\cap B)\le\mu(R)/2$ for every child $R\in\operatorname{ch}(P)$. Let
$F_{\mathrm{good}}$ be the maximal function restricted to good parents. Since $v_{\boldsymbol k}$ is
constant on each child $R$, we have by \eqref{eq:dyadic-reverse-local}
\begin{align*}
 \int F_{\mathrm{good}}^2\,d\mu
 \le& 4^n\sum_{\boldsymbol k}\sum_{P\ {\mathrm{good}}}\sum_{R\in\operatorname{ch}(P)}
          \int_R\|v_{\boldsymbol k}\|^2\,d\mu\\
 \le& 2\cdot4^n\sum_{\boldsymbol k}\sum_{P\ {\mathrm{good}}}\sum_{R\in\operatorname{ch}(P)}
          \int_{R\setminus B}\|v_{\boldsymbol k}\|^2\,d\mu
 \le2\cdot4^n\int_{B^c}V^2\,d\mu ,
\end{align*}
where $P$ ranges over the good parents of generation $\boldsymbol k-\boldsymbol1$.

\emph{Choice of the variables.}
Note that discarding a whole parent because of one bad child would lose a factor $\tau^{-1}$. To avoid
this, we pass to a child in a minimal set of coordinates, so that replacing any chosen side by its
parent leads to the density bound \eqref{eq:raised-side}, which allows us to count the generations that
occur in those coordinates (in the others we use induction). Let $\varepsilon=1/(4n^2)$ and
$$
 \Omega_0=\{M^d\mathbf1_B>1/2\},\quad
 \Omega_{j+1}=\{M^d\mathbf1_{\Omega_j}>\varepsilon\},\quad 0\le j<n .
$$
Then, by the $L^2$ bound for $M^d$, we have
$$
 \mu(\Omega_{j+1})\le\varepsilon^{-2}\|M^d\mathbf1_{\Omega_j}\|_2^2
 \le4^n\varepsilon^{-2}\mu(\Omega_j)\lesssim_n\mu(\Omega_0)\lesssim_n\mu(B).
$$
Every parent $P$ that is not good has a child $R$ with $\mu(R\cap B)>\mu(R)/2$, hence
$R\subseteq\Omega_0$. Write $P=P_I\times Q$, $Q=P_{I^c}$, where $I\subseteq\{1,\ldots,n\}$ has
the smallest size for which some product $C$ of one child of each side of $P_I$ satisfies
$$
 C\times Q\subseteq \Omega_{n-|I|}.
$$
For each such parent we fix one pair $(I,C)$. If $I=\varnothing$, then $P\subseteq\Omega_n$, so the
maximal function $F_\varnothing$ of these parents satisfies
$J_\lambda(F_\varnothing)\le\lambda^2\mu(\Omega_n)$.

Now let $I$ be nonempty and $W=\Omega_{n-|I|}$, with $\mu_I,\mu_{I^c}$ the measures in the
variables of $I$ and $I^c$ (an empty product is a one-point probability space). Denote by $C_i^+$,
$i\in I$, the rectangle obtained from $C$ by replacing its $i$th side with its parent. It follows from
the minimality of $|I|$ that
\begin{equation}\label{eq:raised-side}
 \mu\big((C_i^+\times Q)\cap W\big)\le\varepsilon\mu(C_i^+\times Q).
\end{equation}
Otherwise $C_i^+\times Q\subseteq \Omega_{n-|I|+1}$, which contradicts the choice of $I$.
In particular, each side of $C$ is a proper subset of its parent. Hence a cube that occurs in several
generations (see Subsection~\ref{pre:systems}) can be a side of $C$ only in the first of them.

\emph{Counting the generations in $I$.}
For each $C$ chosen for this $I$, let $\widehat C$ be its parent in all variables of $I$ and
$U_C$ the union of the rectangles $Q$ paired with $C$. Let $\tau_I=\prod_{i\in I}\tau_i$ and
$\tau_\varnothing=1$. We claim that
\begin{equation}\label{eq:count-parents}
 H_I(x):=\sum_C\mathbf1_{\widehat C}(x_I)\mathbf1_{U_C}(x_{I^c})
 \quad\text{satisfies}\quad
 \int H_I\,d\mu\lesssim_n\tau_I^{-1}\mu(B).
\end{equation}
For $y$ in the complementary variables write $W_y=\{z:(z,y)\in W\}$ and let
$$
 Y_C=\left\{y\in U_C:
 \mu_I(C_i^+\cap W_y)\le\frac{\mu_I(C_i^+)}{2n}\ \text{for every } i\in I\right\}.
$$
Let $Q$ be one of the rectangles in the union defining $U_C$. By Chebyshev's inequality and
\eqref{eq:raised-side},
\begin{align*}
 \mu_{I^c}(Q\setminus Y_C)
 \le& 2n\sum_{i\in I}\int_Q\frac{\mu_I(C_i^+\cap W_y)}{\mu_I(C_i^+)}\,d\mu_{I^c}(y)\\
 =& 2n\sum_{i\in I}\frac{\mu((C_i^+\times Q)\cap W)}{\mu_I(C_i^+)}
 \le 2n|I|\varepsilon\mu_{I^c}(Q)\le\frac12\mu_{I^c}(Q).
\end{align*}
Hence
$$
 \mu_{I^c}(U_C)\le\mu_{I^c}\{M^d_{I^c}\mathbf1_{Y_C}\ge1/2\}
 \le4\|M^d_{I^c}\mathbf1_{Y_C}\|_2^2\lesssim_n\mu_{I^c}(Y_C),
$$
where $M^d_{I^c}$ acts in the complementary variables (it is the identity if $I^c=\varnothing$).

Fix $y$ and write $\mathcal C_y=\{C:y\in Y_C\}$. Each $C\in\mathcal C_y$ lies in $W_y$.
For $i\in I$ let
$$
 C_i\times D_i=C\cap\bigcup_{\substack{C'\in\mathcal C_y\\ C_i\subsetneq C'_i}} C',
 \quad C(y)=C\setminus\bigcup_{i\in I}(C_i\times D_i).
$$
We have $\widehat C_i\times D_i\subseteq C_i^+\cap W_y$ (since $C_i\subsetneq C'_i$ implies
$\widehat C_i\subseteq C'_i$) and
$$
 \frac{\mu_I(C_i\times D_i)}{\mu_I(C)}
 =\frac{\mu_I(\widehat C_i\times D_i)}{\mu_I(C_i^+)}
 \le\frac{\mu_I(C_i^+\cap W_y)}{\mu_I(C_i^+)}\le\frac1{2n}.
$$
We conclude that $\mu_I(C(y))\ge(1-|I|/(2n))\mu_I(C)\ge\mu_I(C)/2$. Moreover, the sets $C(y)$ are disjoint,
because two distinct intersecting dyadic rectangles are strictly nested in at least one coordinate. Hence
\begin{align*}
 \int H_I\,d\mu
 &=\sum_C\mu_I(\widehat C) \, \mu_{I^c}(U_C)
 \lesssim_n\tau_I^{-1}\sum_C \mu_I(C) \, \mu_{I^c}(Y_C)\\
 &=\tau_I^{-1}\int\sum_{C:\,y\in Y_C}\mu_I(C)\,d\mu_{I^c}(y)
 \le2\tau_I^{-1}\int\sum_{C:\,y\in Y_C}\mu_I(C(y))\,d\mu_{I^c}(y)\\
 &\le2\tau_I^{-1}\int\mu_I(W_y)\,d\mu_{I^c}(y)
 =2\tau_I^{-1}\mu(W)\lesssim_n\tau_I^{-1}\mu(B),
\end{align*}
which proves \eqref{eq:count-parents}.

\emph{The remaining variables.}
Let $v_{\boldsymbol k}^I$ be the restriction of $v_{\boldsymbol k}$ to the union of parents assigned to
$I$, and denote its maximal function by $F_I$. Because each $C$ uniquely determines the generations in
$I$, at any $x$ at most $H_I(x)$ indices $\boldsymbol k_I$ can contribute a nonzero
$v_{\boldsymbol k}^I(x)$. Holding $x_I$ fixed, let $G_I$ be the maximal function of the rectangular
partial sums of $(v_{\boldsymbol k}^I)_{\boldsymbol k_I}$ in the variables of $I^c$, viewed as taking
values in $\ell^2((K,L]^I\cap\mathbb Z^I;\mathcal H)$. Applying Cauchy--Schwarz in $\boldsymbol k_I$,
we find
\begin{align*}
 F_I(x)^2
 =& \max_{\boldsymbol m} \, \bigg \|\sum_{K<k_i\le m_i,\,i\in I}
             \sum_{K<k_i\le m_i,\,i\notin I}v_{\boldsymbol k}^I(x)\bigg \|^2\\
 \le& H_I(x)\max_{\boldsymbol m_{I^c}}\sum_{\boldsymbol k_I}
 \bigg \|\sum_{K<k_i\le m_i,\,i\notin I}v_{\boldsymbol k}^I(x)\bigg\|^2
 =H_I(x)G_I(x)^2 .
\end{align*}
Notice that the assignment of parents depends only on the $\sigma$-algebra at level $k_i-1$ for every
$i\notin I$, so these $\ell^2$-valued vectors remain martingale differences in the complementary
coordinates.
Applying the induction hypothesis in these variables and integrating in $x_I$, we have
\begin{align*}
 J_\lambda(G_I)
 &\lesssim_n\tau_{I^c}^{-1/2}\int_X
 \min\bigg \{\sum_{\boldsymbol k_{I^c}}\sum_{\boldsymbol k_I}
              \|v_{\boldsymbol k}^I(x)\|^2,\lambda^2\bigg \}\, d\mu(x)\\
 &\le\tau_{I^c}^{-1/2}\int_X\min\{V^2,\lambda^2\}\,d\mu
 =\tau_{I^c}^{-1/2}J_\lambda(V).
\end{align*}
Taking $h=\tau_I^{-1/2}\ge1$, we have by \eqref{eq:count-parents}
\begin{align*}
 J_\lambda(F_I)
 &\le\lambda^2\mu\{H_I>h\}+\int_{\{H_I\le h\}}\min\{H_I G_I^2,\lambda^2\}\,d\mu\\
 &\le\lambda^2h^{-1}\int H_I\,d\mu+hJ_\lambda(G_I)\\
 &\lesssim_n\lambda^2h^{-1}\tau_I^{-1}\mu(B)+h\tau_{I^c}^{-1/2}J_\lambda(V)\\
 &\le\big(h^{-1}\tau_I^{-1}+h\tau_{I^c}^{-1/2}\big)J_\lambda(V)\\
 &=\big(\tau_I^{-1/2}+\tau^{-1/2}\big)J_\lambda(V)\le2\tau^{-1/2}J_\lambda(V),
\end{align*}
where we used $\lambda^2\mu(B)\le J_\lambda(V)$ and $\tau_I\tau_{I^c}=\tau$.
Since $\min\{F,\lambda\}\le F_{\mathrm{good}}+\sum_I\min\{F_I,\lambda\}$, the $L^2$ triangle
inequality implies
$$
 J_\lambda(F)^{1/2}
 \le\|F_{\mathrm{good}}\|_2+\sum_I J_\lambda(F_I)^{1/2}
 \lesssim_n\tau^{-1/4}J_\lambda(V)^{1/2},
$$
as desired.
\end{proof}

\begin{proof}[Proof of \eqref{eq:reverse-dyadic-intro}]
For $f\in L^q(X)$ ($q=1$ or $2$), applying Proposition~\ref{prop:reverse-square} with
$v_{\boldsymbol k}=d_{\boldsymbol k}f$ ensures $V\le S^df$ and $V_{\mathrm{H}}\le S^d_{\mathrm{H}}f$,
where
$$
 F_{K,L}:=F=\max_{K<m_i\le L}\bigg|\, \bigg[\prod_i(\mathbb E^i_{m_i}-\mathbb E^i_K)\bigg]f\, \bigg|.
$$
Choose $K=-L$, fix $x$, $\boldsymbol m$ and a nonempty $I\subseteq J$, and denote by $R_L(x)$ the
dyadic rectangle containing $x$ whose side has generation $-L$ for $i\in I$ and $m_i$ for $i\notin I$.
By \eqref{pre:cube-balls} and $\mu_i(X_i)=\infty$,
$$
 \mu_i(Q^{-L}(x_i))\gtrsim\mu_i(B_i(x_i,\delta_i^{-L}))\to\infty,\quad i\in I,
$$
so that
$$
 \left|\left[\prod_{i\in I}\mathbb E^i_{-L}
              \prod_{i\notin I}\mathbb E^i_{m_i}\right]f(x)\right|
 =|\langle f\rangle_{R_L(x)}|\le\frac{\|f\|_q}{\mu(R_L(x))^{1/q}}\to0 .
$$
Hence
\begin{align*}
 N^df(x)
 =& \sup_{\boldsymbol m}|\mathbb E_{\boldsymbol m}f(x)|
 = \sup_{\boldsymbol m}\lim_{L\to\infty}
 \bigg|\bigg[\prod_i(\mathbb E^i_{m_i}-\mathbb E^i_{-L})\bigg]f(x)\bigg|
 \le \liminf_{L\to\infty}F_{-L,L}(x),
\end{align*}
and both estimates follow by Fatou's lemma.
\end{proof}

\begin{remark}
Suppose that $f\in L^1(X)\cup L^2(X)$ and $\mu_i(X_i)=\infty$ for all $i$.
For either $S=S^d_{\mathrm{H}}$ or $S=S^d$ and each measurable $E$ with $\mu(E^c)<\infty$,
there is a set $G$ such that
$$
 \int_G(N^df)^2\,d\mu\le2\cdot4^n\int_E(Sf)^2\,d\mu,\quad
 \mu(G^c)\lesssim_n
 \begin{cases}
 \mu(E^c),& S=S^d_{\mathrm{H}},\\
 \tau^{-1}\mu(E^c),& S=S^d .
 \end{cases}
$$
Indeed, for $S^d_{\mathrm{H}}$ take $G=\{M^d\mathbf1_{E^c}\le1/2\}$.
For $S^d$ take $G=U_n^c$, where $U_0=\{M^d\mathbf1_{E^c}>1/2\}$ and
$U_i=\{M_i^d\mathbf1_{U_{i-1}}>\tau_i/2\}$ for $1\le i\le n$.
As in the proof of \eqref{eq:shared-dyadic-fs}, if more than half of a child lies in $E^c$,
that child lies in $U_0$ and its parent lies in $U_n$.
Hence every parent meeting $G$ is good with $B=E^c$. Both bounds follow from
\eqref{eq:dyadic-reverse-local} and the limit $L\to\infty$ in the proof of
\eqref{eq:reverse-dyadic-intro}. For $S^d$ the exceptional set costs $\tau^{-1}$ here (in
Proposition~\ref{prop:reverse-square} the factor in $J_\lambda(N^df)$ is only $\tau^{-1/2}$).
\end{remark}

\subsection{Sharpness of the dependence on \texorpdfstring{$\tau$}{tau}}\label{sec:child-dependence}
In this subsection, we let $m$ be a large even integer and consider on $\mathbb R$ the $m^2$-adic
grid, for which $\tau=m^{-2}$. Our first example is
$$
 h=\sqrt{m^2-1}\,\mathbf1_{[0,m^{-2})}
   -\frac{1}{\sqrt{m^2-1}}\,\mathbf1_{[m^{-2},1)} .
$$
Since $h$ is a single martingale difference, we have $N^dh=S^dh=|h|$ and
$S^d_{\mathrm{H}}h=\mathbf1_{[0,1)}$. Integrating directly, we get
$$
 J_1(S^d_{\mathrm{H}}h)=1,\quad
 J_1(N^dh)=\frac1{m^2}+\frac{1-m^{-2}}{m^2-1}=\frac2{m^2}.
$$

For $S^d$ we construct $f$ by a stopping procedure. Starting with $f_0=0$ on $[0,1)$, at each step
$j=1,\ldots,m$ and for every unstopped interval $P$ of generation $j-1$, we stop on its last child $P'$
and let
$$
 f_j-f_{j-1}=s_j\mathbf1_{P\setminus P'}-(m^2-1)s_j\mathbf1_{P'}\quad\text{on }P.
$$
On previously stopped intervals we leave $f_j=f_{j-1}$. Then $f=f_m$, extended by zero, satisfies
$d_jf=f_j-f_{j-1}$ by cancellation on each $P$. Moreover, the union $B$ of the stopped intervals satisfies
$$
 |B|=1-(1-m^{-2})^m\le m\cdot m^{-2}=1/m.
$$
On $[0,1)\setminus B$,
$$
 N^df=\max_{1\le k\le m}\bigg|\sum_{j=1}^k s_j\bigg|,\quad (S^df)^2=\sum_{j=1}^m|s_j|^2.
$$
Taking $s_j=1/m$, we get $N^df=1$ and $(S^df)^2=1/m$ there, whence
$$
 J_1(N^df)\ge1-|B|\ge1-1/m,\quad J_1(S^df)\le|B|+1/m\le2/m .
$$
If instead $s_j=(-1)^j/\sqrt m$, then $N^df=1/\sqrt m$ and $(S^df)^2=1$ there, whence
$$
 J_1(S^df)\ge1-|B|\ge1-1/m,\quad J_1(N^df)\le|B|+1/m\le2/m .
$$
Since $m$ is even, $h_0=\mathbf1_{[0,1/2)}-\mathbf1_{[1/2,1)}$ satisfies
$N^dh_0=S^dh_0=S^d_{\mathrm{H}}h_0=\mathbf1_{[0,1)}$ on this $m^2$-adic grid, which means that the
reverse constant for $S^d_{\mathrm{H}}$ is at least $1$ (no positive power of $\tau$ can appear).

For $n\ge2$ we take the standard dyadic grid in the other $n-1$ coordinates and tensor products with
$h_0^{\otimes(n-1)}$. Then $\tau=2^{1-n}m^{-2}$ and the three truncated integrals do not change,
which shows that the powers of $\tau^{-1}$ in \eqref{eq:shared-dyadic-fs}, and for $S^d$ in
\eqref{eq:reverse-dyadic-intro}, are sharp.

\section{Distribution inequalities for spline averages}\label{sec:spline-distribution}

In this section, we prove the spline estimates in Theorems~\ref{thm:intro}
and~\ref{thm:shared-dyadic-fs} for $1\le n<\infty$. In the forward direction, Lemma~\ref{restm:n-lemma}
applies to the conditional expectations of Subsection~\ref{pre:spline-labels}. The reverse inequality
starts instead from an estimate of one difference along a sequence of knots.
Let $\eta_i$ be the H\"older exponent of the splines in $X_i$,
and choose $C_i$ such that $s_\alpha^{i,j}\le\mathbf1_{B_i(z_\alpha^{i,j},C_i r_j^i)}$.
Recall that the differences on the space of labels are $\mathfrak d_j^i=E_j^i-E_{j-1}^i$.
If $n=1$, then $M_s=M$.

\subsection{The forward estimate}\label{sec:n-spline-forward}

\begin{proof}[Proof of the forward spline estimates]
Let $f\in L^1(X)\cup L^2(X)$ and $\lambda>0$. By
\eqref{eq:radial-distribution} we may assume that $J_\lambda(\mathcal R f)<\infty$.
Let $a>0$ and $b>\max_i 2A_iC_i/\delta_i$. We define
$$
 E=\{N_bf\le\lambda\},\quad g=\mathbf1_E,\quad h=\mathbf1_{E^c},
 \quad \mathcal G=\{M_sh\le\varepsilon\}.
$$
Using \eqref{eq:radial-distribution} and the $L^2$ bound for $M_s$, we get
\begin{align*}
 \lambda^2\mu(\mathcal G^c)
 &\le\varepsilon^{-2}\lambda^2\|M_sh\|_2^2
 \lesssim\varepsilon^{-2}\lambda^2\mu(E^c)
 \le\varepsilon^{-2}J_\lambda(N_bf)
 \lesssim_b\varepsilon^{-2}J_\lambda(\mathcal R f).
\end{align*}
For $K<L$, denote by $S_{a;K,L}$ the area function at geometric heights with $K<k_i\le L$ for all $i$.
We claim that, for $\varepsilon$ sufficiently small,
\begin{equation}\label{eq:n-spline-local-forward}
 \int_{\mathcal G} (S_{a;K,L}f)^2\,d\mu
 \le C\left[\int_E(N_bf)^2\,d\mu+\lambda^2\mu(E^c)\right],
\end{equation}
where $C$ is independent of $K,L,f$ and $\lambda$.

To this end, let $\nu=\bigotimes_i\nu_{X_i}$ be the measure on the product of the spaces of labels in
Subsection~\ref{pre:spline-labels} for levels $K,\ldots,L$ (only strings with positive refinement
coefficients matter).
Let $E_j^i$ be the conditional expectation with respect to the labels through level $j$
in the $i$th variable; $E_{\boldsymbol k}=\prod_i E^i_{k_i}$.
If $z_j^i,\sigma_j^i,m_j^i$ are the corresponding knot, spline and integral, then
$$
 F_{\boldsymbol k}:=E_{\boldsymbol k}f
 =\left(\prod_iP_{k_i}^i\right)f(z_{k_1}^1,\ldots,z_{k_n}^n)
$$
and
$$
 G_{\boldsymbol k}:=E_{\boldsymbol k}g
 =\int_E\prod_i\frac{\sigma_{k_i}^i(w_i)}{m_{k_i}^i}\,d\mu(w).
$$

Let $x\in\mathcal G$ and $y\in R_{a,\boldsymbol k}(x)$. On each string of positive
probability at $y$ we have $\sigma^i_{k_i-1}(y_i)>0$. Therefore
$$
 d_i(x_i,z^i_{k_i-1})\le A_i(ar^i_{k_i}+C_ir^i_{k_i-1})
 =A_i(a\delta_i+C_i)r^i_{k_i-1}.
$$
Thus for $B'_i=B_i(z^i_{k_i-1},2A_i(a\delta_i+C_i)r^i_{k_i-1})$ and
$R'=\prod_i B'_i$, we have $x\in R'$, $\sigma^i_{k_i-1}\le\mathbf1_{B'_i}$
and $\mu_i(B'_i)\lesssim_a m^i_{k_i-1}$. It follows that
\begin{align*}
 1-G_{\boldsymbol k-\boldsymbol1}
 =& \int_{E^c}\prod_i\frac{\sigma^i_{k_i-1}(w_i)}{m^i_{k_i-1}}\,d\mu(w)
 \le   C_a\frac{\mu(E^c\cap R')}{\mu(R')}
 \le C_a M_sh(x)\le C_a\varepsilon\le\frac12
\end{align*}
if $\varepsilon$ is sufficiently small. Suppose that $\mathcal G\cap R_{a,\boldsymbol k}(y)\ne\varnothing$.
By Jensen's inequality as in \eqref{eq:spline-jensen},
$$
 \bigg|\bigg(\prod_iD^i_{k_i}\bigg)\, f(y)\bigg|^2
 =\bigg|\mathbb E_y \, \bigg[\,\bigg(\prod_i \mathfrak d^i_{k_i}\bigg)\, f\bigg]\, \bigg|^2
 \le 4\mathbb E_y \bigg[
       \bigg|\bigg(\prod_i \mathfrak d^i_{k_i}\bigg)f\bigg|^2G_{\boldsymbol k-\boldsymbol1}^2\bigg].
$$
Since $\mu(R_{a,\boldsymbol k}(x))\simeq\mu(R_{a,\boldsymbol k}(y))$
for $x\in R_{a,\boldsymbol k}(y)$, by Fubini's theorem,
\begin{align*}
 \int_{\mathcal G}(S_{a;K,L}f)^2\,d\mu
 =& \sum_{K<k_i\le L}\int_X\bigg|\bigg(\prod_iD^i_{k_i}\bigg)\, f(y)\bigg|^2
 \int_{\mathcal G\cap R_{a,\boldsymbol k}(y)}\frac{d\mu(x)}{\mu(R_{a,\boldsymbol k}(x))}\,d\mu(y)\\
 \lesssim& \sum_{K<k_i\le L}\int_X\mathbb E_y \bigg[\,
   \bigg|\bigg(\prod_i \mathfrak d^i_{k_i}\bigg)f\bigg|^2G_{\boldsymbol k-\boldsymbol1}^2\bigg]
 \frac{\mu(\mathcal G\cap R_{a,\boldsymbol k}(y))}{\mu(R_{a,\boldsymbol k}(y))}\,d\mu(y)\\
 \le& \sum_{K<k_i\le L}\int\bigg| \, \bigg(\prod_i \mathfrak d^i_{k_i}\bigg)\, f \, \bigg|^2
                   G_{\boldsymbol k-\boldsymbol1}^2\,d\nu .
\end{align*}

Let $J=\{1,\ldots,n\}$, $\boldsymbol K=(K,\ldots,K)$ and
$\boldsymbol L=(L,\ldots,L)$. For fixed initial labels $a_K^i=\alpha_i$,
$$
 \nu\bigg(\bigcap_i\{a_K^i=\alpha_i\}\bigg)=\prod_i m^{i,K}_{\alpha_i}<\infty,\quad
 E_{\boldsymbol k}F_{\boldsymbol L}=F_{\boldsymbol k}
 \quad(\boldsymbol K\le\boldsymbol k\le\boldsymbol L).
$$
By separation and doubling, each spline has finitely many children, and therefore $F_{\boldsymbol L}$
takes only finitely many values on each initial cylinder (even for $f\in L^1$). We apply
\eqref{restm:n-finite} to $F_{\boldsymbol L}$ and $g$ on each cylinder and sum over the initial labels.

For $I=\varnothing$, since $d_i(w_i,z^i_L)<C_ir^i_L<br^i_L$ on each
string of positive probability at $w$,
\begin{align*}
 \int |F_{\boldsymbol L}|^2G_{\boldsymbol L}^2\,d\nu
 \le& \int |F_{\boldsymbol L}|^2 E_{\boldsymbol L}g\,d\nu
 =\int |F_{\boldsymbol L}|^2g\,d\nu\\
 =& \int_E\mathbb E_w|F_{\boldsymbol L}|^2\,d\mu(w)
 \le\int_E (N_bf)^2\,d\mu .
\end{align*}

Let $\varnothing\ne I\subseteq J$ and $\boldsymbol k\in\square_I(\boldsymbol K,\boldsymbol L)$.
Suppose that
$$
 H_{I,\boldsymbol k}
 :=\bigg(\prod_{i\in I}\mathfrak d_{k_i}^i\bigg)\,
  \bigg(\prod_{i\notin I} E_L^i\bigg)\, g
 =\sum_{\boldsymbol e\in\{0,1\}^I}(-1)^{|\boldsymbol e|}
            G_{\boldsymbol k-\boldsymbol e}\ne0,
$$
where $e_i=0$ for $i\notin I$ and $|\boldsymbol e|=\sum_{i\in I}e_i$.
Choose $\boldsymbol e^0$ with $G_{\boldsymbol k-\boldsymbol e^0}>0$ and $w\in E$ with
$\prod_i\sigma^i_{k_i-e_i^0}(w_i)>0$. For $i\in I$, by refinement and interpolation at the knots,
$$
 \sigma^i_{k_i-1}(w_i)\ge
 \sigma^i_{k_i-1}(z^i_{k_i-e_i^0})\sigma^i_{k_i-e_i^0}(w_i)>0.
$$
Hence $d_i(w_i,z^i_{k_i-1})<C_i r^i_{k_i-1}<b r^i_{k_i-1}$ and, since
$\sigma^i_{k_i-1}(z^i_{k_i})>0$,
\begin{align*}
 d_i(w_i,z^i_{k_i})
 \le& A_i\big(d_i(w_i,z^i_{k_i-1})+d_i(z^i_{k_i-1},z^i_{k_i})\big)\\
 \le& 2A_i C_i r^i_{k_i-1}=2A_i C_i\delta_i^{-1}r^i_{k_i}<b r^i_{k_i}.
\end{align*}
For $i\notin I$ we have $d_i(w_i,z_L^i)<C_ir_L^i$ and hence, at the same point $w$,
$$
 \max_{\boldsymbol e\in\{0,1\}^I}|F_{\boldsymbol k-\boldsymbol e}|\le N_b f(w)\le\lambda .
$$
Note that this bound for all $2^{|I|}$ averages does not require any uniform lower bound on
the positive refinement coefficients.

For $I\ne\varnothing$, using $g=1-h$ and orthogonality as in the proof of \eqref{eq:shared-dyadic-fs}, we have
\begin{align*}
 \sum_{\boldsymbol k_I}\int
  \bigg(\sum_{\boldsymbol e\in\{0,1\}^I}|F_{\boldsymbol k-\boldsymbol e}|^2\bigg)
          |H_{I,\boldsymbol k}|^2\,d\nu
 \le& 2^{|I|}\lambda^2\sum_{\boldsymbol k_I}\|H_{I,\boldsymbol k}\|_{L^2(\nu)}^2\\
 \le& 2^{|I|}\lambda^2\|h\|_{L^2(\nu)}^2
 =2^{|I|}\lambda^2\mu(E^c),
\end{align*}
where $K<k_i\le L$ for $i\in I$. Summing over $I$ in \eqref{restm:n-finite}, we obtain
$$
 \int_{\mathcal G}(S_{a;K,L}f)^2\,d\mu
 \lesssim 10^n\bigg[\int_E(N_bf)^2\,d\mu+(3^n-1)\lambda^2\mu(E^c)\bigg],
$$
which proves \eqref{eq:n-spline-local-forward}.

We choose $\varepsilon$ in \eqref{eq:n-spline-local-forward} for the aperture $c_0a$ and take $K=-L$.
Then, by \eqref{eq:spline-continuous-height} and monotone convergence, we have
\begin{align*}
 J_\lambda(S_a^{\mathrm{cont}}f)
 &\lesssim J_\lambda(S_{c_0a}f)
 \le\lim_{L\to\infty}\int_{\mathcal G}(S_{c_0a;-L,L}f)^2\,d\mu+\lambda^2\mu(\mathcal G^c)\\
 &\lesssim\int_E(N_bf)^2\,d\mu+\lambda^2\mu(E^c)
 =J_\lambda(N_bf)\\
 &\lesssim_b J_\lambda(\mathcal R f)\le J_\lambda(N_{b'}^{\mathrm{cont}}f),\quad b'>0 ,
\end{align*}
where in the last line we used \eqref{eq:radial-distribution} and $\mathcal R f\le N_{b'}^{\mathrm{cont}}f$.
\end{proof}

\subsection{A difference at two successive levels}

\begin{lemma}
Let $\mu(X)=\infty$, $f\in L^q(X)$, $q=1$ or $2$, and write
$$
 G_{j,A}f(x)=\bigg(\frac1{\mu(B(x,Ar_j))}
              \int_{B(x,Ar_j)}|D_jf(y)|^2\,d\mu(y)\bigg)^{1/2}.
$$
Fix $C_0>0$. For $k\in\mathbb Z$ and $x,z_+\in B(z_-,C_0r_{k-1})$ we have
\begin{equation}\label{eq:single-edge}
 |P_kf(z_+)-P_{k-1}f(z_-)|\le C\sum_{j\le k}\delta^{(k-j)\eta}G_{j,A}f(x)
\end{equation}
for every sufficiently large $A$ depending on $C_0$ and the spline system, where the constant $C$ is
independent of $k,x,z_-,z_+$ and $f$.
\end{lemma}
\begin{proof}
We first change the scale at $z_+$ and then compare the two values of $P_{k-1}f$.
Since $|P_{j_0}f(z)|\lesssim\|f\|_q\mu(B(z,r_{j_0}))^{-1/q}\to0$ as $j_0\to-\infty$,
\begin{align*}
 P_kf(z_+)-P_{k-1}f(z_-)
 =& D_kf(z_+)+P_{k-1}f(z_+)-P_{k-1}f(z_-)\\
 =& D_kf(z_+)+\lim_{j_0\to-\infty}\sum_{j_0<j<k}\big[D_jf(z_+)-D_jf(z_-)\big].
\end{align*}
For $j\le k$ and $s_\beta^j(z_+)+s_\beta^j(z_-)>0$ we have
$d(x,z_\beta^j)\lesssim C_0r_{k-1}+r_j\le(1+C_0/\delta)r_j$.
Thus for $A$ sufficiently large, $B_\beta=B(z_\beta^j,cr_j)\subseteq B(x,Ar_j)$
and $\mu(B(x,Ar_j))\lesssim\mu(B_\beta)$. By \eqref{eq:spline-inner-values},
$$
 |D_jf(z_\beta^j)|^2=\frac1{\mu(B_\beta)}\int_{B_\beta}|D_jf|^2\,d\mu
 \lesssim\frac1{\mu(B(x,Ar_j))}\int_{B(x,Ar_j)}|D_jf|^2\,d\mu
 =(G_{j,A}f(x))^2 .
$$
From $\sum_\beta s_\beta^k(z_+)=1$, bounded overlap and the H\"older continuity of the splines, we deduce that
\begin{align*}
 |P_kf(z_+)-P_{k-1}f(z_-)|
 \le& \sum_\beta |D_kf(z_\beta^k)|s_\beta^k(z_+)
 +\sum_{j<k}\sum_\beta |D_jf(z_\beta^j)|\,|s_\beta^j(z_+)-s_\beta^j(z_-)|\\
 \lesssim& G_{k,A}f(x)+\sum_{j<k}\bigg(\frac{d(z_+,z_-)}{r_j}\bigg)^\eta G_{j,A}f(x)\\
 \lesssim& \sum_{j\le k}\delta^{(k-j)\eta}G_{j,A}f(x),
\end{align*}
where $r_{k-1}/r_j=\delta^{-1}\delta^{k-j}$. This proves \eqref{eq:single-edge}.
\end{proof}

\subsection{The reverse estimate}\label{sec:n-spline-reverse}

Suppose that $\mu_i(X_i)=\infty$ for every $i$ and $f\in L^q(X)$, $q=1$ or $2$.
Fix $a,b>0$. For each measurable $E$ with $\mu(E^c)<\infty$ we shall find a set $G$ such that
\begin{equation}\label{eq:n-spline-reverse-local}
 \mu(G^c)\le C\mu(E^c),\quad
 \int_G(N_b f)^2\,d\mu\le C\int_E(S_a f)^2\,d\mu .
\end{equation}
We first prove this with a sufficiently large aperture $A$ in place of $a$. Take $\nu$ as in
Subsection~\ref{pre:spline-labels} for levels $K,\ldots,L$. On a string with positive refinement coefficients we denote
by $z_{i,-},z_{i,+}$ the knots at levels $k_i-1,k_i$ ($K<k_i\le L$). Then
$d_i(z_{i,-},z_{i,+})\le C_i r^i_{k_i-1}$ and
$$
 h_{\boldsymbol k}:=\bigg(\prod_i \mathfrak d^i_{k_i}\bigg)\, f=\bigg(\prod_i \Delta^i_{k_i}\bigg)\, f,
 \quad \Delta^i_{k_i}u=P^i_{k_i}u(z_{i,+})-P^i_{k_i-1}u(z_{i,-}).
$$
Fixing parent labels $\alpha=(\alpha_i)_i$ at levels $k_i-1$, let $C_{\boldsymbol k,\alpha}$ be the
collection of strings carrying these labels and define
$$
 R_{\boldsymbol k,\alpha}=\prod_i B_i(z_{i,-},C_0r^i_{k_i-1}),\quad
 C_0>\max_i A_i(C_i+b).
$$
If the parent spline is positive at $y_i$, then
$$
 d_i(x_i,y_i)<br^i_{k_i-1}
 \quad\Longrightarrow\quad
 d_i(x_i,z_{i,-})\le A_i(b+C_i)r^i_{k_i-1}<C_0r^i_{k_i-1}.
$$

For $\boldsymbol j\in\mathbb Z^n$, let
$$
 U_{\boldsymbol j}=\bigg(\prod_i D^i_{j_i}\bigg)\, f,\quad
 G_{\boldsymbol j,A}f(x)=
 \bigg(\frac{1}{\mu(R_{A,\boldsymbol j}(x))}
 \int_{R_{A,\boldsymbol j}(x)}|U_{\boldsymbol j}(y)|^2\,d\mu(y)\bigg)^{1/2}.
$$
For every $x\in R_{\boldsymbol k,\alpha}$ we claim that on $C_{\boldsymbol k,\alpha}$
\begin{equation}\label{eq:n-spline-edge}
 |h_{\boldsymbol k}|\le C\sum_{\boldsymbol j\le\boldsymbol k}
      \bigg(\prod_i\delta_i^{(k_i-j_i)\eta_i}\bigg) \, G_{\boldsymbol j,A}f(x).
\end{equation}
Here $\boldsymbol j\le\boldsymbol k$ means $j_i\le k_i$ for all $i$. The proof of
\eqref{eq:n-spline-edge} iterates \eqref{eq:single-edge} one variable at a time, with the knots and $x$
fixed and with $A$ large enough for every factor (for this $C_0$). For $0\le r\le n$ let
$$
 T_r=\bigg(\prod_{i\le r}D^i_{j_i}\bigg)
     \bigg(\prod_{i>r}\Delta^i_{k_i}\bigg)f,\quad
 L_r=\|T_r\|_{L^2(\pi_1\otimes\cdots\otimes\pi_r)},\quad
 d\pi_i=\frac{\mathbf1_{B_i(x_i,Ar^i_{j_i})}}{\mu_i(B_i(x_i,Ar^i_{j_i}))}\,d\mu_i .
$$
Note that $L_r=L_r(j_1,\ldots,j_r)$, $L_0=|h_{\boldsymbol k}|$ and $L_n=G_{\boldsymbol j,A}f(x)$.
Fix $r<n$ and $y_1,\ldots,y_r$. Then the kernels $\kappa_i$ of $D^i_{j_i}$ at $y_i$ for $i\le r$
and of $\Delta^i_{k_i}$ for $i>r+1$ are bounded and supported in balls. Hence, by H\"older's inequality
and Fubini's theorem,
$$
 \bigg\|\bigg(\prod_{i\le r}D^i_{j_i}\bigg)
 \bigg(\prod_{i>r+1}\Delta^i_{k_i}\bigg)f\bigg\|_{L^q(X_{r+1})}
 \le\|f\|_q\prod_{i\ne r+1}\|\kappa_i\|_{q'}<\infty .
$$
Applying \eqref{eq:single-edge} in $X_{r+1}$ and taking the $L^2(\pi_1\otimes\cdots\otimes\pi_r)$ norm,
we obtain by Minkowski's inequality and monotone convergence
\begin{align*}
 L_r
 \le& C\bigg\|\sum_{j_{r+1}\le k_{r+1}}
     \delta_{r+1}^{(k_{r+1}-j_{r+1})\eta_{r+1}}
     \|T_{r+1}\|_{L^2(\pi_{r+1})}\bigg\|_{L^2(\pi_1\otimes\cdots\otimes\pi_r)}\\
 \le& C\sum_{j_{r+1}\le k_{r+1}}
     \delta_{r+1}^{(k_{r+1}-j_{r+1})\eta_{r+1}}L_{r+1}.
\end{align*}
Iterating this step from $r=0$ to $r=n-1$ proves \eqref{eq:n-spline-edge}.

We may assume that $\int_E(S_Af)^2\,d\mu<\infty$. On $C_{\boldsymbol k,\alpha}$ let
$$
 w_{\boldsymbol k}=
 \begin{cases}
 1,&\mu(E\cap R_{\boldsymbol k,\alpha})\ge\mu(R_{\boldsymbol k,\alpha})/2,\\[3pt]
 0,&\text{otherwise},
 \end{cases}
 \quad g=\sum_{K<k_i\le L}w_{\boldsymbol k}h_{\boldsymbol k}.
$$
Denote the sum in \eqref{eq:n-spline-edge} by $\Sigma_{\boldsymbol k}(x)$.
For $w_{\boldsymbol k}=1$ we have (see Subsection~\ref{pre:spline-labels})
$$
 \nu(C_{\boldsymbol k,\alpha})=\prod_i m^{i,k_i-1}_{\alpha_i}
 \lesssim\mu(R_{\boldsymbol k,\alpha})\le2\mu(E\cap R_{\boldsymbol k,\alpha}).
$$
We square \eqref{eq:n-spline-edge} and average over $E\cap R_{\boldsymbol k,\alpha}$.
As the $R_{\boldsymbol k,\alpha}$ have bounded overlap for fixed $\boldsymbol k$, we have
\begin{align*}
 \|w_{\boldsymbol k}h_{\boldsymbol k}\|_{L^2(\nu)}^2
 =& \sum_{\alpha:\,w_{\boldsymbol k}=1}
             \int_{C_{\boldsymbol k,\alpha}}|h_{\boldsymbol k}|^2\,d\nu
 \lesssim \sum_{\alpha:\,w_{\boldsymbol k}=1}
       \frac{\nu(C_{\boldsymbol k,\alpha})}{\mu(E\cap R_{\boldsymbol k,\alpha})}
       \int_{E\cap R_{\boldsymbol k,\alpha}}\Sigma_{\boldsymbol k}^2\,d\mu\\
 \lesssim& \int_E \Sigma_{\boldsymbol k}^2\,d\mu
 \lesssim\int_E (S_A f)^2\,d\mu<\infty ,
\end{align*}
where in the last step we used Cauchy--Schwarz and
$\sum_{\boldsymbol\ell\in\mathbb N_0^n}\prod_i\delta_i^{2\ell_i\eta_i}<\infty$.
Multiplication by $w_{\boldsymbol k}$ preserves cancellation in each variable (see
Subsection~\ref{sec:dyadic-reverse}), because $w_{\boldsymbol k}$ depends only on the parent labels.
Hence, on every cylinder of positive measure determined by the labels through $\boldsymbol m$,
$$
 \bigg(\prod_i E^i_{m_i}\bigg)g
 =\sum_{K<k_i\le m_i}w_{\boldsymbol k}h_{\boldsymbol k}
 \quad(K<m_i\le L).
$$
It follows from orthogonality and Young's inequality on $\mathbb Z^n$ that
\begin{align*}
 \|g\|_{L^2(\nu)}^2
 =& \sum_{K<k_i\le L}\|w_{\boldsymbol k}h_{\boldsymbol k}\|_{L^2(\nu)}^2
 \lesssim\int_E\sum_{\boldsymbol k\in\mathbb Z^n}\Sigma_{\boldsymbol k}^2\,d\mu\\
 \le& \bigg(\sum_{\boldsymbol\ell\in\mathbb N_0^n}
                    \prod_i\delta_i^{\ell_i\eta_i}\bigg)^2
       \int_E\sum_{\boldsymbol j\in\mathbb Z^n}(G_{\boldsymbol j,A}f)^2\,d\mu
 =\prod_i(1-\delta_i^{\eta_i})^{-2}\int_E(S_Af)^2\,d\mu .
\end{align*}

Let $G_0=\{M_s\mathbf1_{E^c}\le1/4\}$ and $H(y)=\mathbb E_y|g|$.
For $x\in G_0$ and $y\in R_{b,\boldsymbol m}(x)$, consider a string of
positive probability at $y$. If $K<k_i\le m_i$, the parent splines are positive
at $y_i$ and, by the choice of $C_0$,
$$
 x\in\prod_i B_i(y_i,br^i_{m_i})\subseteq R_{\boldsymbol k,\alpha},\quad
 \frac{\mu(E^c\cap R_{\boldsymbol k,\alpha})}{\mu(R_{\boldsymbol k,\alpha})}
 \le M_s\mathbf1_{E^c}(x)\le\frac14 .
$$
Thus $w_{\boldsymbol k}=1$ on this string for $K<k_i\le m_i$.
Let $C(\gamma)$ be the set of strings with labels $\gamma_i$ at levels $m_i$.
For $\prod_i s^{i,m_i}_{\gamma_i}(y_i)>0$, the choice of $C_0$ and doubling imply
$$
 \{x\}\cup\prod_i\{s^{i,m_i}_{\gamma_i}>0\}
 \subseteq R'_\gamma:=\prod_i B_i(z^{i,m_i}_{\gamma_i},C_0r^i_{m_i}),\quad
 \mu(R'_\gamma)\lesssim_b\prod_i m^{i,m_i}_{\gamma_i}.
$$
In view of \eqref{eq:spline-prefix-average}, we have
\begin{align*}
 \bigg|\, \bigg[\prod_i(P^i_{m_i}-P^i_K)\bigg]\, f(y)\bigg|
 &=\bigg|\sum_{K<k_i\le m_i}U_{\boldsymbol k}(y)\,\bigg|
 =\bigg|\sum_{K<k_i\le m_i}\mathbb E_y(w_{\boldsymbol k}h_{\boldsymbol k})\bigg|
 =\bigg|\,\mathbb E_y \, \bigg[\bigg(\prod_i E^i_{m_i}\bigg)\, g\bigg]\bigg|\\
 &\le\sum_\gamma \bigg(\prod_i\frac{s^{i,m_i}_{\gamma_i}(y_i)}{m^{i,m_i}_{\gamma_i}}\bigg)
                 \int_{C(\gamma)}|g|\,d\nu
 \le\sum_\gamma \bigg(\prod_i\frac{s^{i,m_i}_{\gamma_i}(y_i)}{m^{i,m_i}_{\gamma_i}}\bigg)
                 \int_{R'_\gamma}H\,d\mu\\
 &\lesssim_b\sum_\gamma\, \bigg(\prod_i s^{i,m_i}_{\gamma_i}(y_i)\bigg)
       \frac1{\mu(R'_\gamma)}\int_{R'_\gamma}H\,d\mu
 \le M_sH(x),
\end{align*}
where we sum only over the nonzero coefficients and in the second inequality we used
$\mathbb E_w\mathbf1_{C(\gamma)}=\prod_i s^{i,m_i}_{\gamma_i}(w_i)$.

To pass to all levels, observe that by Lemma~\ref{lem:spline-ati} and H\"older's inequality,
\begin{equation}\label{eq:n-spline-coarse}
 \bigg|\bigg(\prod_i P_{m_i}^i\bigg)\, f(y)\bigg|
 \le C\|f\|_q\prod_i\mu_i(B_i(y_i,r^i_{m_i}))^{-1/q}.
\end{equation}
Let $K=-L$. For fixed $\boldsymbol m$ and $y$, each term containing some $P^i_{-L}$
in the expansion of $\prod_i(P^i_{m_i}-P^i_{-L})f(y)$
tends to zero by \eqref{eq:n-spline-coarse}. Then Fatou's lemma implies
\begin{align*}
 \int_{G_0}(N_b f)^2\,d\mu
 &\le\liminf_{L\to\infty}\int_{G_0}\sup_{-L<m_i\le L}\ \sup_{y\in R_{b,\boldsymbol m}(x)}
 \bigg|\, \bigg[\prod_i(P^i_{m_i}-P^i_{-L})\bigg]f(y)\bigg|^2\,d\mu(x)\\
 &\lesssim_b\liminf_{L\to\infty}\|M_sH\|_2^2
 \lesssim\liminf_{L\to\infty}\int_X\mathbb E_y|g|^2\,d\mu(y)\\
 &=\liminf_{L\to\infty}\|g\|_{L^2(\nu)}^2
 \lesssim\int_E(S_A f)^2\,d\mu ,
\end{align*}
where we used the $L^2$ bound for $M_s$ and $(\mathbb E_y|g|)^2\le\mathbb E_y|g|^2$.

For $a>0$ take $E_1$ as in Lemma~\ref{lem:local-aperture} and $G=\{M_s\mathbf1_{E_1^c}\le1/4\}$.
With $E_1$ in place of $E$ we obtain \eqref{eq:n-spline-reverse-local},
\begin{align*}
 \mu(G^c)&\lesssim\mu(E_1^c)\lesssim_{a,A}\mu(E^c),\\
 \int_G(N_bf)^2\,d\mu&\lesssim_b\int_{E_1}(S_Af)^2\,d\mu
 \lesssim_{a,A}\int_E(S_af)^2\,d\mu .
\end{align*}

Let $E=\{S_a^{\mathrm{cont}}f\le\lambda\}$. We may assume $J_\lambda(S_a^{\mathrm{cont}}f)<\infty$.
By \eqref{eq:spline-continuous-height} and \eqref{eq:n-spline-reverse-local}
at apertures $a,c_0b$,
\begin{align*}
 J_\lambda(\mathcal R f)
 \le& J_\lambda(N_b^{\mathrm{cont}}f)
 \le\int_G(N_{c_0 b}f)^2\,d\mu+\lambda^2\mu(G^c)\\
 \lesssim& \int_E(S_af)^2\,d\mu+\lambda^2\mu(E^c)\\
 \lesssim& \int_E(S_a^{\mathrm{cont}}f)^2\,d\mu+\lambda^2\mu(E^c)
 =J_\lambda(S_a^{\mathrm{cont}}f).
\end{align*}
This proves \eqref{eq:reverse-continuous} and its one-parameter counterpart.

\section{Failure for a fixed family of positive convolution kernels}\label{sec:kernel-limit}

In this section, $n$ is the length of a block of differences. We insert a subgroup average with a
small weight at every other level, so that $|P_k f_n|$ alternates between $0$ and $1$ on most of the
unit ball, away from the support of $f_n$. To keep $P_{k+1}-P_k$ nonnegative as a quadratic
form, we use a separate filtration for each insertion.

We work on the local field $X=\mathbb F_2((z))$ with coefficientwise addition modulo $2$, where
$$
 x=\sum_{j\ge j_0}x_jz^j,\quad |x|=2^{-\min\{j:x_j\ne0\}}\quad(x\ne0),
 \quad |0|=0,\quad d(x,y)=|x-y|.
$$
Let $B_k=z^k\mathbb F_2[[z]]$ and $D=B_0$. Haar measure is normalized by $\mu(D)=1$, so that
$x+B_k=\{y:|y-x|\le2^{-k}\}$ has measure $\mu(B_k)=2^{-k}$. Let $H_k f=2^k\mathbf1_{B_k}*f$. For a family $(P_k)$ with
$D_k=P_k-P_{k-1}$, the area and maximal functions at geometric heights (over
closed balls) are defined by
$$
 [S_P f(x)]^2=\sum_k\frac{1}{\mu(B_k)}\int_{x+B_k}|D_k f(y)|^2\,d\mu(y),\quad
 N_{P,\beta}f(x)=\sup_{k,\ |y-x|\le\beta 2^{-k}}|P_k f(y)|.
$$
On $X\times X$ with the product measure $\mu_{\times}=\mu\otimes\mu$, we form the product operators $S$
and $N_\beta$ from $P_k$ in the first variable and from $H_l$ in the second (with independent scales).
For $a>0$, let $S_{P,a}$ and $S_{P,H;a}$ be the corresponding area integrals over closed balls of
radius $a2^{-k}$ in the first variable and, in the product case, $a2^{-l}$ in the second
(thus $S_P=S_{P,1}$ and $S=S_{P,H;1}$). The superscript $\mathrm{cont}$ refers to the smooth
interpolation of Subsection~\ref{pre:heights}, with $\delta=1/2$ and open balls.

\begin{theorem}\label{thm:kernel-failure}
Let $0<\xi<1$. There exists a fixed family of commuting convolution operators $P_k f=K_k*f$ with
nonnegative symmetric kernels $K_k$ of integral $1$ such that
$$
 \sum_{k\in\mathbb Z}\|K_k-2^k\mathbf1_{B_k}\|_1<\xi,\quad
 P_{k+1}-P_k\ge(1-\xi)(H_{k+1}-H_k),
$$
where the second inequality holds in the sense of quadratic forms on $L^2(X)$.
Moreover, the kernels $K_k$ decay exponentially and satisfy separate and mixed regularity bounds of order $1$
at scale $2^{-k}$, with constants independent of $\xi$. On the product of $X$ with a probability space
there is a filtration with conditional expectations $E_k$ such that, for $\iota f(x,\omega)=f(x)$,
\begin{equation}\label{eq:kernel-compression}
 P_k=\iota^*E_k\iota,\quad
 \langle(P_{k+1}-P_k)f,f\rangle=\|(E_{k+1}-E_k)\iota f\|_2^2,\quad f\in L^2(X).
\end{equation}

For every $\beta>0$, the inequality \eqref{eq:fs-level-form} fails for $(S_P,N_{P,\beta})$ and for
$(S,N_\beta)$ even on compactly supported locally constant functions. Moreover, for $0<\varepsilon<1$ and
$$
 E=\{N_\beta F\le\lambda\},\quad \mathcal G=\{M_s\mathbf1_{E^c}\le\varepsilon\},
$$
there is no constant $C$ independent of $F$ and $\lambda$ such that
$$
 \int_{\mathcal G}(SF)^2\,d\mu_{\times}\le C\left[\int_E(N_\beta F)^2\,d\mu_{\times}+\lambda^2\mu_{\times}(E^c)\right].
$$
The same failures hold for every fixed positive area aperture and at the continuous heights of
Subsection~\ref{pre:heights}.
\end{theorem}

\begin{proof}
For $n\ge0$ let $r_n(x)=(-1)^{x_n}$, and for $n\ge1$ let $T_n$ be the average over cosets of
$\{x\in D:x_n=0\}$, that is,
$$
 T_n f=[\mathbf1_D(1+r_n)]*f=2\mathbf1_{\{x\in D:\,x_n=0\}}*f .
$$
For $k>n$,
$$
 B_k\subseteq\{x\in D:x_n=0\}\subseteq D
 \quad\Longrightarrow\quad H_0\le T_n\le H_k .
$$
We take the disjoint blocks
$$
 b_n=(n+2)^2,\quad u_n=b_n+n,\quad I_n=[b_n,u_n]\cap\mathbb Z .
$$
Note that $T_n\le H_k$ for all $k\in I_n$, since $b_n>n$. At alternate levels of $I_n$ we insert
$T_n$ with a small weight $a_n$, which keeps the exponential kernel bound at scale $2^{-u_n}$
(this weight is canceled later in the normalization of $f_n$). For $j\ge1$ let
$$
 (t_j,U_j)=
 \begin{cases}
 (a_n,T_n),&j\in I_n,\quad j-b_n\ \text{odd},\\[3pt]
 (0,H_0),&\text{otherwise},
 \end{cases}
 \quad a_n=\xi\exp(-4\cdot2^{u_n}).
$$
On branch $j$ we keep the $D$-coset partition for $0<k<j$ and refine it by $U_j$ at level $j$:
$$
 E_k^{(j)}=
 \begin{cases}
 H_k,& k\le0\ \text{or}\ k>j,\\[3pt]
 H_0,&0<k<j,\\[3pt]
 U_j,&k=j .
 \end{cases}
$$
These coset partitions are nested since $H_0\le U_j\le H_j$. For $\sigma_k=\sum_{j\ge k}t_j$ ($k\ge1$) we
have
$$
 2\sum_{k\ge1}\sigma_k=2\sum_{j\ge1}jt_j
 \le2\xi\sum_{j\ge1}j e^{-4\cdot2^j}<\xi.
$$
We assign the probability $t_j$ to branch $j$ and the probability $1-\sigma_1$ to an extra branch,
with $H_k$ at every level. The $\sigma$-algebra at level $k$ is generated by the branch index and the
coset at level $k$. Then, with $\iota^*$ denoting expectation over the branches, the conditional
expectations $E_k$ satisfy
$$
 P_k:=\iota^*E_k\iota=(1-\sigma_1)H_k+\sum_{j\ge1}t_j E_k^{(j)} .
$$
Since $E_{k+1}-E_k$ is an orthogonal projection, we have for $f\in L^2(X)$
\begin{align*}
 \langle(P_{k+1}-P_k)f,f\rangle
 =& \|(E_{k+1}-E_k)\iota f\|_2^2\\
 =& (1-\sigma_1)\|(H_{k+1}-H_k)f\|_2^2
   +\sum_{j\ge1}t_j\|(E_{k+1}^{(j)}-E_k^{(j)})f\|_2^2\\
 \ge& (1-\xi)\langle(H_{k+1}-H_k)f,f\rangle .
\end{align*}
This proves \eqref{eq:kernel-compression} and the quadratic form inequality.

All the subgroup averages commute. For $k\le0$ we have $P_k=H_k$; for $k\ge1$,
\begin{align*}
 P_k
 =& \bigg(1-\sigma_1+\sum_{1\le j<k}t_j\bigg)H_k+t_kU_k+\sum_{j>k}t_jH_0\\
 =& (1-\sigma_k)H_k+t_kU_k+\sigma_{k+1}H_0 .
\end{align*}
As the kernels of $U_k$ and $H_0$ have integral one, we have
$$
 \sum_{k\in\mathbb Z}\|K_k-2^k\mathbf1_{B_k}\|_1
 \le\sum_{k\ge1}(\sigma_k+t_k+\sigma_{k+1})=2\sum_{k\ge1}\sigma_k<\xi .
$$
We also have, for $k\ge1$,
\begin{align*}
 0\le K_k(x)
 \le& 2^k\mathbf1_{B_k}(x)+2\sigma_k\mathbf1_D(x)\\
 \lesssim& 2^k\mathbf1_{B_k}(x)+\xi e^{-4\cdot2^k}\mathbf1_D(x)
 \lesssim 2^k e^{-2^k|x|},
\end{align*}
where $\sigma_k\le\xi\sum_{j\ge k}e^{-4\cdot2^j}\lesssim\xi e^{-4\cdot2^k}$.
The exponential bound holds also for $k\le0$.
A term with $T_n$ occurs only for $k\in I_n$, hence $k>n$. Thus $K_k$ and $K_{k-1}$ are
constant on cosets of $B_k$. First and mixed differences vanish for displacements of size
at most $2^{-k}$, and
$$
 |D_k(x,y)|\lesssim 2^k\exp(-2^{k-1}|x-y|),\quad
 \int_XD_k(x,y)\,d\mu(y)=\int_XD_k(x,y)\,d\mu(x)=0.
$$
As centers $Z^k$ we take the representatives of the cosets of $B_k$ obtained by cutting off the
Laurent series before digit $k$. Each coset contains one new center of the next level; hence
$d(x,Z^{k+1}\setminus Z^k)\le2^{-k}$ for every $x$.
Since compactly supported locally constant functions are dense in $L^2$, we have $H_k f\to f$ as
$k\to\infty$ and $H_k f\to0$ as $k\to-\infty$ in $L^2$. Let $A\subset\mathbb Z$ be finite with
$\{-m,\ldots,m\}\subseteq A$, $m\ge1$. Then, by \eqref{eq:kernel-compression} and orthogonality,
\begin{align*}
 \bigg\|f-\sum_{k\in A}D_kf\bigg\|_2^2
 =& \bigg\|\iota^*\bigg(\iota f-\sum_{k\in A}(E_k-E_{k-1})\iota f\bigg)\bigg\|_2^2\\
 \le& \bigg\|\iota f-\sum_{k\in A}(E_k-E_{k-1})\iota f\bigg\|_2^2\\
 =& \|f\|_2^2-\sum_{k\in A}\|(E_k-E_{k-1})\iota f\|_2^2\\
 \le& \|f\|_2^2-\|(E_m-E_{-m-1})\iota f\|_2^2\\
 =& \langle f-P_m f+H_{-m-1}f,f\rangle\\
 \le& \|f\|_2\big(2\sigma_m\|f\|_2+\|H_m f-f\|_2+\|H_{-m-1}f\|_2\big)\to0
\end{align*}
as $m\to\infty$, where we used $\|P_m-H_m\|_{2\to2}\le2\sigma_m$ in the last step.
Thus $\sum_k D_kf$ converges unconditionally to $f$ in $L^2$.

Let $h_n=\mathbf1_{B_n}r_n$. Averaging in the $n$th digit, we see that
$H_kh_n=\mathbf1_{\{k>n\}}h_n$. Moreover,
\begin{align*}
 T_j h_n(x)
 =& \mathbf1_D(x)\int_{B_n}\big[1+r_j(x)r_j(y)\big]r_n(y)\,d\mu(y)\\
 =& \mathbf1_D(x)r_j(x)\int_{B_n}r_jr_n\,d\mu
 =\begin{cases}\mu(B_n)\mathbf1_D(x)r_n(x),&j=n,\\0,&j\ne n,\end{cases}
\end{align*}
where for $j<n$ we used $r_j=1$ on $B_n$, and for $j>n$ we integrated first in the $j$th digit. We therefore take
$$
 f_n=\frac{h_n}{a_n\mu(B_n)},\quad\text{so that}\quad a_nT_nf_n=\mathbf1_Dr_n .
$$
For $x\in D\setminus B_n$ and $k\in I_n$ we have $H_k f_n(x)=H_0 f_n(x)=0$, so
$$
 P_k f_n(x)=t_kU_k f_n(x)=
 \begin{cases}
 0,& k-b_n\ \text{even},\\[3pt]
 r_n(x),& k-b_n\ \text{odd}.
 \end{cases}
$$
We have $x+B_k\subseteq D\setminus B_n$ for such $x,k$, which implies
\begin{align*}
 [S_P f_n(x)]^2
 \ge& \sum_{k=b_n+1}^{u_n}\frac1{\mu(B_k)}\int_{x+B_k}|D_kf_n(y)|^2\,d\mu(y)\\
 =& \sum_{k=b_n+1}^{u_n}\frac1{\mu(B_k)}\int_{x+B_k}|r_n(y)|^2\,d\mu(y)
 =u_n-b_n=n .
\end{align*}
Fix $\beta>0$ and an integer $m\ge0$ with $2^m\ge2\beta$. For $k>0$ and $|x-y|\le 2\beta 2^{-k}$,
\begin{align*}
 H_k f_n(y)\ne0&\ \Longrightarrow\ k>n,\quad
 |x|\le\max\{2^{-n},2\beta 2^{-k}\}\le 2^{m-n},\\
 t_kU_k f_n(y)\ne0&\ \Longrightarrow\ k\in I_n,\quad
 |x|\le\max\{1,2\beta 2^{-k}\}\le2^m .
\end{align*}
Using $P_k f_n=0$ for $k\le0$ and $|t_kU_k f_n|\le1$ for $k>0$, we get
$$
 N_{P,2\beta}f_n\le\mathbf1_{B_{-m}}\quad\text{off }B_{n-m}.
$$
For $g=\mathbf1_Dr_0$ we have $H_lg=\mathbf1_{\{l\ge1\}}g$, hence
$S_Hg=\mathbf1_D$ and $N_{H,2\beta}g\le\mathbf1_{B_{-m}}$.
Thus for $F_n=f_n\otimes g$ and $\Omega_n=B_{n-m}\times B_{-m}$,
$$
 SF_n=S_Pf_n\otimes S_Hg\ge\sqrt n\,\mathbf1_{(D\setminus B_n)\times D}
$$
and
$$
 N_{2\beta}F_n=N_{P,2\beta}f_n\otimes N_{H,2\beta}g
 \le\mathbf1_{B_{-m}\times B_{-m}}\quad\text{off }\Omega_n .
$$
For $\lambda>0$, since $N_{H,2\beta}g\le\mathbf1_{B_{-m}}$,
\begin{align*}
 \lambda^{-2}J_\lambda(N_{2\beta}F_n)
 \le& 2^m\lambda^{-2}J_\lambda(N_{P,2\beta}f_n)\\
 \le& 2^m\bigg[\mu(B_{n-m})+\lambda^{-2}\int_{B_{n-m}^c}(N_{P,2\beta}f_n)^2\,d\mu\bigg]\\
 \le& 2^{2m-n}+\lambda^{-2}2^{2m}.
\end{align*}
For $\lambda=\sqrt n/2$ the last expression tends to $0$, whereas
$$
 \min\{\mu\{S_P f_n>\lambda\},\mu_{\times}\{SF_n>\lambda\}\}\ge1-2^{-n}.
$$
Thus \eqref{eq:fs-level-form} fails in both one and two parameters.

Now let $\lambda=2$, $E_n=\{N_\beta F_n\le2\}$ and $\mathcal G_n=\{M_s\mathbf1_{E_n^c}\le\varepsilon\}$.
Note that $E_n^c\subseteq\Omega_n$ and that all balls are dyadic cosets. Thus
\begin{align*}
 \mu_{\times}(\mathcal G_n^c)
 \le& \varepsilon^{-2}\|M_s\mathbf1_{E_n^c}\|_2^2
 \le\varepsilon^{-2}\|M_1 M_2\mathbf1_{E_n^c}\|_2^2\\
 \le& 16\varepsilon^{-2}\mu_{\times}(\Omega_n)=16\varepsilon^{-2}2^{2m-n}.
\end{align*}
In fact, for any $\mathcal G_n$ with $\mu_{\times}(\mathcal G_n^c)\to0$,
\begin{align*}
 \int_{\mathcal G_n}(SF_n)^2\,d\mu_{\times}
 \ge& n\,\mu_{\times}\big(\mathcal G_n\cap((D\setminus B_n)\times D)\big)\\
 \ge& n\big[1-2^{-n}-\mu_{\times}(\mathcal G_n^c)\big]\to\infty ,
\end{align*}
whereas
$$
 \int_{E_n}(N_\beta F_n)^2\,d\mu_{\times}+4\mu_{\times}(E_n^c)
 =J_2(N_\beta F_n)\le 2^{2m}+4\cdot2^{2m-n}.
$$

Note that the open ball $B(x,t)$ equals $x+B_k$ for $2^{-k}<t<2^{1-k}$. Hence
\begin{align*}
 \left[S_{P,1}^{\mathrm{cont}}f(x) \right]^2
 =& \sum_k\bigg(\int_{2^{-k}}^{2^{1-k}}\left|\frac{\theta'(\log_2(2^kt))}{\log2}\right|^2
 \frac{dt}{t}\bigg)\frac1{\mu(B_k)}\int_{x+B_k}|D_k f(y)|^2\,d\mu(y)\\
 =& \frac1{\log2}\int_0^1|\theta'(v)|^2\,dv\,[S_Pf(x)]^2
 =:c_\theta[S_Pf(x)]^2 .
\end{align*}
Similarly $S_{P,H;1}^{\mathrm{cont}}F=c_\theta SF$ for the same $\theta$ in both variables. It follows from convexity that
$$
 N_{P,\beta}^{\mathrm{cont}}f\le N_{P,2\beta}f,\quad N_\beta^{\mathrm{cont}}F\le N_{2\beta}F .
$$
For either choice of heights, decreasing the aperture from $1$ leaves each average unchanged (by
constancy on cosets); for $a>1$ we can use doubling. Therefore, for every $a>0$,
\begin{align*}
 \min\{S_{P,a}f_n,S_{P,a}^{\mathrm{cont}}f_n\}
 &\gtrsim_{a,\theta} S_P f_n\ge\sqrt n\,\mathbf1_{D\setminus B_n},
 \end{align*}
 and
 \begin{align*}
 \min\{S_{P,H;a}F_n,S_{P,H;a}^{\mathrm{cont}}F_n\}
 &\gtrsim_{a,\theta} SF_n\ge\sqrt n\,\mathbf1_{(D\setminus B_n)\times D}.
\end{align*}
Taking $\lambda=c(a,\theta)\sqrt n$ with $c(a,\theta)>0$ sufficiently small in \eqref{eq:fs-level-form}
and $\lambda=2$ in the local estimate, we complete the proof of Theorem~\ref{thm:kernel-failure}.
\end{proof}

\begin{remark}\label{rem:kernel-localization}
Note that $K_j(1)\ge2a_n>0$ for $j\in I_n$ with $t_j=a_n$, so the inclusion
$\operatorname{supp} K_j\subseteq\{x:|x|\le C2^{-j}\}$ fails for every fixed $C$ and all such $j$ large enough.
Let $E=\{N_{P,\beta}f_n\le2\}$ and take $m$ as above. Then $B_n\subseteq E^c\subseteq B_{n-m}$ (since
$P_k f_n\to f_n$ pointwise), and $x+B_{j+1}\subseteq E$ for $n>m$ and $x\in D\setminus B_{n-m}$.
Therefore, on branch $j$,
\begin{align*}
 (E_{j+1}^{(j)}-E_j^{(j)})\mathbf1_E(x)
 =& H_{j+1}\mathbf1_E(x)-T_n\mathbf1_E(x)\\
 =& T_n\mathbf1_{E^c}(x)\ge T_n\mathbf1_{B_n}(x)=\mu(B_n)>0,
\end{align*}
whereas $|E_j^{(j)}f_n(x)|=|T_nf_n(x)|=a_n^{-1}$ can be arbitrarily large despite
$|P_j f_n|\le2$ on $E$. For splines the conditional average along a string is the value of $P_jf$ at
its knot. In Subsection~\ref{sec:n-spline-forward} this allowed us to control all the averages in
each mixed term by $N_bf(w)$ at one point $w\in E$.
\end{remark}

\begin{remark}
For $\delta=2^{-M}$, $M\ge2$ an integer, keep $r_n,h_n,I_n$ and use
$$
 \rho_k=2^{-Mk},\quad H_{Mk},\quad B_{Mk},\quad a_n=\xi\exp(-4\cdot2^{Mu_n})
$$
in place of $2^{-k},H_k,B_k,a_n$, respectively. With this $a_n$ we define $t_j,\sigma_k$ as before and take $f_n=h_n/(a_n\mu(B_n))$. If
$2^m\ge\max\{1,2^M\beta\}$, then
$$
 H_{Mk}h_n=\mathbf1_{\{Mk>n\}}h_n,\quad H_Mg-H_0g=g,\quad
 \max\{2^{-n},2^M\beta2^{-Mk}\}\le2^{m-n}\quad(Mk>n)
$$
and the same $n$ differences have modulus $1$ on $D\setminus B_n$. Moreover, each coset of $B_{Mk}$
contains $2^M-1$ new representatives for $B_{M(k+1)}$, so that
$$
 d(x,Z^{k+1}\setminus Z^k)\le\rho_k,\quad
 B(x,\rho_k)=x+B_{Mk+1},\quad \mu(B(x,\rho_k))=\rho_k/2.
$$
For $M\ge10$ one can take both the separation and covering constants in \cite[Lemma~2.3]{H} equal to $1$; then $P_k$
and $D_k$ satisfy \cite[Definitions~2.8 and~2.4]{H} with any H\"older exponent in $(0,1)$.

For $\rho_k<t<2^M\rho_k$, either $B(x,at)\subseteq x+B_{Mk}$ (on which $D_kf$ is constant) or
$B(x,at)\supseteq x+B_{Mk}$ with $\mu(B(x,at))\le C_a2^M\mu(B_{Mk})$. The continuous area
integral therefore still controls the discrete one up to a constant. The maximal estimate holds with
$2^M\beta$ in place of $2\beta$.
\end{remark}

\section{Proof of Theorem~\ref{thm:hardy}}\label{sec:hardy}

Let $X=\prod_{i=1}^nX_i$, $1\le n<\infty$, where $\mu_i(X_i)=\infty$ for all $i$.

\subsection{Comparison with the product wavelet square function}\label{sec:area-hardy-spline}

\begin{theorem}\label{thm:spline-wavelet-area}
Let $a>0$ and $f\in L^1(X)\cup L^2(X)$. Then
$$
 \|S_a f\|_1\simeq\|S_a^{\mathrm{cont}}f\|_1\simeq\|Wf\|_1 .
$$
In particular, the three norms are finite or infinite together.
\end{theorem}

\begin{proof}
First let $n=1$; we drop the index $i$. Let $\mathcal V_j$ be the closed linear span in $L^2(X)$ of
the splines of level $j$. The wavelets and $P_j$ come from the same splines. By refinement and
\cite[Theorem~5.1 and Section~7]{AH} we have
$$
 D_j(v,\cdot)\in\mathcal V_j,\quad
 \psi_\alpha^k\in\mathcal V_{k+1}\ominus\mathcal V_k,\quad
 \mathcal V_k\subseteq\mathcal V_{k+1}.
$$
Hence only wavelets with $k<j$ occur in the expansion of $D_ju$. Conversely, to estimate
$\langle u,\psi_\alpha^k\rangle$ we only need the values of $P_{k+1}u$ at the knots of level $k+1$.

Let $Z^k=\{z_\alpha^k\}_\alpha$ and let $\mathcal Q_k$ be the set of cubes $Q=Q_\alpha^{k+1}$
centered at $y_Q=z_\alpha^{k+1}\in Z^{k+1}\setminus Z^k$. We write $\psi_Q=\psi_\alpha^k$ and
$G_ju=G_{j,a}u$ for $u\in L^1(X)\cup L^2(X)$. Let
$$
 W^{(k)}u(x)=\bigg(\sum_{Q\in\mathcal Q_k}|\langle u,\psi_Q\rangle|^2
          \frac{\mathbf1_Q(x)}{\mu(Q)}\bigg)^{1/2}.
$$
We also let $W_1u=(\sum_k|W^{(k)}u|^2)^{1/2}$ and $M_*h=(M\sqrt{|h|})^2$. Let $\eta$ be
the smaller of the spline and wavelet H\"older exponents. We shall prove
\begin{subequations}\label{eq:hardy-two-bounds}
\begin{equation}\label{eq:hardy-area-by-wave}
 G_ju(x)\lesssim\sum_{k<j}\delta^{(j-1-k)\eta} M_*(W^{(k)}u)(x)
\end{equation}
and
\begin{equation}\label{eq:hardy-wave-by-area}
 W^{(k)}u(x)\lesssim\sum_{j\le k+1}\delta^{(k+1-j)\eta} M_*(G_ju)(x).
\end{equation}
\end{subequations}

As in Lemma~\ref{lem:spline-ati}, let $V_k(x)=\mu(B(x,r_k))$. Take $\omega>0$ such that
$\mu(B(x,tr))\lesssim t^\omega\mu(B(x,r))$ for $t\ge1$. Write
$e_k(x,y)=\exp[-c(d(x,y)/r_k)^\varsigma]$, with $\varsigma>0$ the exponent in the wavelet estimates of
\cite[Theorem~7.1]{AH}, where $c>0$ may decrease from line to line.
The points of $Z^{k+1}$ are $r_{k+1}$-separated. By doubling,
$\#(Z^{k+1}\cap B(x,tr_k))\lesssim t^\omega$ for $t\ge1$; summing over annuli, we have
\begin{equation}\label{eq:hardy-knots}
 \sum_{z\in Z^{k+1}}\left(1+\frac{d(x,z)}{r_k}\right)^N e_k(x,z)\lesssim_N 1,\quad N\ge0 .
\end{equation}

To prove \eqref{eq:hardy-area-by-wave}, let $Q\in\mathcal Q_k$ and $y=y_Q$.
For $k\ge j$ we have $D_j\psi_Q=0$ by orthogonality to the splines of level $j$.
For $k<j$, by Lemma~\ref{lem:spline-ati} and \cite[Theorem~7.1]{AH},
\begin{align*}
 |D_j\psi_Q(v)|
 =& \left|\int_X D_j(v,t)[\psi_Q(t)-\psi_Q(v)]\,d\mu(t)\right|\\
 \lesssim& \frac1{V_{j-1}(v)}
  \int_{B(v,Cr_{j-1})}\left(\frac{d(v,t)}{r_k}\right)^\eta
                     \frac{e_k(v,y)}{\sqrt{V_k(y)}}\,d\mu(t)
 \lesssim \delta^{(j-1-k)\eta}\frac{e_k(v,y)}{\sqrt{V_k(y)}} ,
\end{align*}
where for $r_k<d(v,t)\le Cr_{j-1}$ we used the size estimates at both $v$ and $t$.
Indeed, $d(v,t)\le Cr_k$ in this case, so $e_k(t,y)\lesssim e_k(v,y)$ upon decreasing $c$.
For $u\in L^1(X)$ we expand $D_j(v,\cdot)$ in wavelets. By doubling, \eqref{eq:hardy-knots} and
$V_k(v)\ge V_j(v)$ ($k<j$),
\begin{align*}
 \sum_{k<j}\sum_{Q\in\mathcal Q_k}|D_j\psi_Q(v)|\,\|\psi_Q\|_\infty
 \lesssim& \sum_{k<j}\delta^{(j-1-k)\eta}\sum_{Q\in\mathcal Q_k}\frac{e_k(v,y_Q)}{V_k(y_Q)}\\
 \lesssim& \sum_{k<j}\frac{\delta^{(j-1-k)\eta}}{V_k(v)}
   \sum_{Q\in\mathcal Q_k}\left(1+\frac{d(v,y_Q)}{r_k}\right)^\omega e_k(v,y_Q)\\
 \lesssim& \sum_{k<j}\frac{\delta^{(j-1-k)\eta}}{V_k(v)}\lesssim\frac1{V_j(v)} ,
\end{align*}
and this $L^2$ series converges absolutely in $L^\infty$. For every $u\in L^1(X)\cup L^2(X)$,
therefore,
$$
 D_ju(v)=\sum_{k<j}\sum_{Q\in\mathcal Q_k}\langle u,\psi_Q\rangle D_j\psi_Q(v).
$$
For $Q\in\mathcal Q_k$ and $y=y_Q$, take $B=B(y,C(r_k+d(x,y)))$ containing $x$ and $Q$. Then
\begin{align*}
 \frac{|\langle u,\psi_Q\rangle|}{\sqrt{V_k(y)}}
 \simeq& \left(\frac1{\mu(Q)}\int_Q(W^{(k)}u)^{1/2}\,d\mu\right)^2\\
 \le& \left(\frac{\mu(B)}{\mu(Q)}\right)^2
       \left(\frac1{\mu(B)}\int_B(W^{(k)}u)^{1/2}\,d\mu\right)^2\\
 \lesssim& \left(1+\frac{d(x,y)}{r_k}\right)^{2\omega} M_*(W^{(k)}u)(x),
\end{align*}
where we used the disjointness of the cubes in $\mathcal Q_k$ and $\mu(Q)\simeq V_k(y)$.
Using $e_k(v,y)\lesssim e_k(x,y)$ for $v\in B(x,ar_j)$ and $k<j$ (upon decreasing $c$), we get
\begin{align*}
 G_ju(x)
 \le& \sup_{v\in B(x,ar_j)}|D_ju(v)|
 \lesssim\sum_{k<j}\delta^{(j-1-k)\eta}
    \sum_{Q\in\mathcal Q_k}\frac{|\langle u,\psi_Q\rangle|}{\sqrt{V_k(y_Q)}}e_k(x,y_Q)\\
 \lesssim& \sum_{k<j}\delta^{(j-1-k)\eta}M_*(W^{(k)}u)(x)
 \sum_{Q\in\mathcal Q_k}\left(1+\frac{d(x,y_Q)}{r_k}\right)^{2\omega}e_k(x,y_Q)\\
 \lesssim& \sum_{k<j}\delta^{(j-1-k)\eta}M_*(W^{(k)}u)(x),
\end{align*}
by \eqref{eq:hardy-knots}. This proves \eqref{eq:hardy-area-by-wave}.

Next we prove \eqref{eq:hardy-wave-by-area}. Fix $Q\in\mathcal Q_k$, $y=y_Q$ and $x\in Q$. For
$z\in Z^{k+1}$, let $s_z$ be the spline at $z$ of level $k+1$ and $m_z=\int_Xs_z\,d\mu$.
By \cite[Theorem~5.1 and Section~7]{AH}, the expansion of $\psi_Q$ in the level-$(k+1)$ spline basis
of $\mathcal V_{k+1}$ is locally finite and continuous. Evaluating at the knots $z\in Z^{k+1}$ yields
$$
 \psi_Q=\sum_{z\in Z^{k+1}}\psi_Q(z)s_z .
$$
Write $\rho_z=1+d(y,z)/r_{k+1}$. By doubling, $m_z\lesssim \rho_z^\omega V_k(y)$, and hence
\eqref{eq:hardy-knots} implies
$$
 \sum_z m_z|\psi_Q(z)|\rho_z^{2\omega+\eta}
 \lesssim\sqrt{V_k(y)}\sum_z \rho_z^{3\omega+\eta}e_k(y,z)\lesssim\sqrt{V_k(y)} .
$$
Thus
$$
 \sum_z m_z\psi_Q(z)=\int_X\psi_Q\,d\mu=0,\quad
 \sum_z|\psi_Q(z)|s_z\le\|\psi_Q\|_\infty\sum_zs_z=\|\psi_Q\|_\infty .
$$
In particular, we may pair the expansion with $u$ even for $u\in L^1(X)$. At the knots,
\begin{align*}
 \langle u,\psi_Q\rangle
 =& \sum_z\overline{\psi_Q(z)}\int_Xs_zu\,d\mu
 =\sum_z m_z\overline{\psi_Q(z)}P_{k+1}u(z)\\
 =& \sum_z m_z\overline{\psi_Q(z)}[P_{k+1}u(z)-P_{k+1}u(y)] .
\end{align*}

We argue as in the proof of \eqref{eq:single-edge}, keeping track of $\rho_z$.
If $j\le k+1$ and $w=z_\alpha^j$ with $s_\alpha^j(z)+s_\alpha^j(y)>0$, then
$d(x,w)\lesssim\rho_zr_j$. Write $B'=B(w,c'r_j)$ and $B=B(w,C\rho_zr_j)$ with $x\in B$.
For $c'>0$ sufficiently small and $v\in B'$, $B(v,c'r_j)\subseteq B(v,ar_j)\cap B(w,cr_j)$,
where $c$ is as in \eqref{eq:spline-inner-values}. Hence
$$
 (G_ju(v))^2
 \ge\frac1{\mu(B(v,ar_j))}\int_{B(v,c'r_j)}|D_ju|^2\,d\mu
 =\frac{\mu(B(v,c'r_j))}{\mu(B(v,ar_j))}|D_ju(w)|^2\gtrsim|D_ju(w)|^2 .
$$
Averaging in $v$, we obtain
$$
 |D_ju(w)|
 \lesssim\left(\frac1{\mu(B')}\int_{B'}(G_ju)^{1/2}\,d\mu\right)^2
 \le \left(\frac{\mu(B)}{\mu(B')}\right)^2 M_*(G_ju)(x)
 \lesssim \rho_z^{2\omega} M_*(G_ju)(x).
$$
It follows from \eqref{eq:spline-inner-values}, bounded overlap and H\"older continuity that
\begin{align*}
 |D_ju(z)-D_ju(y)|
 \le& \sum_\alpha |D_ju(z_\alpha^j)|\,|s_\alpha^j(z)-s_\alpha^j(y)|\\
 \lesssim& \rho_z^{2\omega}\left(\frac{d(z,y)}{r_j}\right)^\eta M_*(G_ju)(x)
 \le \rho_z^{2\omega+\eta}\delta^{(k+1-j)\eta} M_*(G_ju)(x).
\end{align*}
Note that $P_{j_0}u(v)\to0$ as $j_0\to-\infty$, by \eqref{eq:n-spline-coarse} with $n=1$ (recall that
$\mu(X)=\infty$). Telescoping at $z$ and $y$, we obtain
\begin{align*}
 |\langle u,\psi_Q\rangle|
 \le& \sum_z m_z|\psi_Q(z)|\,|P_{k+1}u(z)-P_{k+1}u(y)|\\
 \le& \sum_z m_z|\psi_Q(z)|\sum_{j\le k+1}|D_ju(z)-D_ju(y)|\\
 \lesssim& \bigg(\sum_z m_z|\psi_Q(z)|\rho_z^{2\omega+\eta}\bigg)
   \sum_{j\le k+1}\delta^{(k+1-j)\eta} M_*(G_ju)(x)\\
 \lesssim& \sqrt{\mu(Q)}\sum_{j\le k+1}\delta^{(k+1-j)\eta} M_*(G_ju)(x),
\end{align*}
using the $z$-sum bound above and $\mu(Q)\simeq V_k(y)$. Then \eqref{eq:hardy-wave-by-area} follows,
because the cubes in $\mathcal Q_k$ are disjoint.

Let $F=(\sum_j |h_j|^2)^{1/2}\in L^1(X)$, with $h_j/\sqrt F=0$ on $\{F=0\}$.
Applying the Cauchy--Schwarz inequality, we have
\begin{align*}
 M_*h_j(x)
 =& \sup_{B\ni x}\bigg(\frac1{\mu(B)}\int_B\sqrt{|h_j|}\,d\mu\bigg)^2\\
 \le& \sup_{B\ni x}\bigg(\frac1{\mu(B)}\int_B\sqrt F\,d\mu\bigg)
       \bigg(\frac1{\mu(B)}\int_B\frac{|h_j|}{\sqrt F}\,d\mu\bigg)\\
 \le& M(\sqrt F)(x)M(|h_j|/\sqrt F)(x).
\end{align*}
Hence by the $L^2$ bound for $M$,
\begin{align*}
 \bigg \|\,\bigg(\sum_j|M_*h_j|^2\bigg)^{1/2}\bigg \|_1
 \le& \|M(\sqrt F)\|_2\bigg(\sum_j\|M(|h_j|/\sqrt F)\|_2^2\bigg)^{1/2}\\
 \lesssim& \|\sqrt F\|_2\bigg(\int_{\{F>0\}}\frac{\sum_j|h_j|^2}{F}\,d\mu\bigg)^{1/2}
 =\|F\|_1 .
\end{align*}
With $\ell=j-1-k$ in the bound for $G_ju$ in \eqref{eq:hardy-two-bounds}, we have by
Minkowski's inequality in $\ell^2$ and the last estimate with $h_k=W^{(k)}u$,
\begin{align*}
 \|S_a u\|_1
 =& \bigg\|\bigg(\sum_j|G_j u|^2\bigg)^{1/2}\bigg\|_1\\
 \lesssim& \bigg\|\bigg(\sum_j\bigg[\sum_{\ell\ge0}\delta^{\ell\eta}
 M_*(W^{(j-1-\ell)}u)\bigg]^2\bigg)^{1/2}\bigg\|_1\\
 \le& \sum_{\ell\ge0}\delta^{\ell\eta}
 \bigg\|\bigg(\sum_j|M_*(W^{(j-1-\ell)}u)|^2\bigg)^{1/2}\bigg\|_1\\
 =& \frac1{1-\delta^\eta}
 \bigg\|\bigg(\sum_k|M_*(W^{(k)}u)|^2\bigg)^{1/2}\bigg\|_1
 \lesssim\|W_1u\|_1 .
\end{align*}
The reverse inequality follows similarly from \eqref{eq:hardy-wave-by-area} with
$\ell=k+1-j$ and $h_j=G_ju$. Thus
\begin{equation}\label{eq:hardy-one-comparison}
 \|S_a u\|_1\simeq\|W_1u\|_1,\quad u\in L^1(X)\cup L^2(X).
\end{equation}

If $n=1$, the continuous-height bound follows directly from \eqref{eq:spline-continuous-height}.
When $n\ge2$, we iterate \eqref{eq:hardy-one-comparison} in each variable. To this end, define the
linear operators
$$
 \mathcal A_{k,Q}u(x)=\frac{1}{\mu(B(x,ar_k))^{1/2}}
       \int_{B(x,ar_k)}D_ku(y)\overline{\psi_Q(y)}\,d\mu(y)
$$
and
$$
 \mathcal W_Q u(x)=\frac{\mathbf1_Q(x)}{\mu(Q)^{1/2}}\langle u,\psi_Q\rangle .
$$
In $\mathcal A_{k,Q}$, the index $Q$ runs over all wavelet cubes of all levels for each fixed $k$.
For $B=B(x,ar_k)$, by the support and size estimates for $D_k$,
\begin{align*}
 |\mathcal A_{k,Q}(x,z)|
 &=\frac1{\mu(B)^{1/2}}\bigg|\int_B D_k(y,z) \, \overline{\psi_Q(y)}\,d\mu(y)\bigg|\\
 &\le\frac{\|\psi_Q\|_2}{\mu(B)^{1/2}} \left(\int_B |D_k(y,z)|^2\,d\mu(y)\right)^{1/2}\\
 &\le\sup_{y\in B}|D_k(y,z)|
 \lesssim_a\frac{\mathbf1_{B(x,C_a r_k)}(z)}{\mu(B(x,r_k))}.
\end{align*}
These estimates also imply $\mathbf1_B D_ku\in L^2(X)$ for $u\in L^1(X)\cup L^2(X)$. It then follows from Parseval's identity that
\begin{align*}
 \sum_{k,Q} \left|\mathcal A_{k,Q}u(x) \right|^2
 =& \sum_k\frac1{\mu(B(x,ar_k))}
    \sum_Q \left|\left\langle\mathbf1_{B(x,ar_k)}D_ku,\psi_Q\right\rangle\right|^2\\
 =& \sum_k\frac1{\mu(B(x,ar_k))}\int_{B(x,ar_k)} \left|D_ku(y)\right|^2\,d\mu(y)=S_a u(x)^2 ,
\end{align*}
and by definition $\sum_Q|\mathcal W_Q u(x)|^2=W_1u(x)^2$.

Let $u_1,\ldots,u_m\in L^q(X)$, $q=1$ or $2$, and let
$\epsilon_1,\ldots,\epsilon_m$ be independent random signs.
By Khintchine's inequality in $\ell^2$ and \eqref{eq:hardy-one-comparison},
\begin{align}\label{eq:hardy-vector}
 \int_X\bigg(\sum_{\ell=1}^m |S_a u_\ell|^2\bigg)^{1/2}d\mu
 \simeq& \mathbb E_\epsilon
       \bigg \|S_a \bigg(\sum_{\ell=1}^m\epsilon_\ell u_\ell\bigg)\bigg\|_1
 \simeq \mathbb E_\epsilon
       \bigg \|W_1\bigg(\sum_{\ell=1}^m\epsilon_\ell u_\ell\bigg)\bigg \|_1
 \notag\\
 \simeq& \int_X\bigg(\sum_{\ell=1}^m |W_1u_\ell|^2\bigg)^{1/2}d\mu ,
\end{align}
where we applied Khintchine's inequality to $(\mathcal A_{k,Q}u_\ell(x))_{k,Q}$ and
$(\mathcal W_Q u_\ell(x))_Q$, first for finite families of indices and then by monotone convergence.

Let $\mathcal U^i$ be either $\mathcal A^i$ or $\mathcal W^i$ ($1\le i\le n$), indexed by $\zeta_i$
with kernel $K^i_{\zeta_i}$. By the estimate above and \cite[Theorem~7.1]{AH}, we have
$K^i_{\zeta_i}(x_i,\cdot)\in L^\infty(X_i)\cap L^2(X_i)$. For $f\in L^q(X)$ ($q=1,2$), H\"older's
inequality yields
$$
 \int_X |f(y)|\prod_i |K^i_{\zeta_i}(x_i,y_i)|\,d\mu(y)
 \le\|f\|_{L^q(X)}\prod_i\|K^i_{\zeta_i}(x_i,\cdot)\|_{L^{q'}(X_i)}<\infty .
$$
Hence the operators $\mathcal U^i_{\zeta_i}$ commute by Fubini's theorem. Fix $j$ and
$x'=(x_i)_{i\ne j}$, and write $u_{\zeta',x'}(x_j)=(\prod_{i\ne j}\mathcal U^i_{\zeta_i})f(x)$ for
$\zeta'=(\zeta_i)_{i\ne j}$.
By H\"older's inequality in the variables other than $x_j$,
$$
 \|u_{\zeta',x'}\|_{L^q(X_j)}
 \le\|f\|_{L^q(X)}\prod_{i\ne j}\|K^i_{\zeta_i}(x_i,\cdot)\|_{L^{q'}(X_i)} .
$$
Writing $d\mu'(x')=\prod_{i\ne j}d\mu_i(x_i)$, we obtain
\begin{align*}
 \int_X \bigg(\sum_{\zeta'}\sum_{k_j,Q_j}
  \bigg|\mathcal A^j_{k_j,Q_j}\prod_{i\ne j}\mathcal U^i_{\zeta_i} f(x)
  \bigg|^2\bigg)^{1/2}\,d\mu(x)
 =& \int\int_{X_j}\bigg(\sum_{\zeta'}|S_a^{(j)}u_{\zeta',x'}(x_j)|^2\bigg)^{1/2}d\mu_j(x_j)\,d\mu'(x')\\
 \simeq& \int\int_{X_j}\bigg(\sum_{\zeta'}|W_1^{(j)}u_{\zeta',x'}(x_j)|^2\bigg)^{1/2}d\mu_j(x_j)\,d\mu'(x')\\
 =& \int_X\bigg(\sum_{\zeta'}\sum_{Q_j}
  \bigg|\mathcal W^j_{Q_j}\prod_{i\ne j}\mathcal U^i_{\zeta_i} f(x)
  \bigg|^2\bigg)^{1/2}\,d\mu(x),
\end{align*}
where for fixed $x'$ we applied \eqref{eq:hardy-vector} in $X_j$ first to a finite family
of the $u_{\zeta',x'}$ and then used monotone convergence.
For fixed $x,\boldsymbol k$ the product kernel bounds imply
$\mathbf1_{R_{a,\boldsymbol k}(x)}\big(\prod_iD^i_{k_i}\big)f\in L^2(X)$ even for $f\in L^1(X)$.
By Parseval's identity for this function and the comparison above for $j=1,\ldots,n$,
\begin{align*}
 \|S_a f\|_1
 =& \int_X \bigg(\sum_{\boldsymbol k}\sum_{Q_1,\ldots,Q_n}
      \bigg|\prod_{i=1}^n\mathcal A^i_{k_i,Q_i}f(x)\bigg|^2\bigg)^{1/2}d\mu(x)\\
 \simeq& \int_X \bigg(\sum_{Q_1,\ldots,Q_n}
      \bigg|\prod_{i=1}^n\mathcal W^i_{Q_i}f(x)\bigg|^2\bigg)^{1/2}d\mu(x)
 =\|Wf\|_1 .
\end{align*}
By \eqref{eq:spline-continuous-height},
$$
 \|Wf\|_1\simeq\|S_a f\|_1\lesssim\|S_a^{\mathrm{cont}}f\|_1
 \lesssim\|S_{c_0a}f\|_1\simeq\|Wf\|_1 ,
$$
which proves the comparison for continuous heights as well.
\end{proof}

\subsection{The \texorpdfstring{$L^1$}{L1} characterization}

\begin{proof}[Conclusion of the proof of Theorem~\ref{thm:hardy}]
We use Theorem~\ref{thm:intro} for $n=1$ and Theorem~\ref{thm:shared-dyadic-fs} for $n\ge2$.
By \eqref{eq:layer-p} with $p=1$ and Theorem~\ref{thm:spline-wavelet-area},
\begin{equation}\label{eq:hardy-four-norms}
 \|\mathcal R f\|_1\simeq\|N_b^{\mathrm{cont}}f\|_1\simeq
 \|S_a^{\mathrm{cont}}f\|_1\simeq\|Wf\|_1,\quad f\in L^1(X)\cup L^2(X).
\end{equation}

To estimate $\|f\|_1$ we take a common height in all variables.
The measure $\mu$ is doubling for $d(x,y)=\max_i d_i(x_i,y_i)$,
since $B_d(x,t)=\prod_i B_i(x_i,t)$. At each Lebesgue point $x$ of
$f\in L^1(X)\cup L^2(X)$, we have
\begin{align*}
 \bigg|\bigg(\prod_{i=1}^n P_t^{i,\mathrm{cont}}\bigg)f(x)-f(x)\bigg|
 \le& \int_X\prod_{i=1}^nP_t^{i,\mathrm{cont}}(x_i,y_i)|f(y)-f(x)|\,d\mu(y)\\
 \lesssim& \frac{1}{\mu(B_d(x,Ct))}
     \int_{B_d(x,Ct)} |f(y)-f(x)|\,d\mu(y)\to0
\end{align*}
as $t\to0$. Hence $|f|\le\mathcal R f$ almost everywhere and by
\eqref{eq:hardy-four-norms},
\begin{equation}\label{eq:hardy-embedding}
 \|f\|_1\le\|\mathcal R f\|_1\le\|N_b^{\mathrm{cont}}f\|_1\lesssim\|S_a^{\mathrm{cont}}f\|_1 .
\end{equation}
In particular, $\|S_a^{\mathrm{cont}}f\|_1$ is a norm on the space of $L^2$ functions for which it is finite.

Let $f_j\in L^2(X)$ with $S_a^{\mathrm{cont}}f_j\in L^1(X)$ and
$\|S_a^{\mathrm{cont}}(f_j-f_m)\|_1\to0$ as $j,m\to\infty$.
By \eqref{eq:hardy-embedding}, $f_j\to f$ in $L^1(X)$ for some $f\in L^1(X)$.
For fixed $\boldsymbol t$ and $y$,
$$
 |Q_{\boldsymbol t}(f_m-f)(y)|
 \le\|Q_{\boldsymbol t}(y,\cdot)\|_\infty\|f_m-f\|_1\to0 .
$$
Let
$$
 d\vartheta_x(y,\boldsymbol t)=
 \frac{\mathbf1_{R_a(x;\boldsymbol t)}(y)}{\mu(R_a(x;\boldsymbol t))}\,d\mu(y)\prod_{i=1}^n\frac{dt_i}{t_i}.
$$
By Fatou's lemma (first on each cone, then on $X$) we have
\begin{align*}
 \|S_a^{\mathrm{cont}}(f_j-f)\|_1
 =& \int_X\bigg(\int\lim_{m\to\infty}|Q_{\boldsymbol t}(f_j-f_m)(y)|^2\,d\vartheta_x(y,\boldsymbol t)\bigg)^{1/2}d\mu(x)\\
 \le& \int_X\liminf_{m\to\infty} S_a^{\mathrm{cont}}(f_j-f_m)(x)\,d\mu(x)\\
 \le& \liminf_{m\to\infty}\|S_a^{\mathrm{cont}}(f_j-f_m)\|_1\to0\quad\text{as }j\to\infty .
\end{align*}
In particular, $\|S_a^{\mathrm{cont}}f_j\|_1\to0$ when $f=0$. Therefore, the completion embeds
injectively into $L^1(X)$ with
$$
 \|f\|_{H^1_{\mathrm{prod}}}=\lim_{j\to\infty}\|S_a^{\mathrm{cont}}f_j\|_1=\|S_a^{\mathrm{cont}}f\|_1 .
$$

Conversely, let $f\in L^1(X)$ with one of the norms in \eqref{eq:hardy-four-norms} finite. Let $\mathcal F_m$ be
increasing finite sets exhausting the wavelet rectangles. By the
wavelet size bound and orthonormality, we have
$$
 f_m:=\sum_{R\in\mathcal F_m}\langle f,\psi_R\rangle\psi_R\in L^1\cap L^2,\quad
 \|S_a^{\mathrm{cont}}f_m\|_1\simeq\|Wf_m\|_1\le\|Wf\|_1<\infty .
$$
That is, $f_m$ lies in the defining subspace. Applying \eqref{eq:hardy-four-norms} and
\eqref{eq:hardy-embedding} to $f-f_m\in L^1$, we obtain
\begin{align*}
 &\|f-f_m\|_1+\|S_a^{\mathrm{cont}}(f-f_m)\|_1+\|N_b^{\mathrm{cont}}(f-f_m)\|_1\\
 \lesssim& \|W(f-f_m)\|_1
 =\int_X\bigg(\sum_{R\notin\mathcal F_m}|\langle f,\psi_R\rangle|^2
             \frac{\mathbf1_R(x)}{\mu(R)}\bigg)^{1/2}d\mu(x)\to0 ,
\end{align*}
where the integrand tends to zero almost everywhere and is dominated by $Wf$.
This proves \eqref{eq:intro-H} and the density of finite sums of product wavelets. It also follows
from \eqref{eq:intro-H} that the space does not depend on $a$ and $\theta$, since the square function
$W$ involves neither of them.

For $n=2$, Han, Li and Ward \cite[Definitions~4.7(a) and~5.1]{HLW} define the Hardy space
of distributions by the $L^1$ norm of their discrete product square function.
For a wavelet $\psi_{\alpha_i}^{k_i}$ at a new knot, we follow He, Yang and Zheng
\cite[proof of Proposition~3.11]{HYZ} and use $Q_{\alpha_i}^{k_i+1}$ for the cube
denoted by $Q_{\alpha_i}^{k_i}$ in \cite[(4.10)]{HLW}.
With this convention their norm on finite wavelet sums is
$$
 \bigg \|\bigg(\sum_{k_1,k_2}\sum_{\alpha_1,\alpha_2}
\left|\langle f,\psi_{\alpha_1}^{k_1}\otimes\psi_{\alpha_2}^{k_2}\rangle \right|^2
 \prod_{i=1}^2\frac{\mathbf1_{Q_{\alpha_i}^{k_i+1}}}{\mu_i(Q_{\alpha_i}^{k_i+1})}
 \bigg)^{1/2}\bigg \|_1=\|Wf\|_1 ,
$$
where the sums in $\alpha_i$ run over the new knots of generation $k_i+1$.
Since finite linear combinations of product wavelets are dense by \cite[proof of Proposition~3.11]{HYZ},
this isometric identity extends to an isomorphism between the two completions (see also
\cite[Corollary~5.6]{HLPW} for independence of the wavelet basis and reference grids when $n=2$).

One can also index each wavelet by the parent of its new-knot cube. More generally, suppose that for
every wavelet rectangle $R$ we choose a rectangle $R'$ and a product of balls $B_R$ such that
$$
 R\cup R'\subseteq B_R,\quad \mu(B_R)\le C\min\{\mu(R),\mu(R')\}.
$$
When $R'$ is the product of the parents of the sides of $R$, we take $B_R$ to be the product of the outer
balls from \eqref{pre:cube-balls}. By doubling and \eqref{pre:child}, we then have
$\mu(B_R)\lesssim\mu(R')\le\tau^{-1}\mu(R)$. For any finite linear combination $F$ of product
wavelets, define
$$
 W'F=\bigg(\sum_R \left|\langle F,\psi_R\rangle \right|^2
                   \frac{\mathbf1_{R'}}{\mu(R')}\bigg)^{1/2}.
$$
(Each $R$ is summed separately, even if several $R$ share the same $R'$.) Let
$E=\{WF\le\lambda\}$ and $G=\{M_s\mathbf1_{E^c}\le(2C)^{-1}\}$. If $x\in R'\cap G$, then, since
$M_s$ is uncentered,
$$
 \frac{\mu(R\cap E^c)}{\mu(R)}
 \le\frac{\mu(B_R)}{\mu(R)}\frac{\mu(B_R\cap E^c)}{\mu(B_R)}
 \le C M_s\mathbf1_{E^c}(x)\le\frac12 .
$$
Thus
\begin{align*}
 J_\lambda(W'F)
 \le& \int_G(W'F)^2\,d\mu+\lambda^2\mu(G^c)
 =\sum_{R:\,R'\cap G\ne\varnothing}|\langle F,\psi_R\rangle|^2
             \frac{\mu(R'\cap G)}{\mu(R')}+\lambda^2\mu(G^c)\\
 \le& 2\sum_R|\langle F,\psi_R\rangle|^2\frac{\mu(R\cap E)}{\mu(R)}
              +\lambda^2\mu(G^c)
 = 2\int_E(WF)^2\,d\mu+\lambda^2\mu(G^c)\\
 \lesssim& \int_E(WF)^2\,d\mu+\lambda^2\mu(E^c)=J_\lambda(WF),
\end{align*}
where $\mu(G^c)\le 4C^2\|M_s\mathbf1_{E^c}\|_2^2\lesssim\mu(E^c)$.
We interchange $R$ and $R'$ and use \eqref{eq:layer-p} with $p=1$:
$$
 2\|W'F\|_1=\int_0^\infty J_\lambda(W'F)\frac{d\lambda}{\lambda^2}
 \simeq\int_0^\infty J_\lambda(WF)\frac{d\lambda}{\lambda^2}=2\|WF\|_1 .
$$
Hence the two completions agree.

Next we show that the space does not depend on the choice of Auscher--Hyt\"onen wavelets. Let
$W_\psi$ and $W_{\widetilde\psi}$ be the wavelet square functions for two such bases on one factor $Y$.
By monotone convergence, the comparison of cubes above extends to all $u\in L^2(Y)$. Since the cube we
assign to each wavelet and the cube used in \cite[(1.13)]{HHL} lie in a common ball of comparable
measure, we can apply \cite[Theorem~1.1]{HHL} with $p=1$ and get
$$
 \|W_\psi u\|_1\simeq\|u\|_{H^1_{\mathrm{CW}}(Y)}
 \simeq\|W_{\widetilde\psi}u\|_1,\quad u\in L^2(Y),
$$
where $H^1_{\mathrm{CW}}(Y)$ is the Coifman--Weiss atomic Hardy space (the three norms are finite
or infinite together). Here the smaller H\"older exponent in \cite[p.~2201]{H} still allows $p=1$.

For $u\in L^2(Y)$ with $\|W_\psi u\|_1<\infty$ write $u=\sum_\ell\lambda_\ell a_\ell$ in $L^2(Y)$ as in
\cite[Section~2.3]{HHL}, with $(1,2)$-atoms $a_\ell$ supported in balls $B_\ell$. Since
$$
 \sum_\ell\|\lambda_\ell a_\ell\|_1
 \le\sum_\ell|\lambda_\ell|\mu(B_\ell)^{1/2}\|a_\ell\|_2
 \le\sum_\ell|\lambda_\ell|<\infty ,
$$
the series also converges to $u$ in $L^1(Y)$. This identifies the completion for $n=1$, since finite
sums of $(1,2)$-atoms lie in $L^2(Y)$ and are dense in $H^1_{\mathrm{CW}}(Y)$.

By Khintchine's inequality as in \eqref{eq:hardy-vector}, we also have, for finite families $(u_\ell)$
in $L^2(Y)$,
$$
 \bigg\|\bigg(\sum_\ell|W_\psi u_\ell|^2\bigg)^{1/2}\bigg\|_1
 \simeq\bigg\|\bigg(\sum_\ell|W_{\widetilde\psi}u_\ell|^2\bigg)^{1/2}\bigg\|_1 .
$$
Now let $W^{[j]}$ be the square function built with the second basis in the first $j$ factors and with
the first basis elsewhere.
Applying this estimate in $X_j$ to $u_{\zeta',x'}$ as in Theorem~\ref{thm:spline-wavelet-area},
first for finitely many $\zeta'$ and then by monotone convergence, we arrive at
$$
 \|Wf\|_1=\|W^{[0]}f\|_1\simeq\|W^{[1]}f\|_1\simeq\cdots
 \simeq\|W^{[n]}f\|_1=\|\widetilde Wf\|_1,\quad f\in L^2(X).
$$
By \eqref{eq:hardy-four-norms} and \eqref{eq:hardy-embedding}, the area norms are equivalent
on the same defining subspace of $L^2(X)$ and the completions have the same $L^1$ limits.

Finally suppose $\big(\sum_R|c_R|^2\mathbf1_R/\mu(R)\big)^{1/2}\in L^1(X)$.
Write $F_{\mathcal F}=\sum_{R\in\mathcal F}c_R\psi_R$ for finite $\mathcal F$.
For $\mathcal F\cap\mathcal F_m=\varnothing$, by \eqref{eq:hardy-four-norms} and
\eqref{eq:hardy-embedding},
\begin{align*}
 \|F_{\mathcal F}\|_1
 \lesssim& \|F_{\mathcal F}\|_{H^1_{\mathrm{prod}}}\simeq\|WF_{\mathcal F}\|_1\\
 =& \bigg\|\bigg(\sum_{R\in\mathcal F}
          |c_R|^2\frac{\mathbf1_R}{\mu(R)}\bigg)^{1/2}\bigg\|_1\\
 \le& \bigg\|\bigg(\sum_{R\notin\mathcal F_m}
          |c_R|^2\frac{\mathbf1_R}{\mu(R)}\bigg)^{1/2}\bigg\|_1\to0
 \quad\text{as }m\to\infty ,
\end{align*}
where the last step follows by dominated convergence. Thus the series converges unconditionally
to some $v$ in $H^1_{\mathrm{prod}}(X)$ and $L^1(X)$. For fixed $R$ and $m$ with $R\in\mathcal F_m$,
$$
 |\langle v,\psi_R\rangle-c_R|
 =|\langle v-F_{\mathcal F_m},\psi_R\rangle|
 \le\|v-F_{\mathcal F_m}\|_1\|\psi_R\|_\infty\to0 .
$$
If $v'\in L^1(X)$ has the same coefficients, then
$\|v-v'\|_1\lesssim\|W(v-v')\|_1=0$.
\end{proof}

\section{Modular endpoint estimates}\label{czo:sec}

\subsection{The maximal functions and the area integrals}

For $j\ge0$ let $\Phi_j(v)=v(1+\log^+v)^j$ for $v>0$ and $\Phi_j(0)=0$, so that $\Phi_1=\Phi$.
As in Subsection~\ref{pre:systems}, let $M_i$ be the uncentered maximal operator over balls in $X_i$.

\begin{corollary}\label{cor:modular-n}
Let $X=\prod_{i=1}^n X_i$, $1\le n<\infty$, and let $N$ and $S$ be as in Theorem~\ref{thm:spline-calderon}.
For $\lambda>0$ and $f$ with $\int_X\Phi_{n-1}(|f|)\,d\mu<\infty$,
\begin{equation}\label{eq:modular-strong}
 \mu\{M_s f>\lambda\}\le\mu\{M_1\cdots M_n f>\lambda\}
 \lesssim_n\int_{\{|f|>2^{-n}\lambda\}}\Phi_{n-1}(|f|/\lambda)\,d\mu ,
\end{equation}
\begin{equation}\label{eq:modular-trunc}
 \mu\{Nf>\lambda\}\le\lambda^{-2}J_\lambda(Nf)
 \lesssim\int_X\Phi_{n-1}(|f|/\lambda)\,d\mu
\end{equation}
and
\begin{equation}\label{eq:spline-modular}
 \mu\{Sf>\lambda\}\le\lambda^{-2}J_\lambda(Sf)
 \lesssim\lambda^{-2}J_\lambda(Nf)\lesssim\int_X\Phi_{n-1}(|f|/\lambda)\,d\mu ,
\end{equation}
where in \eqref{eq:spline-modular} we take $N=N_b^{\mathrm{cont}}$ for $S=S_a^{\mathrm{cont}},S_a$
and $N=N^d$ for $S=S^d,S^d_{\mathrm{H}}$.
\end{corollary}

\begin{proof}
Write $x=(x_1,x')$ and $d\mu=d\mu_1\,d\mu'$. Let $v=M_2\cdots M_n f$ for $n\ge2$ and $v=f$
for $n=1$, in which case the integral in $x'$ is omitted.
Note that $M_1(v\mathbf1_{\{|v|\le u/2\}})\le u/2$, so that by the weak type $(1,1)$ estimate in $X_1$
we have
\begin{align*}
 \mu\{M_s f>u\}
 \le& \mu\{M_1 v>u\}
 \le \int\mu_1\{x_1:M_1(v\mathbf1_{\{|v|>u/2\}})(x_1,x')>u/2\}\,d\mu'(x')\\
 \lesssim& \frac1u\int\int_{X_1}|v(x_1,x')|\mathbf1_{\{|v|>u/2\}}(x_1,x')\,d\mu_1(x_1)\,d\mu'(x')
 = \frac1u\int_{\{|v|>u/2\}}|v|\,d\mu .
\end{align*}
This proves \eqref{eq:modular-strong} for $n=1$. For $n\ge2$ let $F=\{|f|>2^{-n}\lambda\}$.
Applying the induction hypothesis in $x'$ for almost every $x_1$ and using Tonelli's theorem, we have
\begin{align*}
 \mu\{M_1v>\lambda\}
 &\lesssim\lambda^{-1}\int_{\{v>\lambda/2\}}v\,d\mu
 =\frac12\mu\{v>\lambda/2\}+\lambda^{-1}\int_{\lambda/2}^\infty\mu\{v>u\}\,du\\
 &\lesssim_n\int_F\bigg[\Phi_{n-2}(2|f|/\lambda)
 +\frac1\lambda\int_{\lambda/2}^{2^{n-1}|f|}\Phi_{n-2}(|f|/u)\,du\bigg]\,d\mu\\
 &\lesssim_n\int_F\frac{|f|}{\lambda}
 \bigg(1+\log^+\frac{2|f|}{\lambda}\bigg)^{n-2}
 \bigg(1+\log\frac{2^n|f|}{\lambda}\bigg)\,d\mu\\
 &\lesssim_n\int_F\Phi_{n-1}(|f|/\lambda)\,d\mu ,
\end{align*}
where $|f|>2^{1-n}u$ restricts the inner integral to $u<2^{n-1}|f|$ and
$\log^+(|f|/u)\le\log^+(2|f|/\lambda)$ for $u\ge\lambda/2$.

By \eqref{pre:cube-balls}, Lemma~\ref{lem:spline-ati} and \eqref{eq:spline-continuous-height},
$Nf\le C M_1\cdots M_n f$. Then, by \eqref{eq:modular-strong}, we have
\begin{align*}
 \lambda^{-2}J_\lambda(Nf)
 =& 2\int_0^1 u\,\mu\{Nf>u\lambda\}\,du
 \le 2\int_0^1 u\,\mu\{M_1\cdots M_n f>u\lambda/C\}\,du\\
 \lesssim& \int_X\int_0^1 u\Phi_{n-1}(|f|/(u\lambda))\,du\,d\mu\\
 \le& \int_X\Phi_{n-1}(|f|/\lambda)\,d\mu
             \int_0^1(1+\log(1/u))^{n-1}\,du\\
 \lesssim& \int_X\Phi_{n-1}(|f|/\lambda)\,d\mu ,
\end{align*}
which proves \eqref{eq:modular-trunc}. Finally, \eqref{eq:spline-modular} follows from
Theorems~\ref{thm:intro} and~\ref{thm:shared-dyadic-fs} and \eqref{eq:spline-continuous-height}, since
$f\in L^1(X)$.
\end{proof}

\subsection{Product Calder\'on--Zygmund operators}\label{pre:product-kernels}

In Theorem~\ref{thm:intro-T} we use Journ\'e's operator-valued kernels \cite{Journe} (see also \cite{HLL,CLLP}).
Let $X=X_1\times X_2$ be a product of two spaces of homogeneous type. The measures may be finite
and may have atoms. Writing $V_i(x,y)=\mu_i(B_i(x,d_i(x,y)))$ for $x\ne y$ in $X_i$ (note that
$V_i(x,y)\simeq V_i(y,x)$, allowing a common denominator in both regularity bounds), we say that $k$ is
a Calder\'on--Zygmund kernel of order $0<\alpha_i\le1$ on $X_i$ if $|k(x,y)|\le C_k/V_i(x,y)$ and,
whenever $2A_i d_i(y,y')\le d_i(x,y)$,
$$
 |k(x,y)-k(x,y')|+|k(y,x)-k(y',x)|
 \le \frac{C_k}{V_i(x,y)}\left(\frac{d_i(y,y')}{d_i(x,y)}\right)^{\alpha_i}.
$$
We write $U\in\mathrm{CZ}_i$ if $U$ is bounded on $L^2(X_i)$ and has such a kernel $k$,
that is, for $u,v\in L^2(X_i)$ with bounded, separated supports,
$$
 \langle Uu,v\rangle=\iint\overline{v(x)}k(x,y)u(y)\,d\mu_i(y)d\mu_i(x).
$$
Write $\|U\|_{\mathrm{CZ}_i}=\|U\|_{2\to2}+C_k$, with the least possible $C_k$.

Let $T$ be bounded on $L^2(X)$. For $i=1,2$ and $j=3-i$, assume that $T$ has a kernel
$K_i(x,y)$, $x\ne y$ in $X_i$, with values in $\mathrm{CZ}_j$.
Writing the factors in the order $X_i\times X_j$, we require
\begin{equation}\label{czo:partial}
 \langle T(u\otimes h),v\otimes q\rangle
 =\iint_{X_i^2}u(y)\overline{v(x)}
       \langle K_i(x,y)h,q\rangle\,d\mu_i(y)d\mu_i(x)
\end{equation}
for $L^2$ functions of bounded support, with only the supports of $u$ and
$v$ required to be separated.
Assume further that $\|K_i(x,y)\|_{\mathrm{CZ}_j}\le C/V_i(x,y)$, and whenever
$2A_i d_i(y,y')\le d_i(x,y)$,
\begin{equation}\label{czo:kernel}
 \|K_i(x,y)-K_i(x,y')\|_{\mathrm{CZ}_j}
 +\|K_i(y,x)-K_i(y',x)\|_{\mathrm{CZ}_j}
 \le \frac{C}{V_i(x,y)}\left(\frac{d_i(y,y')}{d_i(x,y)}\right)^{\alpha_i}.
\end{equation}
The constant in Theorem~\ref{thm:intro-T} depends solely on the space constants, the kernel bounds and
$\|T\|_{2\to2}$.

\begin{remark}
For $x\in X_i$ and $r>0$, let $b_{x,r}=\mathbf1_{B_i(x,r)}/\mu_i(B_i(x,r))$. By continuity off the
diagonal, one can check that the kernel of $U\in\mathrm{CZ}_i$ satisfies
$$
 k(x,y)=\lim_{r\to0^+}\langle U b_{y,r},b_{x,r}\rangle,\quad x\ne y .
$$
In particular the kernel of $U-V$ is the difference of the two kernels.
If $x_i\ne y_i$ for $i=1,2$, then applying \eqref{czo:partial} in either variable and letting $r\to0^+$
identifies both scalar kernels with
$$
 K(x_1,y_1;x_2,y_2)=\lim_{r\to0^+}
 \langle T(b_{y_1,r}\otimes b_{y_2,r}),b_{x_1,r}\otimes b_{x_2,r}\rangle .
$$
Besides, the H\"older condition in $X_2$ and \eqref{czo:kernel} imply that, whenever
$2A_i d_i(y_i,y_i')\le d_i(x_i,y_i)$ ($i=1,2$),
\begin{align*}
 &\big|K(x_1,y_1;x_2,y_2)-K(x_1,y_1';x_2,y_2)
  -K(x_1,y_1;x_2,y_2')+K(x_1,y_1';x_2,y_2')\big|\\
 \le& \frac{\|K_1(x_1,y_1)-K_1(x_1,y_1')\|_{\mathrm{CZ}_2}}{V_2(x_2,y_2)}
       \left(\frac{d_2(y_2,y_2')}{d_2(x_2,y_2)}\right)^{\alpha_2}\\
 \le& C\prod_{i=1}^2
 \frac{1}{V_i(x_i,y_i)}\left(\frac{d_i(y_i,y_i')}{d_i(x_i,y_i)}\right)^{\alpha_i},
\end{align*}
which is the usual mixed-difference bound (in the proof below, however, we use the full
$\mathrm{CZ}_2$ norm, which allows integration over a strip without separating the second variables).
\end{remark}

\subsection{The modular \texorpdfstring{$L\log L$}{L log L} estimate for \texorpdfstring{$T$}{T}}

\begin{proof}[Proof of Theorem~\ref{thm:intro-T}]
First suppose $\mu_1(X_1)=\mu_2(X_2)=\infty$ and $f\in L^2(X)\cap L\log^+L(X)$. By scaling $f$ to
$f/\lambda$, it suffices to prove
$$
 \mu\{|Tf|>1\}\lesssim_T D_\Phi,\quad D_\Phi=\int_X\Phi(|f|)\,d\mu .
$$
The argument follows \cite[Sections~4 and~5.3]{CLLP} and uses the Haar expansion from
Subsection~\ref{pre:haar} together with \eqref{eq:shared-haar-square}. Write $S=S^d_{\mathrm{H}}f$ and $\Omega_k=\{S>2^k\}$ ($k\ge0$). By
\eqref{eq:spline-modular} of Corollary~\ref{cor:modular-n} with $n=2$,
\begin{equation}\label{czo:levels}
 J_1(S)\lesssim D_\Phi,\quad
 \mu(\Omega_k)\lesssim\int_X\Phi(2^{-k}|f|)\,d\mu\le 2^{-k}D_\Phi .
\end{equation}

For a finite collection $\mathcal F$ of dyadic rectangles, write
$$
 f_{\mathcal F}=\sum_{Q\in\mathcal F} f_Q,\quad
 f_Q=\sum_{\boldsymbol u}\langle f,h_Q^{\boldsymbol u}\rangle h_Q^{\boldsymbol u},
 \quad g=\sum_{\substack{Q\in\mathcal F\\2\mu(Q\cap\Omega_0)\le\mu(Q)}} f_Q .
$$
It follows from orthogonality and \eqref{eq:shared-haar-square} that
\begin{align*}
 \mu\{|Tg|>1/2\}
 &\lesssim_T\|g\|_2^2
 =\sum_{\substack{Q\in\mathcal F\\2\mu(Q\cap\Omega_0)\le\mu(Q)}}\|f_Q\|_2^2\\
 &\le 2\sum_{Q\in\mathcal F}\|f_Q\|_2^2\frac{\mu(Q\cap\Omega_0^c)}{\mu(Q)}
 =2\int_{\Omega_0^c}\sum_{Q\in\mathcal F}\|f_Q\|_2^2\frac{\mathbf1_Q}{\mu(Q)}\,d\mu\\
 &\le 2\int_{\Omega_0^c}S^2\,d\mu\le2J_1(S)\lesssim D_\Phi .
\end{align*}
Every remaining rectangle $Q\in\mathcal F$ admits a unique integer $k\ge0$ satisfying
$$
 \mu(Q\cap\Omega_{k+1})\le\frac12\mu(Q)<\mu(Q\cap\Omega_k).
$$
Writing $B_Q=B(Q_1)\times B(Q_2)$ for $Q=Q_1\times Q_2$, it follows from \eqref{pre:cube-balls}
and doubling that for every $x\in Q$,
$$
 M_s\mathbf1_{\Omega_k}(x)\ge\frac{\mu(B_Q\cap\Omega_k)}{\mu(B_Q)}
 \ge\frac{\mu(Q\cap\Omega_k)}{\mu(B_Q)}>\frac{\mu(Q)}{2\mu(B_Q)}\ge c,
$$
with $c>0$ depending only on the spaces and dyadic systems, so that
$$
 Q\subseteq U_k:=\{M_s\mathbf1_{\Omega_k}>c\},\quad
 \mu(U_k)\le c^{-2}\|M_s\mathbf1_{\Omega_k}\|_2^2\lesssim\mu(\Omega_k).
$$
Since $M_s$ is uncentered, $U_k$ is open. Because ancestor measures tend to $\infty$ in each coordinate,
we can choose a maximal dyadic rectangle $R$ with $Q\subseteq R\subseteq U_k$, always taking the
coarsest generation if a cube repeats (and likewise for all enlargements below). Writing $Q\mapsto(k,R)$
for this choice, we split
$$
 f_{\mathcal F}=g+\sum_{k\ge0}\sum_R a_{k,R},\quad
 a_{k,R}=\sum_{Q\mapsto(k,R)}f_Q .
$$
Note that every piece $a_{k,R}$ is supported in $R$ and integrates to $0$ in each coordinate.
For fixed $k$, by orthogonality,
\begin{align*}
 \sum_R\|a_{k,R}\|_2^2
 =& \sum_R\sum_{Q\mapsto(k,R)}\|f_Q\|_2^2
 \le 2\sum_R\sum_{Q\mapsto(k,R)}\|f_Q\|_2^2
              \frac{\mu(Q\setminus\Omega_{k+1})}{\mu(Q)}\\
 =& 2\int_{U_k\setminus\Omega_{k+1}}
        \sum_R\sum_{Q\mapsto(k,R)}\|f_Q\|_2^2\frac{\mathbf1_Q}{\mu(Q)}\,d\mu\\
 \le& 2\int_{U_k\setminus\Omega_{k+1}} S^2\,d\mu
 \le 2^{2k+3}\mu(U_k)\lesssim2^{2k}\mu(\Omega_k),
\end{align*}
where each $Q$ assigned to level $k$ lies in $U_k$ and occurs only once.
Fix $k\ge0$ and write $U=U_k$, $V=\{M_s\mathbf1_U>c\}$.
Then $V$ is open and $\mu(V)\lesssim\mu(U)$. For $R=I\times J$ as above, let $I'$ be
the largest dyadic cube containing $I$ such that $I'\times J\subseteq V$.
Next let $J'$ be the largest dyadic cube containing $J$ such that
$$
 \mu((I'\times J')\cap V)>\frac12\mu(I'\times J').
$$
Write $\rho_1(R)=\ell(I)/\ell(I')$ and $\rho_2(R)=\ell(J)/\ell(J')$.
We claim that
\begin{equation}\label{czo:packing}
 \sum_R\mu(R)\rho_i(R)^{2\alpha_i}\lesssim\mu(\Omega_k),\quad i=1,2 .
\end{equation}
We include the counting argument for the power weights in Journ\'e's covering lemma
\cite[Lemma~5.1, (5.2) and (5.3)]{HLPW} to make clear how we count repeated cubes.
Let $W$ have finite measure and let $\mathcal G$ be a family of distinct dyadic rectangles $I\times J$
in $W$ maximal in the second variable. For $I\in\mathcal D^1_l$ denote its ancestor of generation
$l-m$ by $I^{(m)}$, counting every step even if the cube repeats. For $R=I\times J\in\mathcal G$
take $\widehat I=I^{(m)}$ with $m\ge0$ maximal such that
$$
 \mu((I^{(m)}\times J)\cap W)>\frac12\mu(I^{(m)}\times J).
$$
Such an $m$ exists since $\mu(W)<\infty$ and $\mu_1(I^{(m)})\to\infty$. We group the rectangles with the same $m$ into
$\mathcal G_m$. For each $R=I\times J\in\mathcal G_m$ let
$$
 F_R=J\cap\bigcup_{\substack{H\times K\in\mathcal G_m\\ I^{(m+1)}\subseteq H}}K,\quad
 E_R=I\times(J\setminus F_R).
$$
Since $I^{(m+1)}\times F_R\subseteq W$, the maximality of $m$ implies
$$
 \frac{\mu(R\setminus E_R)}{\mu(R)}
 =\frac{\mu_2(F_R)}{\mu_2(J)}
 \le\frac{\mu((I^{(m+1)}\times J)\cap W)}{\mu(I^{(m+1)}\times J)}\le\frac12 .
$$
If $(x_1,x_2)\in E_R\cap E_{H\times K}$ with $R,H\times K\in\mathcal G_m$, then
$I^{(m+1)}\subseteq H$ would imply $x_2\in F_R$. Therefore the first sides differ by at most $m$ generations. At each
generation $x_1$ fixes $I$ and maximality in the second variable fixes $J$.
Hence
\begin{align*}
 \sum_{I\times J\in\mathcal G}\mu(I\times J)
      \left(\frac{\ell(I)}{\ell(\widehat I)}\right)^{2\alpha_1}
 =& \sum_{m\ge0}\delta_1^{2m\alpha_1}\sum_{R\in\mathcal G_m}\mu(R)
 \le 2\sum_{m\ge0}\delta_1^{2m\alpha_1}\int_W\sum_{R\in\mathcal G_m}\mathbf1_{E_R}\,d\mu\\
 \le& 2\mu(W)\sum_{m\ge0}(m+1)\delta_1^{2m\alpha_1}\lesssim\mu(W).
\end{align*}

Now let $W=U$. By the definition of $c$, we have $\widehat I\times J\subseteq V$ and hence
$\ell(I')\ge\ell(\widehat I)$. Therefore
$$
 \sum_R\mu(R)\rho_1(R)^{2\alpha_1}
 \le\sum_{R=I\times J}\mu(R)\left(\frac{\ell(I)}{\ell(\widehat I)}\right)^{2\alpha_1}
 \lesssim\mu(U)\lesssim\mu(\Omega_k),
$$
which is \eqref{czo:packing} for $i=1$. For $i=2$ we use the same counting bound for $V$, with
$X_1$ and $X_2$ interchanged. For fixed $J$, the cubes $I$ associated with the same $I'\times J$ are
pairwise disjoint (by dyadic nesting and the maximality of $I\times J$ in $U$). Recall that each $I'\times J$ is
maximal in the first variable inside $V$ and that $J'$ satisfies the density condition in $V$. A sum
over distinct rectangles $I'\times J$ yields
\begin{align*}
 \sum_R\mu(R)\rho_2(R)^{2\alpha_2}
 =& \sum_{I'\times J}
 \left(\frac{\ell(J)}{\ell(J')}\right)^{2\alpha_2}
 \mu_2(J)\sum_{I:\, I\mapsto I'}\mu_1(I)\\
 \le& \sum_{I'\times J}\mu(I'\times J)
       \left(\frac{\ell(J)}{\ell(J')}\right)^{2\alpha_2}
 \lesssim\mu(V)\lesssim\mu(U)\lesssim\mu(\Omega_k),
\end{align*}
which establishes \eqref{czo:packing} for $i=2$.

Let $\omega_1,\omega_2>0$ be such that $\mu_i(B_i(x,tr))\lesssim t^{\omega_i}\mu_i(B_i(x,r))$ for all
$t\ge1$, and $\omega=\omega_1+\omega_2$. As \eqref{czo:levels} only provides
$2^k\mu(\Omega_k)\lesssim D_\Phi$, without decay in $k$, we dilate both radii by $L_k=2^{k/(4\omega)}$,
which gains the factor $L_k^{-\alpha_i}$ on the $i$th strip. On the other hand, the exceptional measure grows
by $C L_k^{2\omega}=C2^{k/2}$ (note that $L_k^{2\omega}2^{-k}=2^{-k/2}$). Let
$$
 I^*=B_1(c_I,C L_k\ell(I')),\quad
 J^*=B_2(c_J,C L_k\ell(J')),\quad R^*=I^*\times J^*,
$$
where $C>2\max_{i=1,2} A_i C_{1,i}$ and $C_{1,i}$ is the outer constant in \eqref{pre:cube-balls} for
$X_i$, so that $I'\times J'\subseteq R^*$. By doubling and the choice of $J'$, for $x\in R^*$ we have
$$
 M_s\mathbf1_V(x)\ge\frac{\mu(V\cap R^*)}{\mu(R^*)}
 \ge \frac{\mu(V\cap(I'\times J'))}{C_* L_k^\omega\mu(I'\times J')}
 > \frac{1}{2C_* L_k^\omega}
$$
for some fixed $C_*>0$. By the $L^2$ boundedness of $M_s$ and \eqref{czo:levels},
\begin{align}\label{czo:exceptional}
 \mu\Big(\bigcup_R R^*\Big)
 \le& \mu\{M_s\mathbf1_V>(2C_*L_k^\omega)^{-1}\}
 \lesssim L_k^{2\omega}\|M_s\mathbf1_V\|_2^2 \notag\\
 \lesssim& L_k^{2\omega}\mu(V)\lesssim 2^{k/2}\mu(\Omega_k)\lesssim 2^{-k/2}D_\Phi .
\end{align}

For $a_R=a_{k,R}$ we claim that
\begin{equation}\label{czo:outside}
 \int_{(R^*)^c}|Ta_R|\,d\mu
 \lesssim_T\mu(R)^{1/2}\|a_R\|_2
       \sum_{i=1}^2 L_k^{-\alpha_i}\rho_i(R)^{\alpha_i}.
\end{equation}
First, let $U_2\in\mathrm{CZ}_2$ and let $h\in L^2(X_2)$ vanish off $J$
with $\int_J h\,d\mu_2=0$. Then
\begin{equation}\label{czo:one-cube}
 \|U_2h\|_1\lesssim \mu_2(J)^{1/2} \|U_2\|_{\mathrm{CZ}_2} \|h\|_2 .
\end{equation}
Let $k_2$ be the kernel of $U_2$ and $B=B_2(c_J,C\ell(J))$. By cancellation, we have
\begin{align*}
 \|U_2h\|_1
 \le& \mu_2(B)^{1/2}\|U_2h\|_2+
 \int_{B^c}\left|\int_J \big[k_2(x,y)-k_2(x,c_J)\big]\, h(y)\,d\mu_2(y)\right|\,d\mu_2(x)\\
 \le& \mu_2(B)^{1/2}\|U_2h\|_2+
 \int_J|h(y)|\sum_{j\ge0}\int_{2^{j+1}B\setminus2^jB}
       \left|k_2(x,y)-k_2(x,c_J) \right|\,d\mu_2(x)\,d\mu_2(y)\\
 \lesssim& \|U_2\|_{\mathrm{CZ}_2}
 \bigg[\mu_2(J)^{1/2}\|h\|_2+
 \|h\|_1\sum_{j\ge0}2^{-j\alpha_2}
       \frac{\mu_2(2^{j+1}B)}{\mu_2(2^jB)}\bigg]\\
 \lesssim& \|U_2\|_{\mathrm{CZ}_2}\mu_2(J)^{1/2}\|h\|_2,
\end{align*}
where we chose $C$ so that $2A_2d_2(y,c_J)\le d_2(x,c_J)$ for $y\in J$ and $x\notin B$.
The third inequality uses $V_2(x,c_J)\simeq\mu_2(2^jB)$ on $2^{j+1}B\setminus2^jB$, the last one
doubling and $\|h\|_1\le\mu_2(J)^{1/2}\|h\|_2$.

For almost every $x_1\notin I^*$, we see from \eqref{czo:partial} and the cancellation in $I$ that, in
$L^2(X_2)$,
\begin{align*}
 Ta_R(x_1,\cdot)
 =& \int_I K_1(x_1,y_1)a_R(y_1,\cdot)\,d\mu_1(y_1)\\
 =& \int_I [K_1(x_1,y_1)-K_1(x_1,c_I)]a_R(y_1,\cdot)\,d\mu_1(y_1).
\end{align*}
Indeed, if $v\in L^2(X_1)$ has bounded support outside $I^*$ and $q\in L^2(X_2)$ has bounded support,
then \eqref{czo:partial} for the finite Haar sum $a_R$ becomes
$$
 \langle Ta_R,v\otimes q\rangle
 =\int_{(I^*)^c}\overline{v(x_1)}
    \int_I\langle K_1(x_1,y_1)a_R(y_1,\cdot),q\rangle\,d\mu_1(y_1)\,d\mu_1(x_1).
$$
Taking $q$ in a countable dense family, we obtain the first equality off a single null set.
By the size estimate and \eqref{czo:kernel}, $K_1(x_1,\cdot)$ is bounded and continuous on $I$
in the $\mathrm{CZ}_2$ norm. Together with the fact that $y_1\mapsto a_R(y_1,\cdot)$ is a simple
$L^2(X_2)$-valued function, this implies that both integrals representing $Ta_R(x_1,\cdot)$ are
Bochner integrals in $L^2(X_2)$.
For $B_s=B_2(c_J,s)$ we have
$$
 \|h\|_{L^1(B_s)}\le\mu_2(B_s)^{1/2}\|h\|_{L^2(X_2)}.
$$
Thus we may take the $L^1(B_s)$ norm in the formula for $Ta_R(x_1,\cdot)$.
With $r=d_1(x_1,c_I)$, we have by Minkowski's inequality and monotone convergence
\begin{align*}
 \|Ta_R(x_1,\cdot)\|_{L^1(X_2)}
 &=\lim_{s\to\infty}\|Ta_R(x_1,\cdot)\|_{L^1(B_s)}\\
 &\le\lim_{s\to\infty}\int_I\|[K_1(x_1,y_1)-K_1(x_1,c_I)]a_R(y_1,\cdot)\|_{L^1(B_s)}\,d\mu_1(y_1)\\
 &=\int_I\|[K_1(x_1,y_1)-K_1(x_1,c_I)]a_R(y_1,\cdot)\|_{L^1(X_2)}\,d\mu_1(y_1)\\
 &\lesssim\mu_2(J)^{1/2}\int_I
 \|K_1(x_1,y_1)-K_1(x_1,c_I)\|_{\mathrm{CZ}_2}\,
 \|a_R(y_1,\cdot)\|_2\,d\mu_1(y_1)\\
 &\lesssim_T\frac{(\ell(I)/r)^{\alpha_1}}{\mu_1(B_1(c_I,r))}
 \mu_2(J)^{1/2}\int_I\|a_R(y_1,\cdot)\|_2\,d\mu_1(y_1)\\
 &\le\frac{(\ell(I)/r)^{\alpha_1}}{\mu_1(B_1(c_I,r))}
                    \mu(R)^{1/2}\|a_R\|_2 ,
\end{align*}
where we used \eqref{czo:one-cube} (as $\int_J a_R(y_1,y_2)\,d\mu_2(y_2)=0$) and \eqref{czo:kernel}
(as $2A_1d_1(c_I,y_1)\le r$ for $y_1\in I$).
Integrating in $x_1$ and using doubling, we have
\begin{align*}
 \int_{(I^*)^c\times X_2}|Ta_R|\,d\mu
 &\lesssim_T\mu(R)^{1/2}\|a_R\|_2
 \sum_{j\ge0}\int_{2^{j+1}I^*\setminus2^jI^*}
 \left(\frac{\ell(I)}{r}\right)^{\alpha_1}\frac{d\mu_1(x_1)}{\mu_1(B_1(c_I,r))}\\
 &\lesssim_T\mu(R)^{1/2}\|a_R\|_2
 \sum_{j\ge0}\left(\frac{\ell(I)}{2^jL_k\ell(I')}\right)^{\alpha_1}
 \frac{\mu_1(2^{j+1}I^*)}{\mu_1(2^jI^*)}\\
 &\lesssim_T\mu(R)^{1/2}\|a_R\|_2 L_k^{-\alpha_1}\rho_1(R)^{\alpha_1}.
\end{align*}
Interchanging $X_1$ and $X_2$, we obtain the other term in \eqref{czo:outside}.

Combining \eqref{czo:outside}, the Cauchy--Schwarz inequality and \eqref{czo:packing}, we obtain
\begin{align*}
 \sum_R\int_{(R^*)^c}|Ta_R|\,d\mu
 &\lesssim_T\sum_{i=1}^2 L_k^{-\alpha_i}
 \sum_R\|a_R\|_2\mu(R)^{1/2}\rho_i(R)^{\alpha_i}\\
 &\le\sum_{i=1}^2 L_k^{-\alpha_i}
 \bigg(\sum_R\|a_R\|_2^2\bigg)^{1/2}
 \bigg(\sum_R\mu(R)\rho_i(R)^{2\alpha_i}\bigg)^{1/2}\\
 &\lesssim_T 2^k\mu(\Omega_k)\sum_{i=1}^2 L_k^{-\alpha_i}
 \lesssim_T D_\Phi\sum_{i=1}^2 2^{-k\alpha_i/(4\omega)} .
\end{align*}
Let $\mathcal E=\bigcup_{k\ge0}\bigcup_R R^*$. Then, by \eqref{czo:exceptional} and the estimate for
$Tg$, we have
\begin{align*}
 \mu\{|Tf_{\mathcal F}|>1\}
 &\le\mu\{|Tg|>1/2\}+\mu(\mathcal E)
       +2\int_{\mathcal E^c}\Big|\sum_{k\ge0}\sum_R Ta_{k,R}\Big|\,d\mu\\
 &\le\mu\{|Tg|>1/2\}+\sum_{k\ge0}\mu\Big(\bigcup_R R^*\Big)
      +2\sum_{k\ge0}\sum_R\int_{(R^*)^c}|Ta_{k,R}|\,d\mu\\
 &\lesssim_T D_\Phi\bigg[1+\sum_{k\ge0}
 \Big(2^{-k/2}+\sum_{i=1}^2 2^{-k\alpha_i/(4\omega)}\Big)\bigg]\lesssim_T D_\Phi .
\end{align*}
As $\mathcal F$ exhausts the dyadic rectangles, $Tf_{\mathcal F}\to Tf$ in $L^2$. Along a
subsequence converging almost everywhere, by Fatou's lemma,
$$
 \mu\{|Tf|>1\}\le\liminf_j\mu\{|Tf_{\mathcal F_j}|>1\}\lesssim_T D_\Phi .
$$

Now let $\mu_i(X_i)<\infty$ for one or both $i$. The cancellative Haar functions on $X_i$ are then
orthogonal to the constants in $L^2(X_i)$. We therefore embed $X_i$ into a space of infinite
measure. Recall from Subsection~\ref{pre:systems} that $X_i$ is bounded. Let
$\Gamma_i=\bigoplus_{j\ge1}\mathbb Z/2\mathbb Z$ and $D_0>\operatorname{diam} X_i$. We consider
$\widetilde X_i=X_i\times\Gamma_i$ with the product measure $\widetilde\mu_i=\mu_i\otimes\#$.
Each slice $X_i\times\{g\}$ carries $d_i$; for $g\ne h$ let
$$
 \widetilde d_i((x,g),(y,h))=D_0\,2^{\max\{j:g_j\ne h_j\}}\quad(g\ne h).
$$
Note that the distance between slices defines an ultrametric whose nonzero values exceed
$\operatorname{diam} X_i$. Hence $\widetilde d_i$ has the same quasi-triangle constant $A_i$ and
$\widetilde d_i^{\beta_i}$ is still a metric. Moreover, $\widetilde\mu_i(\widetilde X_i)=\infty$ and the measure of a ball
$\widetilde B_i((x,g),r)$ is
$$
 \widetilde\mu_i\big(\widetilde B_i((x,g),r)\big)=
 \begin{cases}
 \mu_i(B_i(x,r)),&0<r\le D_0,\\[3pt]
 2^l\mu_i(X_i),&2^lD_0<r\le2^{l+1}D_0,\quad l\ge0,
 \end{cases}
$$
so the doubling constant of $\widetilde\mu_i$ is at most $\max\{C_{\mu_i},2\}$. Indeed, for
$D_0/2<r\le D_0$, the ball $\widetilde B_i((x,g),2r)$ equals the whole slice $X_i\times\{g\}$, where
$B_i(x,2r)=X_i$.

If $\mu_j(X_j)=\infty$, we simply take $\Gamma_j=\{0\}$ and identify
$(\widetilde X_j,\widetilde d_j,\widetilde\mu_j)$ with $(X_j,d_j,\mu_j)$.
On $\widetilde X=\widetilde X_1\times\widetilde X_2$ with $\widetilde\mu=\widetilde\mu_1\otimes\widetilde\mu_2$,
let $\widetilde T$ act as $T$ on each product slice. Since bounded supports meet only finitely many slices, \eqref{czo:partial} implies
$$
 \|\widetilde T\|_{2\to2}=\|T\|_{2\to2},\quad
 \widetilde K_i((x,g),(y,h))=
 \begin{cases}
 \displaystyle\bigoplus_{\gamma\in\Gamma_j}K_i(x,y),&g=h,\quad x\ne y,\\
 0,&g\ne h.
 \end{cases}
$$
Moving either point by at most $\widetilde d_i((x,g),(y,h))/(2A_i)$ keeps the points in
the same slice if $g=h$ and preserves $\max\{j:g_j\ne h_j\}$ otherwise (the same holds in
$\widetilde X_j$). Therefore direct sums preserve the $\mathrm{CZ}_j$ norm, also for differences,
and \eqref{czo:kernel} holds with the same constant. Now let $\widetilde f$ equal $f$ on the slice
$(g_1,g_2)=(0,0)$ and zero elsewhere. Then
$$
 \mu\{|Tf|>1\}=\widetilde\mu\{|\widetilde T\widetilde f|>1\}
 \lesssim_T\int_{\widetilde X}\Phi(|\widetilde f|)\,d\widetilde\mu=D_\Phi .
$$

Finally, for any $f\in L\log^+L(X)$, choose measurable sets $F_m\uparrow X$ with $\mu(F_m)<\infty$ and
define $f_m=f\mathbf1_{F_m\cap\{|f|\le m\}}$. Using $\Phi(v/\lambda)\le C_\lambda\Phi(v)$ with
$C_\lambda=\lambda^{-1}(1+\log^+(1/\lambda))$, we obtain for $l\ge m$ and $\lambda>0$
\begin{align*}
 \mu\{|Tf_l-Tf_m|>\lambda\}
 &\lesssim_T\int_X\Phi(|f_l-f_m|/\lambda)\,d\mu\\
 &\le\int_X\Phi(|f-f_m|/\lambda)\,d\mu
 \le C_\lambda\int_{F_m^c\cup\{|f|>m\}}\Phi(|f|)\,d\mu\to0.
\end{align*}
Thus $Tf_m$ converges in measure to a limit $Tf$, which by the same estimate does not depend on $F_m$.
Along an almost everywhere convergent subsequence, by Fatou's lemma,
$$
 \mu\{|Tf|>\lambda\}\le\liminf_j\mu\{|Tf_{m_j}|>\lambda\}
 \lesssim_T\liminf_j\int_X\Phi(|f_{m_j}|/\lambda)\,d\mu
 =\int_X\Phi(|f|/\lambda)\,d\mu ,
$$
which proves Theorem~\ref{thm:intro-T}.
\end{proof}

\section{Proof of Theorem~\ref{thm:spline-calderon} and its consequences}\label{sec:product-rearrangement}

Write $d_f(\lambda)=\mu\{|f|>\lambda\}$, $f^*(t)=\inf\{\lambda\ge0:d_f(\lambda)\le t\}$ and
$$
 \mathcal C^\alpha u(t)=\frac{1}{t\Gamma(\alpha)}
       \int_0^t\big(\log(t/s)\big)^{\alpha-1}u(s)\,ds,\quad \alpha>0,\quad u\ge0 .
$$
For $(\mathcal C^*)^\alpha$ see the definition before Theorem~\ref{thm:spline-calderon}.
For positive integers $\alpha$ these are the iterates of $\mathcal C$ and $\mathcal C^*$ by Tonelli's theorem.
We take $1\le n<\infty$ for $N$ and $S$, and $n=2$ for $T$.

\subsection{A weighted estimate for the area functions}

In one factor, $M$ denotes the uncentered maximal operator over balls
and $M^d w=\sup_k\mathbb E_k|w|$.

\begin{lemma}\label{lem:weighted-area}
Let $f\in L^2(X)$ and $w\ge0$. Then the geometric-height spline area function $S_a$ ($a>0$) obeys
$$
 \int_X (S_a f)^2w\,d\mu_X\le C_a\int_X |f|^2 Mw\,d\mu_X .
$$
Likewise, for the dyadic square functions we have
$$
 \int_X (S^d_{\mathrm{H}}f)^2w\,d\mu_X\le \int_X |f|^2M^d w\,d\mu_X
$$
and
$$
 \int_X (S^df)^2w\,d\mu_X\le \tau^{-1}\int_X |f|^2 M^d w\,d\mu_X ,
$$
where $\tau$ denotes the child-to-parent measure infimum in \eqref{pre:child}.
\end{lemma}

\begin{proof}
By monotone convergence, we may assume that $w$ is bounded and supported on a set of finite measure.
Fix $K<L$ and write $\mathfrak d_k=E_k-E_{k-1}$ on the label space of Subsection~\ref{pre:spline-labels}.
Observe that both $s^k_{a_k}$ and $s^{k-1}_{a_{k-1}}$ are positive at $y$ for $K<k\le L$ and
$\pi_y(\omega)>0$.
We choose $B=B(y,C_a r_{k-1})$ containing their supports and $B(y,ar_k)$, so that by doubling
\begin{align*}
 W_k(y):=&\int_{B(y,ar_k)}\frac{w(x)}{\mu_X(B(x,ar_k))}\,d\mu_X(x)\\
 \le&\frac{C}{\mu_X(B(y,ar_k))}\int_{B(y,ar_k)}w\,d\mu_X
 \le\frac{1}{c\mu_X(B)}\int_B w\,d\mu_X
 \le c^{-1}\inf_{x\in B}Mw(x).
\end{align*}
Thus for $W_k(y)>s$ we have $B\subseteq U_s:=\{Mw>cs\}$ and
$\mathfrak d_k f(y,\omega)=\mathfrak d_k(f\mathbf1_{U_s})(y,\omega)$.
Using $D_kf(y)=\mathbb E_y(\mathfrak d_k f)$, Fubini's theorem, Jensen's inequality and orthogonality,
we have
\begin{align*}
 &\int_X\sum_{k=K+1}^L\frac{w(x)}{\mu_X(B(x,ar_k))}
      \int_{B(x,ar_k)}|D_k f(y)|^2\,d\mu_X(y)\,d\mu_X(x)\\
 =& \sum_{k=K+1}^L\int_X |D_kf(y)|^2 W_k(y)\,d\mu_X(y)
 = \int_0^\infty\sum_{k=K+1}^L\int_{\{W_k>s\}}
       |\mathbb E_y(\mathfrak d_k f)|^2\,d\mu_X(y)\,ds\\
 \le& \int_0^\infty\sum_{k=K+1}^L
       \int_{\{(y,\omega):W_k(y)>s\}}
       |\mathfrak d_k(f\mathbf1_{U_s})|^2\,d\nu_X\,ds
 \le \int_0^\infty\sum_{k=K+1}^L\|\mathfrak d_k(f\mathbf1_{U_s})\|_{L^2(\nu_X)}^2\,ds\\
 =& \int_0^\infty\|(E_L-E_K)(f\mathbf1_{U_s})\|_{L^2(\nu_X)}^2\,ds
 \le \int_0^\infty\int_{U_s}|f(y)|^2\,d\mu_X(y)\,ds
 =c^{-1}\int_X |f|^2 Mw\,d\mu_X .
\end{align*}
Letting $K\to-\infty$ and $L\to\infty$ proves the estimate for $S_a$.

For $d_k=\mathbb E_k-\mathbb E_{k-1}$, let $V_s=\{M^dw>s\}$.
Note that $Q^{k-1}(x)\subseteq V_s$ whenever $\mathbb E_{k-1}w(x)>s$, which implies
\begin{align*}
 \int_X (S^d_{\mathrm{H}}f)^2w\,d\mu_X
 =& \sum_k\int_X |d_kf|^2\mathbb E_{k-1}w\,d\mu_X
 = \int_0^\infty\sum_k\int_{\{\mathbb E_{k-1}w>s\}}
              |d_k(f\mathbf1_{V_s})|^2\,d\mu_X\,ds\\
 \le& \int_0^\infty\sum_k\|d_k(f\mathbf1_{V_s})\|_2^2\,ds
 \le\int_0^\infty\int_{V_s}|f|^2\,d\mu_X\,ds
 =\int_X |f|^2M^dw\,d\mu_X .
\end{align*}
For $S^d$, by \eqref{restm:child},
\begin{align*}
 \int_X (S^df)^2w\,d\mu_X
 =& \sum_k\int_X |d_kf|^2\mathbb E_k w\,d\mu_X
 \le \tau^{-1}\sum_k\int_X |d_kf|^2\mathbb E_{k-1} w\,d\mu_X\\
 =& \tau^{-1}\int_X(S^d_{\mathrm{H}}f)^2w\,d\mu_X
 \le\tau^{-1}\int_X |f|^2M^dw\,d\mu_X ,
\end{align*}
which proves the weighted inequality for $S^d$.
\end{proof}

To iterate this weighted bound across $n$ coordinates, let $M_i$ be the uncentered maximal operator over
balls in $X_i$ and introduce the linearization
$$
 \mathcal L_i v(x_i;k,y_i)=
 \frac{\mathbf1_{B_i(x_i,ar^i_k)}(y_i)}
      {\mu_i(B_i(x_i,ar^i_k))^{1/2}}D^i_k v(y_i).
$$
For $S^d$ and $S^d_{\mathrm{H}}$ we take $M_i$ dyadic and let $\mathcal L_i v$ be
$$
 \big\{d_k^iv(x_i)\big\}_k,\quad
 \left\{\langle v,h_Q^u\rangle
           \frac{\mathbf1_Q(x_i)}{\sqrt{\mu_i(Q)}}\right\}_{Q,u},
 \quad 1\le u<\#\operatorname{ch}(Q),
$$
respectively. Write $\xi_i=(k,y_i)$ and let $d\rho_i$ be the product of counting measure in $k$
and $d\mu_i(y_i)$ (in the dyadic cases, counting measure on $k$ or on $(Q,u)$). If $f\in L^2(X)$, then,
by Lemma~\ref{lem:weighted-area} with $w=1$, each $\mathcal L_j\cdots\mathcal L_nf$ is in $L^2$ in all
variables. By \eqref{eq:shared-haar-square} and Lemma~\ref{lem:weighted-area}, used in
$x_1,\ldots,x_n$ in turn,
\begin{align*}
 \int_X (Sf)^2 w\,d\mu
 =& \int\int_X |\mathcal L_1\cdots\mathcal L_nf(x;\xi_1,\ldots,\xi_n)|^2
     w(x)\,d\mu(x)\prod_{i=1}^n d\rho_i(\xi_i)\\
 \le& C\int\int_X |\mathcal L_2\cdots\mathcal L_nf(x;\xi_2,\ldots,\xi_n)|^2
       M_1w(x)\,d\mu(x)\prod_{i=2}^n d\rho_i(\xi_i)\\
 \le& C_n\int_X |f|^2 M_n\cdots M_1w\,d\mu ,
\end{align*}
where $C_n=1$ for $S^d_{\mathrm{H}}$ and $C_n=\prod_i\tau_i^{-1}=\tau^{-1}$ for $S^d$.
For $S_a^{\mathrm{cont}}f$ use $S_a^{\mathrm{cont}}f\lesssim S_{c_0a}f$ by \eqref{eq:spline-continuous-height}.

Let $p>2$ and $q=p/(p-2)$. Then for $f\in L^2\cap L^p$ we have
\begin{align*}
 \|Sf\|_p^2
 =& \sup_{\substack{w\ge0\\\|w\|_q\le1}}\int_X (Sf)^2w\,d\mu
 \le C_n\sup_{\substack{w\ge0\\\|w\|_q\le1}}\int_X |f|^2 M_n\cdots M_1w\,d\mu\\
 \le& C_n\||f|^2\|_{p/2}\sup_{\|w\|_q\le1}\|M_n\cdots M_1w\|_q\\
 \le& C_n(q')^n\|f\|_p^2\le C_np^n\|f\|_p^2 ,
\end{align*}
where $q'=p/2$ and $\|M_i w\|_q\lesssim q'\|w\|_q$ by Subsection~\ref{pre:systems}
and Fubini's theorem. For $p=2$ take $w=1$ in the weighted estimate.

\subsection{Proof of the rearrangement estimates}
\begin{proof}[Proof of the inequalities in Theorem~\ref{thm:spline-calderon}]
Let $M_i$ denote the uncentered maximal operator over balls in $X_i$.
Suppose $\mathcal C(v^*)(t)<\infty$ and let $c=v^*(t)$. By the weak type $(1,1)$ estimate
for $M_i$ with constant $C\ge1$,
\begin{align*}
 (M_i v)^*(t)
 \le& c+\big(M_i((|v|-c)_+)\big)^*(t)\\
 \le& c+\frac{C}{t}\int_X (|v|-c)_+\,d\mu
 =c+\frac{C}{t}\int_0^t(v^*(s)-c)\,ds\\
 =& C\mathcal C(v^*)(t)-(C-1)c\le C\mathcal C(v^*)(t).
\end{align*}
Suppose $\mathcal C^n(f^*)(t)<\infty$ for all $t>0$. For $0<\mu(F)<\infty$,
$$
 \int_F |f|\,d\mu\le\int_0^{\mu(F)}f^*(s)\,ds
 =\mu(F)\mathcal C(f^*)(\mu(F))\le\mu(F)\mathcal C^n(f^*)(\mu(F))<\infty .
$$
As in the proof of \eqref{eq:modular-trunc}, $Nf\le C_n M_1\cdots M_nf$ for each $N$ in
\eqref{eq:calderon-spline-max}. Hence
\begin{align}\label{eq:cald-N}
 (Nf)^*(t)\le& C_n(M_1\cdots M_nf)^*(t)\notag\\
 \le& C_n\,\mathcal C\big((M_2\cdots M_nf)^*\big)(t)
             \le C_n\,\mathcal C^n(f^*)(t).
\end{align}
For $N^d$ take the dyadic maximal operators, each with weak type $(1,1)$ constant $1$.

For the square functions we decompose $f$ into layers and work with the linear operator
$$
 Z=\mathcal L_1\cdots\mathcal L_n,\quad Sf(x)=|Zf(x)|=\|Zf(x;\cdot)\|_{L^2(\prod_i d\rho_i)} .
$$
At continuous heights $r^i_k$, $D^i_k$ and counting measure in $k$ are replaced by $t_i$, $Q^i_{t_i}$
and $dt_i/t_i$ (for \eqref{eq:calderon-product-czo} let $Z=T$). Suppose first that $f$ is bounded and
vanishes outside a set of finite measure. Our claim is the large-$p$ bound
\begin{equation}\label{eq:cald-Z-largep}
 \|Zf\|_p\le A_Z p^\beta\|f\|_p,\quad 2\le p<\infty,
\end{equation}
where $\beta=n/2$ for $S$ and $\beta=2$ for $T$. The case of $S$ was proved above.
For $T$, by \eqref{czo:partial} and $V_j(u,v)\simeq V_j(v,u)$,
$$
 K_i^{T^*}(x,y)=K_i^T(y,x)^*,\quad
 \|U^*\|_{\mathrm{CZ}_j}\simeq\|U\|_{\mathrm{CZ}_j}.
$$
Thus the two differences in \eqref{czo:kernel} interchange and Theorem~\ref{thm:intro-T} applies
to $T^*$. For bounded $h$ supported on a set of finite measure and $v>0$, by this theorem and
the $L^2$ bound,
\begin{align*}
 d_{T^*h}(2v)
 \le& d_{T^*(h\mathbf1_{\{|h|>v\}})}(v)+d_{T^*(h\mathbf1_{\{|h|\le v\}})}(v)\\
 \le& C_T\int_{\{|h|>v\}}\Phi(|h|/v)\,d\mu
          +C_Tv^{-2}\int_{\{|h|\le v\}}|h|^2\,d\mu .
\end{align*}
For $1<q\le3/2$ we integrate in $v$; by Tonelli's theorem,
\begin{align*}
 2^{-q}\|T^*h\|_q^q
 &=q\int_0^\infty v^{q-1}d_{T^*h}(2v)\,dv\\
 &\le C_Tq\int_{\{|h|>0\}}\bigg[|h|\int_0^{|h|}v^{q-2}
 \bigg(1+\log\frac{|h|}v\bigg)\,dv
 +|h|^2\int_{|h|}^\infty v^{q-3}\,dv\bigg]\,d\mu\\
 &=C_Tq\|h\|_q^q\, \bigg[\int_0^1s^{q-2}\bigg(1+\log\frac1s\bigg)\,ds
 +\int_1^\infty s^{q-3}\,ds\bigg]\\
 &=C_Tq\bigg(\frac1{q-1}+\frac1{(q-1)^2}+\frac1{2-q}\bigg)\|h\|_q^q
 \lesssim_T \frac{\|h\|_q^q}{(q-1)^2}.
\end{align*}
Thus $\|T^*\|_{q\to q}\lesssim_T(q-1)^{-2/q}\le(q-1)^{-2}$ for $1<q\le3/2$.
By interpolation between $3/2$ and $2$, with $q=p/(p-1)$,
$$
 \|T\|_{p\to p}=\|T^*\|_{q\to q}\le C_T(q-1)^{-2}
 =C_T(p-1)^2\le C_T p^2,\quad 2\le p<\infty.
$$

As in \cite{Flag,Twisted}, fix $t>0$, let $u=f^*$ and $c=u(t)$, and write $f=h+g$, where
$$
 h=\operatorname{sgn}(f)(|f|-c)_+,\quad
 g=\operatorname{sgn}(f)\min(|f|,c).
$$
Let $\Theta=\mathcal C^n u(t)$, where we may assume $\Theta>0$. By \eqref{eq:cald-N}, for $s>0$,
\begin{align*}
 (Nh)^*(s)
 &\lesssim_n \mathcal C^n(h^*)(s)
 =\frac{1}{s(n-1)!}\int_0^{\min(s,t)}(u(r)-c)\bigg(\log\frac sr\bigg)^{n-1}\,dr\\
 &\le \frac{1}{s(n-1)!}\int_0^t u(r)\bigg(\log\frac tr+\log^+\frac st\bigg)^{n-1}\,dr\\
 &=\frac ts\sum_{j=1}^n\frac{(\log^+(s/t))^{n-j}}{(n-j)!}\mathcal C^ju(t)
 \lesssim_n\frac ts\big(1+\log^+(s/t)\big)^{n-1}\Theta,
\end{align*}
where $h^*=(u-c)_+$ and $\mathcal C^ju\le\mathcal C^nu$ for $1\le j\le n$ since $u$ is decreasing.

By Theorems~\ref{thm:intro} and~\ref{thm:shared-dyadic-fs}, $J_\lambda(Sh)\le C_{\mathrm{FS}}J_\lambda(Nh)$
with $N=N_b^{\mathrm{cont}}$ for the splines and $N=N^d$ in the dyadic case.
At geometric heights we also use \eqref{eq:spline-continuous-height} and
$J_\lambda(CF)\le\max\{1,C^2\}J_\lambda(F)$.
We may take $C_{\mathrm{FS}}\ge1$. For $\varepsilon=(4C_{\mathrm{FS}})^{-1}$ and
$\kappa=C'_n C_{\mathrm{FS}}$ with $C'_n$ sufficiently large, we have
\begin{align*}
 d_{Sh}(\kappa\Theta)
 \le& \frac{J_{\kappa\Theta}(Sh)}{(\kappa\Theta)^2}
 \le \frac{C_{\mathrm{FS}}}{(\kappa\Theta)^2}J_{\kappa\Theta}(Nh)\\
 =& C_{\mathrm{FS}}\int_0^\infty\min\bigg\{\bigg(\frac{(Nh)^*(s)}{\kappa\Theta}\bigg)^2,1\bigg\}\,ds\\
 \le& C_{\mathrm{FS}}\, \varepsilon t+\frac{C_n C_{\mathrm{FS}}}{\kappa^2}
     \int_{\varepsilon t}^\infty \bigg(\frac ts\bigg)^2\bigg(1+\log^+\frac st\bigg)^{2n-2}\,ds\\
 =& \frac t4+\frac{C_n C_{\mathrm{FS}}t}{\kappa^2}
     \int_\varepsilon^\infty (1+\log^+v)^{2n-2}\,\frac{dv}{v^2}\\
 \le&\frac t4+\frac{C_n C_{\mathrm{FS}}t}{\varepsilon\kappa^2}
 =\frac t4+\frac{4C_n C_{\mathrm{FS}}^2t}{\kappa^2}\le\frac t2 ,
\end{align*}
where $\int_\varepsilon^\infty(1+\log^+v)^{2n-2}\,dv/v^2\lesssim_n\varepsilon^{-1}$.
For $N=N^d$ the constant in \eqref{eq:cald-N} is independent of the grid, so we may take
$\kappa=C_n\tau^{-1}$, and $\kappa=C\tau^{-1/2}$ for $S^d$ when $n=1$.

For $T$ we have $n=2$. It follows from Theorem~\ref{thm:intro-T} that
\begin{align*}
 d_{Th}(\kappa\Theta)
 &\lesssim_T\int_X\Phi\bigg(\frac{|h|}{\kappa\Theta}\bigg)\,d\mu
 =\int_0^t\Phi\bigg(\frac{u(s)-c}{\kappa\Theta}\bigg)\,ds\\
 &\le\frac1{\kappa\Theta}\int_0^t u(s)\bigg(1+\log\frac ts\bigg)\,ds
 =\frac{t}{\kappa\Theta}\big(\mathcal Cu(t)+\mathcal C^2u(t)\big)\le\frac{2t}\kappa ,
\end{align*}
where $su(s)\le\int_0^t u(r)\,dr\le t\Theta$ for $0<s<t$.
Thus in either case $d_{Zh}(\kappa\Theta)\le t/2$ for $\kappa$ sufficiently large, and
\begin{equation}\label{eq:cald-head}
 (Zh)^*(t/2)\le C\mathcal C^n u(t).
\end{equation}

If $c=0$, then $g=0$. For $c>0$ we use the following estimate with $V=Zg$,
$$
 V^*(t/2)\le\frac2t\sup_w\int_X w|V|\,d\mu,\quad
 0\le w\le1,\quad \int_X w\,d\mu\le t/2 .
$$
Indeed, even when $X$ has atoms, for $0<r<V^*(t/2)$ we may take $F\subseteq\{|V|>r\}$
with $t/2<\mu(F)<\infty$. The weight $w=t\mathbf1_F/(2\mu(F))$ then satisfies
$$
 r\le\frac1{\mu(F)}\int_F|V|\,d\mu=\frac2t\int_X w|V|\,d\mu .
$$

For $0<a<c$ let $v_a=\operatorname{sgn}(f)\mathbf1_{\{|f|>a\}}$ and $m_a=d_f(a)>t$.
Note that $a\mapsto v_a$ is bounded and right continuous in $L^2(X)$, since $\mu\{f\ne0\}<\infty$. Hence
$$
 g=\int_0^c v_a\,da,\quad Zg=Z\bigg(\int_0^c v_a\,da\bigg)=\int_0^c Zv_a\,da
 \quad\text{in }L^2 .
$$
For each $a$ we take $p=\max\{2,\log(2m_a/t)\}$. By \eqref{eq:cald-Z-largep}, for every $w$ as above,
\begin{align*}
 \frac2t\int_X w|Zv_a|\,d\mu
 \le& \frac2t\|w\|_{p'}\|Zv_a\|_p
 \le \frac2t\bigg(\int_X w\,d\mu\bigg)^{1-1/p} A_Z p^\beta\|v_a\|_p\\
 \le& \frac2t(t/2)^{1-1/p}A_Z p^\beta m_a^{1/p}
 = A_Z p^\beta\exp\bigg(\frac{\log(2m_a/t)}p\bigg)\\
 \le& e A_Z\max\{2,\log(2m_a/t)\}^\beta .
\end{align*}
As $w\in L^2(X)$, Minkowski's inequality in $L^1(w\,d\mu)$ yields
\begin{align*}
 (Zg)^*(t/2)
 &\le\frac2t\sup_w\int_X w\bigg|\int_0^c Zv_a\,da\bigg|\,d\mu
 \le\frac2t\sup_w\int_0^c\int_X w|Zv_a|\,d\mu\,da\\
 &\le eA_Z\int_0^c\max\left\{2,\log(2m_a/t)\right\}^\beta\,da
 \lesssim_\beta A_Z\int_0^c\big(1+\log(m_a/t)\big)^\beta\,da\\
 &=A_Z\int_0^c\bigg[1+\beta\int_t^{m_a}
      (1+\log(s/t))^{\beta-1}\,\frac{ds}{s}\bigg]\,da\\
 &=A_Z\bigg[c+\beta\int_t^\infty (1+\log(s/t))^{\beta-1}
        \int_0^c\mathbf1_{\{s<m_a\}}\,da\,\frac{ds}s\bigg]\\
 &=A_Z\bigg[c+\beta\int_t^\infty(1+\log(s/t))^{\beta-1}u(s)\,\frac{ds}s\bigg]\\
 &\lesssim_\beta A_Z\bigg[c+\int_{et}^\infty (\log(s/t))^{\beta-1}u(s)\,\frac{ds}s\bigg]
 \lesssim_\beta A_Z\big[c+(\mathcal C^*)^\beta u(t)\big],
\end{align*}
where $\int_0^c\mathbf1_{\{s<m_a\}}\,da=\min\{c,u(s)\}=u(s)$ for $s>t$.
On $(t,et)$ we used $u(s)\le c$ and $(1+\log(s/t))^{\beta-1}\le 2^{\max\{\beta-1,0\}}$,
while $1+\log(s/t)\simeq\log(s/t)$ for $s\ge et$.
Together with \eqref{eq:cald-head} and $c\le\mathcal C^nu(t)$, this shows that
$$
 (Zf)^*(t)\le (Zh)^*(t/2)+(Zg)^*(t/2)
 \le C\big[\mathcal C^n+(\mathcal C^*)^\beta\big]u(t).
$$

Now let $\mathcal P_\beta=\mathcal C^n+(\mathcal C^*)^\beta$, with $\beta=n/2$ for $S$ and $n=\beta=2$
for $T$. Suppose that $\mathcal P_\beta(f^*)(t)<\infty$ for all $t>0$. We take
measurable sets $K_l\uparrow X$ with $\mu(K_l)<\infty$ and let $f_l=f\mathbf1_{K_l\cap\{|f|\le l\}}$. As in
\eqref{eq:cald-N}, $f$ is integrable on every set of finite measure. Note also that, for a fixed
center and scale, the averaging kernels are bounded and vanish outside a set of finite measure, which
implies $Sf\le\liminf_l Sf_l$ by dominated convergence in each average and Fatou's lemma in the square
function. Since
$f_l^*\le f^*$, we have for every $\lambda>C\mathcal P_{n/2}(f^*)(t)$
$$
 d_{Sf}(\lambda)\le\liminf_l d_{Sf_l}(\lambda)\le t .
$$

For $T$, $d_f(a)<\infty$ for every $a>0$, since otherwise $f^*\ge a$ and
$(\mathcal C^*)^2(f^*)(t)=\infty$. Thus
$$
 d_{f-f_l}(a)=\mu\big(\{|f|>a\}\cap(K_l^c\cup\{|f|>l\})\big)\to0 ,
$$
so $(f-f_l)^*(s)\to0$ for all $s>0$. Since $|f_m-f_l|\le|f-f_l|\le|f|$ for $m\ge l$,
by dominated convergence,
\begin{align*}
 \sup_{m\ge l}(Tf_m-Tf_l)^*(t)
 \le& C_T\sup_{m\ge l}\mathcal P_2((f_m-f_l)^*)(t)
 \le C_T\mathcal P_2((f-f_l)^*)(t)\\
 =& C_T\bigg[\frac1t\int_0^t\log\frac ts\,(f-f_l)^*(s)\,ds
    +\int_t^\infty\log\frac st\,(f-f_l)^*(s)\,\frac{ds}s\bigg]\to0
\end{align*}
as $l\to\infty$.

We define $Tf$ as the limit in measure of $Tf_l$. Let $\widetilde f_l$ be bounded functions,
each vanishing off a set of finite measure, with $\mathcal P_2((f-\widetilde f_l)^*)(t)\to0$
for every $t>0$. Then
\begin{align*}
 (Tf_l-T\widetilde f_l)^*(t)
 \le& C_T\mathcal P_2((f_l-\widetilde f_l)^*)(t)\\
 \le& C_T\mathcal P_2\big((f-f_l)^*(\cdot/2)+(f-\widetilde f_l)^*(\cdot/2)\big)(t)\\
 =& C_T\big[\mathcal P_2((f-f_l)^*)(t/2)+\mathcal P_2((f-\widetilde f_l)^*)(t/2)\big]\to0 ,
\end{align*}
where $\mathcal P_2(u(\cdot/2))(t)=\mathcal P_2u(t/2)$. Thus $T\widetilde f_l\to Tf$ in measure.
For $f,g$ in the domain and $\alpha\in\mathbb C$,
$$
 \mathcal P_2((\alpha f+g)^*)(t)
 \le |\alpha|\mathcal P_2(f^*)(t/2)+\mathcal P_2(g^*)(t/2)<\infty .
$$
The same inequality for $f-f_l$ and $g-g_l$ shows that
$\mathcal P_2((\alpha f+g-\alpha f_l-g_l)^*)(t)\to0$. Hence
$$
 T(\alpha f+g)=\lim_l T(\alpha f_l+g_l)=\alpha Tf+Tg\quad\text{in measure}.
$$
Note that on $L^2(X)$ the limits agree by $L^2$ convergence, and on $L\log^+L(X)$ by the same
truncations as in Theorem~\ref{thm:intro-T}. Finally, along a subsequence with $Tf_{l_j}\to Tf$ almost
everywhere, Fatou's lemma and $f_l^*\le f^*$ yield
$$
 d_{Tf}(\lambda)\le\liminf_j d_{Tf_{l_j}}(\lambda)\le t,
 \quad\lambda>C_T\mathcal P_2(f^*)(t),
$$
which proves \eqref{eq:calderon-product-czo}.
\end{proof}

\begin{corollary}\label{cor:bounded-rearr}
Assume $|f|\le B_f\mathbf1_E$ with $0<m_E=\mu(E)<\infty$, and let either $Z=S$ with $\beta=n/2$ or
$Z=T$ with $n=\beta=2$. Then
$$
 (Zf)^*(t)\le C_Z B_f
 \begin{cases}
 1+\big(\log(m_E/t)\big)^\beta,&0<t<m_E,\\[2pt]
 (m_E/t)(1+\log(t/m_E))^{n-1},&t\ge m_E .
 \end{cases}
$$
In particular, for $\lambda\ge 2C_Z B_f>0$,
$$
 d_{Zf}(\lambda)\le m_E\exp\left[-(\lambda/(2C_Z B_f))^{1/\beta}\right].
$$
\end{corollary}
\begin{proof}
Let $u=\mathbf1_{(0,m_E)}$. Then $\mathcal C^n u(t)=1$ for $0<t<m_E$.
For $t\ge m_E$, taking $s=m_Ee^{-r}$ and expanding the power, we obtain
\begin{align*}
 \mathcal C^n u(t)
 =& \frac1{t(n-1)!}\int_0^{m_E}\bigg(\log\frac ts\bigg)^{n-1}\,ds\\
 =& \frac{m_E}{t(n-1)!}\int_0^\infty\bigg(\log\frac{t}{m_E}+r\bigg)^{n-1}e^{-r}\,dr\\
 =& \frac{m_E}t\sum_{j=0}^{n-1}\frac{(\log(t/m_E))^j}{j!}
 \int_0^\infty \frac{r^{n-1-j}e^{-r}}{(n-1-j)!}\,dr
 =\frac{m_E}t\sum_{j=0}^{n-1}\frac{(\log(t/m_E))^j}{j!}.
\end{align*}
Also, for $t>0$,
$$
 (\mathcal C^*)^\beta u(t)
 =\frac1{\Gamma(\beta)}\int_0^{\log^+(m_E/t)}r^{\beta-1}\,dr
 =\frac{(\log^+(m_E/t))^\beta}{\Gamma(\beta+1)} .
$$
Since $f^*\le B_f u$, Theorem~\ref{thm:spline-calderon} implies the bound for $(Zf)^*(t)$.
For $\lambda\ge2C_Z B_f>0$ take $t=m_E\exp[-(\lambda/(2C_Z B_f))^{1/\beta}]\le m_E/e$. Then
$$
 (Zf)^*(t)\le C_Z B_f\big[1+(\log(m_E/t))^\beta\big]
 =C_Z B_f+\lambda/2\le\lambda ,
$$
so $d_{Zf}(\lambda)\le t$.
\end{proof}

\subsection{Sharpness of the powers}\label{sec:sharp-powers}

The powers of the logarithms in the two ranges of Corollary~\ref{cor:bounded-rearr} are sharp.
We begin with the dyadic intervals in $\mathbb R$, with $\mathbb E_k$ the average at length
$2^{-k}$ and $d_k=\mathbb E_k-\mathbb E_{k-1}$. Since $d_kh$ takes opposite values on the two children
of a parent interval, $\mathbb E_{k-1}|d_k h|^2=|d_k h|^2$. With
$s h=(\sum_k|d_k h|^2)^{1/2}$ and $m h=\sup_k|\mathbb E_kh|$ we have
$$
 S^d(h^{\otimes n})=S^d_{\mathrm{H}}(h^{\otimes n})=(s h)^{\otimes n},\quad
 N^d(h^{\otimes n})=(m h)^{\otimes n} .
$$
Take $h=\mathbf1_{[0,1)}$. On $I_j=[2^{j-1},2^j)$, $j\ge1$,
$$
 s h\ge|d_{1-j}h|=|\mathbb E_{1-j}h-\mathbb E_{-j}h|=|0-2^{-j}|=2^{-j},
 \quad m h\ge\mathbb E_{-j}h=2^{-j}.
$$
For $L\ge n$ let
$$
 F_L=\bigcup_{\substack{j_i\ge1\\j_1+\cdots+j_n=L}}I_{j_1}\times\cdots\times I_{j_n}.
$$
For $Z=S^d,S^d_{\mathrm H},N^d$ we have $Z(h^{\otimes n})\ge\prod_i2^{-j_i}=2^{-L}$ on $F_L$ and
$$
 t_L:=\frac12|F_L|
 =\frac12\sum_{\substack{j_i\ge1\\j_1+\cdots+j_n=L}}\prod_{i=1}^n2^{j_i-1}
 =\binom{L-1}{n-1}2^{L-n-1}.
$$
For large $t$ choose $L$ with $t_{L-1}<t\le t_L$. Then
$$
 (Z(h^{\otimes n}))^*(t)\ge (Z(h^{\otimes n}))^*(t_L)
 \ge 2^{-L}\simeq_n\frac{L^{n-1}}t\simeq_n\frac{(\log t)^{n-1}}{t},
$$
where $t\simeq_n L^{n-1}2^L$.

For the large values of the square functions consider
$$
 u=\sum_{j\ge0}(-1)^j\mathbf1_{[2^{-j-1},2^{-j})},\quad
 v=\frac34\big(u-\frac13\mathbf1_{[0,1)}\big).
$$
Since
$$
 2^j\int_0^{2^{-j}} u(x)\,dx
 =2^j\sum_{\ell\ge j}(-1)^\ell 2^{-\ell-1}=\frac{(-1)^j}{3},
$$
we have $\int v=0$, $|v|\le\mathbf1_{[0,1)}$ and on $[0,2^{-L})$,
$$
 d_kv=\frac34\bigg(\frac{(-1)^k}3-\frac{(-1)^{k-1}}3\bigg)
 =\frac{(-1)^k}2,\quad 1\le k\le L .
$$
For $0<t<2^{-n}$ choose $L$ so that $2^{-n(L+1)}\le t<2^{-nL}$. Then
\begin{align*}
 (S^d_{\mathrm{H}}(v^{\otimes n}))^*(t)
 &=(S^d(v^{\otimes n}))^*(t)
 \ge\inf_{x\in[0,2^{-L})^n}S^d(v^{\otimes n})(x)\\
 &\ge\bigg(\sum_{k_1,\ldots,k_n=1}^L\prod_{i=1}^n\bigg|\frac{(-1)^{k_i}}2\bigg|^2\bigg)^{1/2}
 =2^{-n}L^{n/2}\gtrsim_n (\log(1/t))^{n/2}.
\end{align*}

For the splines take $X_i=\mathbb F_2((z))$ with $B_j$ as in
Section~\ref{sec:kernel-limit}, $\mu_i(B_j)=2^{-j}$. For $0<\delta\le10^{-3}$ use the ultrametric
$$
 d(x,y)=\frac1{16}\delta^{\operatorname{ord}_z(x-y)},\quad x\ne y,
$$
where $\operatorname{ord}_z$ is the least exponent with nonzero coefficient.
Balls are cosets of the $B_j$, with doubling constant two.
Here $A_0=1$, so our choice of $\delta$ satisfies the condition in \cite[Section~2.2]{AH}.
Since $r_j/16<r_j/8<8r_j<r_{j-1}/16$ for $r_j=\delta^j$, by \cite[Theorem~3.1, (3.2)]{AH},
$$
 \mathbf1_{z_\alpha^j+B_j}
 =\mathbf1_{B(z_\alpha^j,r_j/8)}\le s_\alpha^j
 \le\mathbf1_{B(z_\alpha^j,8r_j)}=\mathbf1_{z_\alpha^j+B_j}.
$$
Each coset occurs once since $\sum_\alpha s_\alpha^j=1$. Thus
$$
 P_jh(x)=2^j\int_{x+B_j}h(y)\,d\mu_i(y),\quad
 D_jh(y)=D_jh(x)\quad(y\in x+B_j).
$$
For any $a>0$,
$$
 \frac{1}{\mu_i(B(x,ar_j))}
 \int_{B(x,ar_j)}|D_j h(y)|^2\,d\mu_i(y)
 \ge\frac{\mu_i(B(x,\min(a,1/8)r_j))}{\mu_i(B(x,ar_j))}
       |D_jh(x)|^2\gtrsim_a |D_jh(x)|^2 .
$$
For the maximal functions take $y=x$, so that
$\sup_j|P_jh(x)|=\mathcal Rh(x)\le N_bh(x)$. Take
$$
 h=\mathbf1_{B_0},\quad u=\sum_{j\ge0}(-1)^j\mathbf1_{B_j\setminus B_{j+1}},\quad
 v=\frac34\bigg(u-\frac13 h\bigg).
$$
Since each coset of $B_j$ has two children of equal measure, the dyadic calculation above yields
$$
 P_{-j}h(x)=|D_{1-j}h(x)|=2^{-j}\quad(x\in B_{-j}\setminus B_{1-j},\ j\ge1)
$$
and
$$
 D_kv(x)=\frac{(-1)^k}{2}\quad(x\in B_L,\ 1\le k\le L).
$$
The counts above apply since $\mu_i(B_{-j}\setminus B_{1-j})=|I_j|=2^{j-1}$ and
$\mu_i(B_L)=2^{-L}$. For continuous heights use \eqref{eq:spline-continuous-height}.
The cosets form a dyadic system with scale parameter $\delta$ and two children of equal measure,
so the dyadic examples also hold for arbitrarily small $\delta$.

We next compare \eqref{eq:calderon-product-czo} with the estimate of Sukochev, Tulenov and Zanin
\cite[Theorem~1]{STZ} for the multiple Hilbert transform. For a nonnegative decreasing function $u$,
by Tonelli's theorem,
\begin{align*}
 \mathcal C\mathcal C^*u(t)
 =& \frac1t\int_0^t\int_r^\infty u(s)\,\frac{ds}s\,dr
 =\frac1t\int_0^\infty\frac{\min\{s,t\}}s u(s)\,ds\\
 =& \frac1t\int_0^t u(s)\,ds+\int_t^\infty u(s)\,\frac{ds}s\\
 =& \int_0^\infty u(s)\int_{\max\{s,t\}}^\infty\frac{dr}{r^2}\,ds
 =\mathcal C^*\mathcal Cu(t).
\end{align*}
As $u$ is decreasing, we have $u\le\mathcal Cu\le\mathcal C^2u$ and
$$
 \mathcal C^*u(t)\le u(t)\int_t^{et}\frac{ds}s+\int_{et}^\infty\log\frac st\,u(s)\,\frac{ds}s
 \le u(t)+(\mathcal C^*)^2u(t).
$$
Hence
$$
 (\mathcal C+\mathcal C^*)^2u
 =\mathcal C^2u+2\mathcal Cu+2\mathcal C^*u+(\mathcal C^*)^2u
 \simeq\big[\mathcal C^2+(\mathcal C^*)^2\big]u .
$$
Take $T=H\otimes H$ on $\mathbb R^2$ and $h=\mathbf1_{[0,1)}$. Since
$$
 |Hh(x)|=\frac1\pi\left|\log\left|\frac{x}{x-1}\right|\right|
 \gtrsim
 \begin{cases} x^{-1},&x\ge2,\\[2pt]
                L,&0<x<2^{-L},\quad L\ge2 ,
 \end{cases}
$$
for $L\ge4$ and some fixed $c>0$ we have
$$
 d_{T(h\otimes h)}(c2^{-L})
 \ge\bigg|\bigcup_{j=2}^{L-2}I_j\times I_{L-j}\bigg|
 =\sum_{j=2}^{L-2}2^{j-1}2^{L-j-1}=(L-3)2^{L-2}
$$
and
$$
 d_{T(h\otimes h)}(cL^2)\ge |(0,2^{-L})^2|=4^{-L}.
$$
For large $t$ we take the least $L\ge4$ with $(L-3)2^{L-2}>t$.
When $t$ is small, we take the largest $L$ with $4^{-L}>t$. Then
$$
 (T(h\otimes h))^*(t)\gtrsim
 \begin{cases}
 2^{-L}\simeq(\log t)/t,&t\ \text{large},\\[2pt]
 L^2\simeq(\log(1/t))^2,&t\ \text{small}.
 \end{cases}
$$

In particular, we have $h\otimes h\in L\log^+L$ but
$\sup_{t>0}t(T(h\otimes h))^*(t)=\infty$, which means that the distribution estimate in
Theorem~\ref{thm:intro-T} cannot in general be replaced by a bound from $L\log^+L$ to $L^{1,\infty}$.

Let $\alpha,\beta>0$ and $g=\mathbf1_{(0,1)}$. Then, for $t\ge e$, we have $(\mathcal C^*)^\beta g(t)=0$ and
\begin{align*}
 \mathcal C^\alpha g(t)
 &=\frac{1}{t\Gamma(\alpha)}\int_0^1\bigg(\log\frac ts\bigg)^{\alpha-1}\,ds\\
 &=\frac{(\log t)^{\alpha-1}}{t\Gamma(\alpha)}
   \int_0^\infty\bigg(1+\frac{r}{\log t}\bigg)^{\alpha-1}e^{-r}\,dr
 \simeq_\alpha\frac{(\log t)^{\alpha-1}}t ,
\end{align*}
where we took $s=e^{-r}$, restricted the integral to $(0,1)$ for the lower bound
and used $(1+r/\log t)^{\alpha-1}\le(1+r)^{\max\{\alpha-1,0\}}$ for the upper bound.
For $0<t<1$,
$$
 \mathcal C^\alpha g(t)=1,\quad
 (\mathcal C^*)^\beta g(t)=\frac{(\log(1/t))^\beta}{\Gamma(\beta+1)} .
$$
Since $f^*\le g$ in all these examples, replacing $\mathcal C^n$ by $\mathcal C^\alpha$
in \eqref{eq:intro-rearr} requires
$$
 \frac{(\log t)^{n-1}}t\lesssim (Zf)^*(t)\lesssim\mathcal C^\alpha g(t)
 \simeq_\alpha\frac{(\log t)^{\alpha-1}}t\quad(t\to\infty),
$$
so $\alpha\ge n$ for $Z=N,S,T$ ($n=2$ for $T$). For $Z=S,T$ the corresponding examples at $0$ require
$$
 \big(\log(1/t)\big)^b\lesssim (Zf)^*(t)
 \lesssim 1+(\mathcal C^*)^\beta g(t)
 \lesssim_\beta 1+\big(\log(1/t)\big)^\beta\quad(t\to0^+),
$$
so $\beta\ge b$, where $b=n/2$ for $S$ and $b=2$ for $T$.

\subsection{Proof of Corollary~\ref{cor:intro-lp}}
\begin{proof}
Let $1<p<\infty$, $p'=p/(p-1)$ and $u=f^*$. For $\alpha>0$, taking $s=te^{-r}$ and applying
Minkowski's inequality, we have
\begin{align*}
\left \|\mathcal C^\alpha u \right\|_p
 =& \frac1{\Gamma(\alpha)}
 \bigg\|\int_0^\infty r^{\alpha-1}e^{-r}u(\cdot\,e^{-r})\,dr\bigg\|_p
 \le \frac1{\Gamma(\alpha)}\int_0^\infty r^{\alpha-1}e^{-r} \left\|u(\cdot\,e^{-r})\right \|_p\,dr\\
 =& \frac{\|u\|_p}{\Gamma(\alpha)}\int_0^\infty r^{\alpha-1} e^{-r/p'}\,dr
 =(p')^\alpha\|u\|_p .
\end{align*}
Similarly, with $s=te^r$,
$$
 \|(\mathcal C^*)^\alpha u\|_p
 \le \frac{\|u\|_p}{\Gamma(\alpha)}\int_0^\infty r^{\alpha-1}e^{-r/p}\,dr
 =p^\alpha\|u\|_p .
$$
Both functions are decreasing, hence finite for every $t>0$ if $f\in L^p(X)$.
By \eqref{eq:intro-rearr} and $\|u\|_p=\|f\|_p$,
$$
 \|Nf\|_p\le C_n\|\mathcal C^nu\|_p\le C_n(p')^n\|f\|_p
$$
and
$$
 \|Sf\|_p\le C_n\big[\|\mathcal C^nu\|_p+\|(\mathcal C^*)^{n/2}u\|_p\big]
 \le C_n\big[(p')^n+p^{n/2}\big]\|f\|_p .
$$
In the same way, \eqref{eq:calderon-product-czo} implies \eqref{eq:intro-lp-czo} for $n=2$, since
$(p')^2+p^2\le2\max\{p,p'\}^2$.

For $Z=N,S$ or $H\otimes H$ take $f$ as in Subsection~\ref{sec:sharp-powers} with
$f^*\le\mathbf1_{(0,1)}$ and $(Zf)^*(t)\gtrsim t^{-1}(\log t)^{n-1}$
for $t\ge e^R$, where $R\ge1$. When $1<p\le2$, taking $t=e^r$ and then $s=(p-1)r$, we have
\begin{align*}
 \|Z\|_{p\to p}^p
 \ge& \|Zf\|_p^p\ge\int_{e^R}^\infty\big((Zf)^*(t)\big)^p\,dt\\
 \gtrsim& \int_{e^R}^\infty t^{-p}(\log t)^{p(n-1)}\,dt
 =\int_R^\infty r^{p(n-1)} e^{-(p-1)r}\,dr\\
 \ge& \int_R^\infty r^{n-1} e^{-(p-1)r}\,dr
 =(p-1)^{-n}\int_{(p-1)R}^\infty s^{n-1}e^{-s}\,ds\\
 \ge& (p-1)^{-n}\int_R^\infty s^{n-1}e^{-s}\,ds .
\end{align*}
Hence $\|Z\|_{p\to p}\gtrsim(p-1)^{-n/p}\simeq_n(p-1)^{-n}$ as $p\to1^+$,
since $(p-1)^{n(p-1)/p}\to1$.
For $Z=S$ or $H\otimes H$, take the corresponding example with
$(Zf)^*(t)\gtrsim(\log(1/t))^\beta$ for $0<t<t_0<1$.
For $p\ge2$, since $\|f\|_p\le1$,
\begin{align*}
 \|Z\|_{p\to p}
 \ge& \|Zf\|_p
 \ge \bigg(\int_0^{t_0e^{-p}}\big((Zf)^*(t)\big)^p\,dt\bigg)^{1/p}\\
 \ge& (t_0e^{-p})^{1/p}(Zf)^*(t_0e^{-p})
 \gtrsim e^{-1}t_0^{1/p}\big(p+\log(1/t_0)\big)^\beta\gtrsim p^\beta ,
\end{align*}
where $t_0^{1/p}\ge t_0^{1/2}$ and $\beta=n/2$ for $S$, $\beta=2$ for $H\otimes H$.
Finally,
$$
 \|N\|_{p\to p}\ge\|N(h^{\otimes n})\|_p\ge\|h^{\otimes n}\|_p=1,
$$
since the averages at level zero fix $h$ in each variable.
\end{proof}

\appendix
\section{Merryfield inequalities on dyadic grids}\label{app:merry}

Rey \cite[Theorem~B]{Rey} proves the corresponding inequality for sums over finite rectangles of
indices under the commuting condition (F4), where he assumes that the product of the two martingales
belongs to $L^2$ at every pair of indices.
On product dyadic grids, Theorem~\ref{restm:n-merry} allows all integer levels and $f,g\in L^2$.
The difficulty here is that the convergence $f_{\boldsymbol b}g_{\boldsymbol b}\to fg$ in $L^1$ does not
imply convergence in $L^2$ in general. For this reason, we truncate the square of the second martingale
before summing by parts in Theorem~\ref{restm:one-merry}.

\subsection{One parameter}

As in Subsection~\ref{pre:finite}, we fix a dyadic system on $X$ and write $f_j=\mathbb E_j f$ and
$\mathcal M^d_j f=\sup_{r\le j}|f_r|$.
\begin{theorem}\label{restm:one-merry}
If $f\in L^2$ and either $g\in L^2$ or $g\in L^\infty$, then
\begin{equation}\label{restm:infinite-corners}
 \int\sum_j |d_jf|^2 |g_{j-1}|^2\,d\mu
 \le 12\int\bigg(|fg|^2+
       \sum_j\bigg(\sum_{e=0}^1 |f_{j-e}|^2\bigg)\, |d_jg|^2\bigg) \,d\mu .
\end{equation}
Here $|f_j|^2+|f_{j-1}|^2\le2(\mathcal M^d_j f)^2$.
\end{theorem}
\begin{proof}
For bounded $g$, integrating \eqref{restm:one-finite} and passing to the limit suffices, since
$$
 \|f_b g_b-fg\|_2
 \le \|g\|_\infty\|f_b-f\|_2+\|f(g_b-g)\|_2\to0
$$
by dyadic differentiation and dominated convergence.
For $f,g\in L^2$, the $L^1$ convergence of $f_bg_b$ to $fg$ does not suffice to pass
to the limit in $\int |f_bg_b|^2\,d\mu$. We repeat the proof of Lemma~\ref{restm:one-lemma}
with $|g_j|^2$ replaced by $\phi_K(g_j)$, where
$$
 \phi_K(z)=\frac{K^2|z|^2}{K^2+|z|^2},\quad K>0 .
$$
Writing $x=|z|^2/K^2$ and identifying $\mathbb C$ with $\mathbb R^2$, we have
$$
 |\nabla\phi_K(z)|=\frac{2|z|}{(1+x)^2}\le2\sqrt{\phi_K(z)},\quad
 \|D^2\phi_K(z)\|=\max\left\{\frac{2}{(1+x)^2},\frac{2|1-3x|}{(1+x)^3}\right\}\le2 .
$$
Let $u_j=|f_j|^2$ and $v_j=\phi_K(g_j)$. By Taylor's formula,
$$
 d_jv=\nabla\phi_K(g_{j-1})\cdot d_jg+R_j,\quad |R_j|\le |d_jg|^2.
$$
Since $\mathbb E_{j-1}d_jg=0$, we have
$$
 \mathbb E_{j-1}d_jv=\nabla\phi_K(g_{j-1})\cdot\mathbb E_{j-1}d_jg+\mathbb E_{j-1}R_j
 =\mathbb E_{j-1}R_j\ge-\mathbb E_{j-1}|d_jg|^2.
$$
As in the proof of Lemma~\ref{restm:one-lemma},
\begin{align*}
 |d_j u\,d_jv|
 \le&|d_j u|\,|\nabla\phi_K(g_{j-1})|\,|d_jg|+|d_j u|\,|R_j|\\
 \le&2(|f_j|+|f_{j-1}|)|d_j f|\sqrt{v_{j-1}}|d_jg|
            +(u_j+u_{j-1})|d_jg|^2\\
 \le& \frac12 |d_j f|^2 v_{j-1}
        +5(u_j+u_{j-1})|d_jg|^2.
\end{align*}
It then follows from \eqref{restm:variance} and \eqref{restm:sumbyparts} that
\begin{align*}
 I_K:=& \sum_{a<j\le b}\int |d_j f|^2 v_{j-1}\,d\mu
 =\sum_{a<j\le b}\int (d_j u)v_{j-1}\,d\mu\\
 =& \int(u_bv_b-u_av_a)\,d\mu
     -\sum_{a<j\le b}\int\big(u_{j-1}d_jv+d_j u\,d_jv\big)\,d\mu\\
 \le& \int u_bv_b\,d\mu+
  \sum_{a<j\le b}\int\big(u_{j-1}|d_jg|^2+|d_j u\,d_jv|\big)\,d\mu\\
 \le& \int u_bv_b\,d\mu+\frac12I_K
      +6\sum_{a<j\le b}\int(u_j+u_{j-1})|d_jg|^2\,d\mu .
\end{align*}
We may subtract $I_K/2$, since $I_K\le K^2\sum_{a<j\le b}\|d_jf\|_2^2\le K^2\|f\|_2^2$.
For fixed $K$,
\begin{align*}
 &\bigg|\int u_bv_b\,d\mu-\int |f|^2\phi_K(g)\,d\mu\bigg|\\
 \le& \int\big||f_b|^2-|f|^2\big|\phi_K(g_b)\,d\mu
       +\int|f|^2|\phi_K(g_b)-\phi_K(g)|\,d\mu\\
 \le& 2K^2\|f\|_2\|f_b-f\|_2+\int|f|^2|\phi_K(g_b)-\phi_K(g)|\,d\mu\to0 ,
\end{align*}
where we used dyadic differentiation and dominated convergence in the last integral.
Letting $a\to-\infty$ and $b\to\infty$, we have
$$
 \int\sum_j|d_jf|^2\phi_K(g_{j-1})\,d\mu
 \le2\int |f|^2\phi_K(g)\,d\mu
 +12\int\sum_j \left(|f_j|^2+|f_{j-1}|^2 \right) |d_jg|^2\,d\mu .
$$
Now \eqref{restm:infinite-corners} follows by monotone convergence as $K\to\infty$.
\end{proof}

\subsection{Several parameters}

Let $J=\{1,\ldots,n\}$ and use the dyadic notation of Subsection~\ref{sec:finite-sums}.
On dyadic grids we can sum over all levels by iterating Theorem~\ref{restm:one-merry}.
Both functions are left unaveraged in the variables outside $I$, because the terminal term of that
theorem is $|fg|^2$.
For $\varnothing\ne I\subseteq J$ let
$$
 \mathcal M^d_{I,\boldsymbol k_I} f
 =\sup_{r_i\le k_i,\ i\in I}\bigg|\bigg(\prod_{i\in I}\mathbb E^i_{r_i}\bigg)\, f \, \bigg|,
 \quad
 d^I_{\boldsymbol k_I}g=\bigg(\prod_{i\in I}d^i_{k_i}\bigg)\, g .
$$

\begin{theorem}\label{restm:n-merry}
If $f\in L^2$ and either $g\in L^2$ or $g\in L^\infty$, then
\begin{equation}\label{restm:n-infinite}
 \int\sum_{\boldsymbol k\in\mathbb Z^n}|d_J f_{\boldsymbol k}|^2
                     |g_{\boldsymbol k-\boldsymbol1}|^2\,d\mu
 \lesssim_n \int |fg|^2\,d\mu+
 \sum_{\varnothing\ne I\subseteq J}\int
    \sum_{\boldsymbol k_I\in\mathbb Z^I}
     (\mathcal M^d_{I,\boldsymbol k_I}f)^2
                    |d^I_{\boldsymbol k_I}g|^2\,d\mu .
\end{equation}
\end{theorem}
\begin{proof}
For $\varnothing\ne I\subseteq J$ write
$$
 \mathcal I_I(f,g)=\int\sum_{\boldsymbol k_I\in\mathbb Z^I}
 |d^I_{\boldsymbol k_I}f|^2
 \bigg|\,\bigg(\prod_{i\in I}\mathbb E^i_{k_i-1}\bigg)\, g\bigg|^2\,d\mu,
 \quad \mathcal I_\varnothing(f,g)=\int |fg|^2\,d\mu .
$$
We iterate \eqref{restm:infinite-corners} as in the proof of Lemma~\ref{restm:n-lemma}.
With $J'=\{1,\ldots,n-1\}$ and $\boldsymbol k'$ fixed, we start in $x_n$ with
$d^{J'}_{\boldsymbol k'}f$ and $(\prod_{i\in J'}\mathbb E^i_{k_i-1})g$.
We may then continue in $x_{n-1},\ldots,x_1$, because $\mathbb E^n_{r-e}f\in L^2$ and $d_r^ng$
remains in the same class as $g$. Hence, by Tonelli's theorem,
\begin{align*}
 \mathcal I_J(f,g)
 \le& 12\mathcal I_{J'}(f,g)
    +12\sum_{r\in\mathbb Z}\sum_{e=0}^1
              \mathcal I_{J'}(\mathbb E^n_{r-e}f,d^n_rg)\\
 \le& 12^n\int |fg|^2\,d\mu
 +12^n\sum_{\varnothing\ne I\subseteq J}
 \int\sum_{\boldsymbol k_I\in\mathbb Z^I}
  \sum_{\boldsymbol e\in\{0,1\}^I}
   \bigg|\bigg(\prod_{i\in I}\mathbb E^i_{k_i-e_i}\bigg)\, f \, \bigg|^2
            \left|d^I_{\boldsymbol k_I}g \right|^2\,d\mu ,
\end{align*}
where $i\in I$ precisely when we take the term with $d^i_{k_i}g$ in \eqref{restm:infinite-corners}.
The sum over $\boldsymbol e$ of the squared averages of $f$ is at most
$2^{|I|}(\mathcal M^d_{I,\boldsymbol k_I}f)^2$, which proves \eqref{restm:n-infinite}.
\end{proof}

\section*{AI Disclosure}
The main ideas in this paper were developed by the authors. Part of this work was completed during the second author's
visit to the third author in 2025, and further progress was made during the first and second authors' visit to the
fourth author in January 2026. After the initial argument had been completed, GPT-6.2 Astra suggested using formula
\eqref{keyestimate} to establish the desired characterization of the Hardy space. GPT-6.2 Astra was also used for
proofreading and identifying typographical errors. The authors have independently verified all mathematical statements
and proofs and take full responsibility for the content of this paper.
\smallskip

\section*{Acknowledgments}
J. Li is supported by the Australian Research Council under grant DP220100285.
C.-W. Liang is supported by the National Science and Technology Council (NSTC) under grant 111-2115-M-002-010-MY5.
B. D. Wick is partially supported by the National Science Foundation under grant DMS-2349868
and by the Australian Research Council under grant DP260201083.
L. Wu is supported by the National Natural Science Foundation of China under grant 12201002.


\end{document}